\documentclass[a4paper]{article}
\usepackage[T1]{fontenc}
\usepackage{amsfonts,amsmath,amsthm,amssymb}
\usepackage{calc}
\usepackage{gensymb}
\usepackage[nottoc, notlof, notlot]{tocbibind}
\usepackage{fullpage}
\usepackage{mathrsfs}  
\usepackage{bigints}
\usepackage{indentfirst}
\usepackage{enumerate}
\usepackage{authblk}
\usepackage{hyperref}
\usepackage{mathtools}

\DeclareMathOperator{\tr}{Tr}
\DeclareMathOperator{\ts}{tr}
\DeclareMathOperator{\ev}{ev}

\DeclareMathOperator{\supp}{Supp}

\DeclareMathOperator{\spann}{Span}
\DeclareMathOperator{\id}{id}

\let\limsup\relax
\DeclareMathOperator*{\limsup}{limsup}
\let\liminf\relax
\DeclareMathOperator*{\liminf}{liminf}
\newcommand{\norm}[1]{\left\Vert #1\right\Vert}

\begin{document}

\newtheorem{theorem}{Theorem} [section]
\newtheorem{prop}[theorem]{Proposition} 
\newtheorem{defi}[theorem]{Definition} 
\newtheorem{exe}[theorem]{Example} 
\newtheorem{lemma}[theorem]{Lemma} 
\newtheorem{rem}[theorem]{Remark} 
\newtheorem{cor}[theorem]{Corollary} 
\newtheorem{conj}[theorem]{Conjecture}
\newtheorem{assum}[theorem]{Assumption}
\renewcommand\P{\mathbb{P}}
\newcommand\E{\mathbb{E}}
\newcommand\N{\mathbb{N}}
\newcommand\Z{\mathbb{Z}}
\newcommand\1{\mathbf{1}}
\newcommand\C{\mathbb{C}}
\newcommand\CC{\mathcal{C}}
\newcommand\D{\mathcal{D}}
\newcommand\M{\mathbb{M}}
\newcommand\R{\mathbb{R}}
\newcommand\U{\mathcal{U}}
\newcommand\V{\mathcal{V}}
\newcommand\A{\mathcal{A}}
\newcommand\B{\mathcal{B}}
\renewcommand\H{\mathcal{H}}
\renewcommand\L{\mathcal{L}}
\newcommand\F{\mathcal{F}}
\newcommand\I{\mathcal{I}}
\newcommand\FF{\mathbf{F}}
\newcommand\PP{\mathcal{P}}
\newcommand\EE{\mathcal{E}}
\newcommand\G{\mathcal{G}}
\newcommand\GG{\mathbb{G}}
\newcommand\K{\mathcal{K}}
\renewcommand\i{\mathbf{i}}
\renewcommand\S{\mathcal{S}}
\renewcommand\SS{\mathbb{S}}

\newcommand{\deq}{\mathrel{\mathop:}=}

\allowdisplaybreaks

\begin{minipage}{0.85\textwidth}
	\vspace{2.5cm}
\end{minipage}
\begin{center}
	\large\bf The tail probability of the norm of polynomials in random permutations
	
\end{center}

\renewcommand{\thefootnote}{\fnsymbol{footnote}}	
\vspace{0.8cm}

\begin{center}
				F\'elix Parraud\\
				\footnotesize 
				{Queen's university}\\
				{\it felix.parraud@gmail.com}
\end{center}

\bigskip
\bigskip

\begin{abstract}
	 We study the spectrum of polynomials in a family $U^N$ of independent random permutations distributed according to the Haar measure. More precisely, we prove that the spectrum of $P(U^N)$ is contained in a growing list of sets $K_m(P)$ with probability smaller than $\mathcal{O}\left(N^{-m}\right)$. Those sets are defined as the union of the spectrum of permutation operators defined on infinite graphs. This yields a new proof of the strong convergence of $U^N$ when restricted to the orthogonal of the trivial eigenvector. Besides, when $P$ is a polynomial with real non-negative coefficients, we also give upper and lower bound on the tail probability of its second largest eigenvalue and we show that it exhibits a ``staircase pattern''. In particular, this gives estimates on the probability that the spectral gap of the adjacency matrix of a random $N$-lift of a base graph is smaller than the limit given by the Alon-Boppana lower bounds.
\end{abstract}

\section{Introduction}

Our main objects of interest are random permutation matrices. More precisely, we will study the spectrum of polynomials in several random permutations chosen independently with respect to the Haar measure. This model of random matrices has a long history due to its link with random graphs. Indeed, in a breakthrough paper \cite{fried}, Friedman showed that the spectral gap of a random $2d$-regular graph was asymptotically optimal with respect to the conjecture established in \cite{alon}. The primary motivation behind this result being that in the model he studied, graphs with a large spectral gap have interesting properties such as being expanders or magnifiers, see \cite{alon2}.

One can define the spectral gap as the difference between the modulus of the first and second largest eigenvalues of its adjacency matrix. It the case of a random $2d$-regular graph, the adjacency matrix is the sum of independent random permutations matrices and their adjoint. Thus it is natural to wonder what happens for more general polynomials. Studying the asymptotic behavior of polynomials in random matrices is usually referred to as a problem of strong convergence. This notion was first introduced by Haagerup and Thorbjørnsen in \cite{HT} in which they solved a longstanding conjecture in Operator Algebra. Since then, strong convergence problems have been at the heart of significant results, we refer notably to different surveys such as \cite{survey,phen,survey3}. In particular, in the case of a family of random permutations, the strong convergence of this family was first proved by Bordenave and Collins in \cite{colg} and was instrumental in several applications such as the study of random covering \cite{app1} or minimal surfaces \cite{song}. It is also important to mention that different model of random permutations were studied in \cite{vargas}.

Heuristically, the notion of strong convergence can be summarized as follows. Given families of random matrices $U^N$, they converge strongly if for any polynomial $P$ the limit of $\norm{P(U^N)}$ exists. It is equivalent to proving that the spectrum of $P(U^N)$ converges for the Hausdorff distance. The next natural question then becomes, what is the probability of an outlier existing? That is, does there exist elements of the spectrum of $P(U^N)$ far from the limit given by the convergence of the Hausdorff distance? Often, due to concentration of measure estimates, one can show that the probability of an outlier existing is exponentially small. We refer to \cite{alice} for a general introduction on concentration of measure and Random Matrix Theory, as well as \cite{un,deux,trois,sept} for some concrete computations in the case of Haar or Gaussian unitary random matrices. In the case of permutation matrices however, one can easily show that there exist outliers with probability lower bounded by a power of $N^{-1}$. The goal of this paper is to give a description and estimates on what the tail probability of the existence of outliers is. \\

Assuming that we picked $P$ such that $P(U^N)$ is self-adjoint, one of the major technical ingredient to prove our main results is to show that for any sufficiently smooth function $f$ and integer $n$, one can find constants $c_i(f,P)$ such that
\begin{equation}
	\label{sdvjsndkswf}
	\E\left[\ts\left(f(P(U^N))\right)\right] = c_0(f,P) + \frac{c_1(f,P)}{N} + \dots+ \frac{c_n(f,P)}{N^n} +\mathcal{O}\left( \frac{1}{N^{n+1}} \right).
\end{equation}
Indeed by picking $f=\1_{[a,b]}$ an indicator function, after multiplying by $N$, the left hand side of the Equation above becomes the expectation of the number of eigenvalue of $P(U^N)$ between $a$ and $b$. Thus, to estimate the probability that an eigenvalue of $(U^N)$ belongs to $[a,b]$, we are left with understanding when are the constants $c_i(f,P)$ non-zero. Note that it is usually not possible to prove Equation \eqref{sdvjsndkswf} for an indicator function, but we can do so for a smooth function approximating an indicator function which will be enough.

While Equation \eqref{sdvjsndkswf} might seem simple, it is known to be very difficult as soon as we assume that $f$ is not analytic. In fact, most of the original paper \cite{HT} of Haagerup and Thorbjørnsen was dedicated to proving a variation of this equality for GUE random matrices and $n=1$. Note also that in \cite{colg}, the authors relied on a different method. Nowadays, there are two major ways to prove Equation \eqref{sdvjsndkswf}. The first one developed in \cite{un,deux,trois,sept,neuf,BCC,treize} consists in interpolating random matrices with free operators. This approach however is best suited for model of random matrices with a ``smooth'' law, rather than a combinatorial one like our random permutation model. The second approach, called the polynomial method, was developed in \cite{vargas,undemi,chen,handel} among many other results. It only relies on the assumption that the left hand side of \eqref{sdvjsndkswf} when $f$ is the identity can be well approximated by a rational function in the inverse of the dimension $N$. This very powerful method was actually used in \cite{vargas} to prove Equation \eqref{sdvjsndkswf} for the model studied in this paper. We however do not use this result in this paper since it comes with a drawback: the coefficients $c_i(f,P)$ are shown to exists but it does not tell us anything about them being non-zero. Thus in this paper we had to introduce an entirely new approach.

The approach we took to prove Equation \eqref{sdvjsndkswf} was a rather unconventional one: the Weingarten calculus. While it can be used to prove strong convergence results, it is usually used as an input for the polynomial method or through an approach that does not involve proving Equation \eqref{sdvjsndkswf} as was done in \cite{colg}. The Weingarten calculus is a theory that was created to compute the expectation of products of entries of unitary random matrices whose law is the Haar measure on a compact group, see \cite{WC} for a survey. Usually, the formulas that appear in the asymptotic expansion are too complicated to use, but the case of the permutation group is simpler, see Proposition \ref{kjvnsl}. It turns out that through a lengthy combinatorial reformulation, we can build entirely explicit formulas for the coefficients $c_i(f,P)$. Finally, through a method that was first used in \cite{neuf}, we extend Equation \eqref{sdvjsndkswf} to smooth functions.

First, we obtain the following theorem.

\begin{theorem}\label{spectrum}
	Let us assume that $U^N$ is a $d$-tuple of independent Haar distributed random permutations and $P$ is any self-adjoint non-commutative polynomial. Then for all $m\geq 1$, there exists $K_m(P)\subset \R$ such that for all $\varepsilon>0$,
	\begin{equation}
		\exists C_{\varepsilon}>0, \quad \text{such that}\quad \P\left(\sigma\left(P(U^N)\right) \not\subset K_m(P) +\varepsilon \right) \leq \frac{C_{\varepsilon}}{N^{m}},
	\end{equation}
	where $\sigma(X)$ is the spectrum of $X$ and $S +\varepsilon\deq \{x\in\R\ |\ \exists y\in S, |y-x|<\varepsilon\}$. Besides one has
	\begin{equation}
		\label{kjvnslvm0}
		K_m(P) \deq \{P(1)\}\bigcup_{p\in [0,m], \G \in \GG_p} \sigma(P(u^{\G})),
	\end{equation}
	where $u^{\G}$ was defined in \ref{ldvnksldkjgn} and $\GG_p$ in \ref{skdjvnslk}.
\end{theorem}

Heuristically, we know that asymptotically, with large probability the family $U^N$ behaves like permutation operators defined on the vertices of an infinite $2d$-regular tree (see Definition \ref{ldvnksldkjgn}). The theorem above describes the small probability event in which $U^N$ does not behave like those operators. More precisely, it states that in this case, they behave like permutation operators defined on different graphs: those from the family $\GG_p$. Note that $\GG_p$ is a collection of graphs satisfying certain assumptions and which in particular have cyclomatic number $p$, see Definition \ref{skdjvnslk} and the remark following it. Since the cyclomatic number of an undirected graph is the smallest number of edges that must be removed from the graph to break all its cycles, the theorem above implies that the more a graph has cycles, the less likely it is for $U^N$ to behave like the permutation operators associated to this graph. This is consistent with the fact that the probability that a random permutation has a given short cycle is small.

Note that the theorem above proves that the probability that the spectrum of $P(U^N)$ has an element not $\varepsilon$-close of $K_m(P)$ is of order $N^{-m}$. It is natural to wonder whether the set $K_m(P)$ is optimal or if one could find a strictly smaller set such that the theorem above still holds. It turns out that the answer to this question is mostly yes. One can show with the same argument as the one that is used in Section \ref{ksjdnvksldnflasn} that for any $\lambda\in \bigcup_{p\in [0,m], \G \in \GG_p} \sigma(P(u^{\G}))$, the probability that $\lambda$ belongs to the spectrum of $P(U^N)$ is lower bounded by a quantity of order $N^{-m}$. 

It seems however rather surprising that $P(1)$ would necessarily belongs to $K_m(P)$ for all $m$. Indeed, if $\1$ is the vector whom every coefficient are equal to $1$, then for any (deterministic) $d$-tuple of permutations matrices $U$, $P(U) \1 = P(1) \1$. However if $V^N$ is the restriction of each element of $U^N$ to the orthogonal of $\1$, then it is known that at least in one specific case, $P(1)$ does not belong to the spectrum of $P(V^N)$ with probability at least $1-\mathcal{O}\left(N^{-d}\right)$. This was done in Theorem 3.6 of \cite{vargas} which gives an upper bound on the tail probability of the second largest eigenvalue of the adjacency matrix of the random $2d$-regular graph with N vertices, i.e. the norm of the matrix	
$$V_1^N + (V_1^N)^*+\dots + V_d^N + (V_d^N)^*. $$
We address this problem in the theorem below in which we essentially show that in the case where $P$ has real non-negative coefficients, $P(1)$ does not belong to the spectrum of $P(V^N)$ with probability at least $1-\mathcal{O}\left(N^{-d}\right)$. This is equivalent to the norm of $P(V^N)$ having the tail probability described in the theorem below. Indeed, with $\rho_m(P)$ as in the equation \eqref{kjvnslvm}, if $P$ is self-adjoint (which is not necessary for Theorem \ref{largedev}) we have
$$ \rho_m(P) = \sup \{ |x|\ |\ x\in K_m(P)\setminus\{P(1)\}\}. $$

\begin{theorem}\label{largedev}
	Let us assume that $V^N$ is a $d$-tuple of independent Haar distributed permutations restricted to the orthogonal of the trivial eigenvector, and that $P$ is a polynomial with non-negative real coefficients. Then there exists real numbers $\rho_d(P)\geq \dots\geq \rho_1(P) \geq 0$ such that for all $m\in [1,d)$ and $x\in (\rho_m(P),\rho_{m+1}(P))$,
	\begin{equation}
		\exists C_x,c_x>0, \quad \text{such that}\quad \frac{c_{x}}{N^{m}} \leq \P\left(\norm{P(V^N)}\geq x \right) \leq \frac{C_{x}}{N^{m}}.
	\end{equation}
	Besides one has
	\begin{equation}
		\label{kjvnslvm}
		\rho_m(P) \deq \sup_{p\in [0,m], \G \in \GG_p} \norm{P(u^{\G})},
	\end{equation}
	where $u^{\G}$ was defined in \ref{ldvnksldkjgn} and $\GG_p$ in \ref{skdjvnslk}.
\end{theorem}

The main idea behind the proof of the upper bound is to first use Theorem \ref{spectrum}, then prove that should the norm of $P(V^N)$ be close from $P(1)$, this would implies that the adjacency matrix of the random $2d$-regular graph with N vertices has en eigenvalue close from $2d$ which can only happen with probability $\mathcal{O}(N^{-d})$ thanks to Theorem 3.6 of \cite{vargas}.

It is natural to wonder what happens when $P$ has negative or complex coefficients. The advantage of the real non-negative case is that for any $d$-tuple of unitary operators $v$,
$$ \norm{P(v)}\leq P(1).$$
This is of course not true in all generality. For example if 
$$ P = U_1 + U_1^* - U_2 - U_2^*, $$
then $P(1)=0$, and necessarily $P(1)$ will belong to $K_m(P)$ for all $m$. Thus it is unclear whether it is even possible to discard $P(1)$ outside of the real non-negative case. Note that it was discovered that it was possible to prove the convergence of the norm of any polynomial in a family of random matrices if one could do so for polynomials with real non-negative coefficients. This was first done in Section 6.2 of \cite{undemi}, see also Section 2.6 of \cite{phen}. However one of the necessary ingredient to use this approach is that the limit need to have the rapid decay property. But there is no reason for the norm $\rho_m(\cdot)$ to have such a property.

A direct corollary of Theorem \ref{largedev} is that for all $x\in (\rho_m(P),\rho_{m+1}(P))$,
\begin{equation}
	\lim_{N\to\infty} \frac{1}{\ln(N)} \ln\left(\P\left(\norm{P(V^N)}\geq x\right)\right) = \frac{1}{m}. 
\end{equation}
This is reminiscent of the notion of large deviation principle. Indeed the equation above seems to indicate that the norm of $P(V^N)$ satisfies a large deviation principle with speed $\ln(N)$, see Appendix D of \cite{alice} for a short introduction to the topic. However in order to prove such a result and notably to compute the rate function, we would need to estimate the probability that the norm of $P(V^N)$ is $\varepsilon$-close of $x$ for any given $\varepsilon>0$, rather than simply the probability that the norm of $P(V^N)$ is greater than $x$. Note that proving large deviation principles for the norm or the trace of polynomials in random matrices is a fairly difficult problem that has only been seeing some progress recently for the Haar unitary case in \cite{largedev} and the Gaussian case in \cite{largedev2}.

By using the fact that one can control the norm of a matrix of polynomials evaluated in a family of operators as long as one can control the norm of any polynomials in those operators (see for example Lemma 2.16 of \cite{phen}), we can extend Theorem \ref{largedev} to the case of matrix of polynomials.

\begin{cor}\label{cor1}
	Theorem \ref{largedev} still holds if we replace $P$ by a matrix of polynomials $(P_{i,j})_{1\leq i,j\leq k}$ where each polynomial $P_{i,j}$ has non-negative real coefficients. In particular, we still have
	\begin{equation}
		\label{kjvnslvm2}
		\rho_m(P) \deq \sup_{p\in [0,m], \G \in \GG_p} \norm{P(u^{\G})},
	\end{equation}
	where assuming that $u^{\G}$ belongs to a $\C^*$-algebra $\A$, then the norm above is the minimal tensor norm on $\M_k(\C)\otimes\A$.
\end{cor}

One could reformulate this result to state that Theorem \ref{largedev} holds for polynomials with matrix coefficients, i.e. polynomials of the form
$$ \sum_{M \text{ monomial}} A_M\otimes M,$$
where $A_M\in\M_k(\R^+)$. In particular, there is the following very important example:
$$ \sum_{1\leq i\leq d} A_i\otimes U_i + A_i^*\otimes U_i^*. $$
For well-chosen matrices $A_i$, and $U_i^N$ independent random permutation matrices, this corresponds to the adjacency matrix of a random $N$-lift of the base graph whose adjacency matrix is $A = \sum_{1\leq i\leq d} A_i + A_i^*$, see section 1.5 of \cite{colg}. The construction of this random graph can be described by replacing each vertex of your base graph by a set of $N$ vertices, then placing a uniformly random matching between those sets corresponding to adjacent vertices in the base graph. The behavior of those random graphs has a long history, see \cite{nlift1,nlift2,nlift3,nlift4,nlift5,nlift6}. In particular, the Alon-Boppana lower bounds stated that once the trivial eigenvectors removed (i.e. the subspace $\C^k\otimes \spann(\1)$), with high probability the norm of the resulting matrix
$$ A_N\deq\sum_{1\leq i\leq d} A_i\otimes V_i^N + A_i^*\otimes (V_i^N)^*$$
is lower bounded by the quantity $\rho_1(\sum_{1\leq i\leq d} A_i\otimes U_i + A_i^*\otimes U_i^*)$ up to an asymptotically small error. In a breakthrough paper \cite{colg}, it was proved that the norm of $A_N$ actually converged in probability towards the lower bound. Thus, Corollary \ref{largedev} goes significantly further by giving estimates on the tail probability of the norm of $A_N$. In particular, this can be viewed as a generalization of Theorem 3.6 of \cite{vargas} which proved a similar result for the case of the random $2d$-regular graph. \\
 
 Another corollary of this paper is the following result of strong convergence that was first proved in \cite{colg}. Note that technically, given $u$ a $d$-tuple of free Haar unitaries, we prove that 
 $$ \norm{P(u)} \leq \liminf_{N\to\infty} \norm{P(V^N)} \leq \limsup_{N\to\infty} \norm{P(V^N)} \leq \rho_1(P). $$
 Since $\rho_1(P) = \sup_{p\in [0,1], \G \in \GG_p} \norm{P(u^{\G})}$ and that $u^{\G}$ is only a $d$-tuple of free Haar unitaries for $\G \in \GG_0$, proving that $\rho_1(P) = \norm{P(u)}$ is in fact fairly non-trivial and only true thanks to Proposition \ref{lcnslnclsd}.

\begin{cor}\label{strongconv}
	Let us assume that $V^N$ is a $d$-tuple of independent Haar distributed permutations restricted to the orthogonal of the trivial eigenvector, and $u$ a $d$-tuple of free Haar unitaries. Then for any polynomial $P$,
	$$ \lim_{N\to\infty} \norm{P(V^N)} = \norm{P(u)}, $$
	where the convergence is in probability.
\end{cor}

Finally, note that the Theorem above only prove the convergence in probability of $\norm{P(V^N)}$. However, thanks to Theorem \ref{largedev}, given $P$ a self-adjoint polynomial with real non-negative coefficients, we know that for all $\varepsilon>0$, there exist constants $c_{\varepsilon},C_{\varepsilon}$ such that
$$ \P\left(\norm{P(V^N)}\geq \rho_2(P) +\varepsilon \right) \leq \frac{C_{\varepsilon}}{N^2} \quad \text{and} \quad \P\left(\norm{P(V^N)}\geq \rho_2(P) -\varepsilon \right) \geq \frac{c_{\varepsilon}}{N}. $$ 
Therefore, by using Borel-Cantelli lemma, we get the following corollary on the almost sure convergence of $\norm{P(V^N)}$. Note in particular that there is no reason for $\rho_1(P)$ to be equal to $\rho_2(P)$.
\begin{cor}\label{cor2}
	Given $V_N$ and $u$ as in Theorem \ref{strongconv}, $P$ a polynomial with non-negative real coefficients, almost surely 
	$$ \limsup_{N\to\infty} \norm{P(V^N)} = \rho_2(P), $$
	where the quantity $\rho_2(P)$ was defined in Equation \eqref{kjvnslvm}.
\end{cor}

\section{Definitions}

\subsection{Non-commutative differentials and Polynomials}

\begin{defi}
	$\C^*\langle U_1,\dots,U_d\rangle$ is the set of polynomials in $2d$ variables $U_1,\dots,U_{2d}$.
\end{defi}

We use the notation $\C^*\langle U_1,\dots,U_d\rangle$ instead of the more usual one $\C\langle U_1,\dots,U_{2d}\rangle$ since we will usually work with unitary variables and $U_{d+i}$ will be the adjoint of $U_i$. Thus we define the following involution.

\begin{defi}
	For $i\in [1,d]$, we set $i^*=i+d$ and for $i\in [d+1,2d]$, we set $i^*=i-d$. We define an involution on $\C^*\langle U_1,\dots,U_d\rangle$ by $(U_i)^* = U_{i^*}$ and then extend it to $\C^*\langle U_1,\dots,U_d\rangle$ by linearity and the formula $(\alpha P Q)^* = \alpha Q^* P^*$.
\end{defi} 

Finally we set the following definition. A reduced monomial will simply be a word such that no occurence of $U_i (U_i)^*$ or $(U_i)^*U_i $ appears when writing our monomial as a product of variables.

\begin{defi}
	A monomial $M= U_{i_1}\dots U_{i_n}\in \C^*\langle U_1,\dots,U_d\rangle$ will be said to be reduced if for all $j\in [1,n-1]$, $i_{j+1}\neq i_j^*$.
\end{defi}

We can now define the notion of differential for non-commutative polynomials.

\begin{defi} \label{skdjvnsln}
	We define the non-commutative differential $\delta_i$ by
	\begin{itemize}
		\item $\forall P,Q\in \C^*\langle U_1,\dots,U_d\rangle$, $\delta_i(PQ) = (\delta_i P)\times 1\otimes Q + P\otimes 1\times (\delta_i Q)$,
		\item $\forall j\neq i$ or $i^*$, $\delta_i U_j = 0\otimes 0$, $\quad \delta_i U_i = U_i\otimes 1$, $\quad \delta_i U_i^* =-1\otimes U_i^*$.
	\end{itemize}
\end{defi}

It is important to note that this notion of differential is the natural one when working with unitary operators. Typically if we defined another non-commutative differential $\partial_i$ exactly like $\delta_i$ but with $\partial_i U_i^* = 0\otimes 0$ instead of $-1\otimes U_i^*$, then with 
$$ P=U_i^* U_i,\quad Q=1,$$
we have that 
$$ \delta_i P =\delta_i Q =0\otimes 0, \quad \partial_i P = U_i^*\otimes 1,\quad \partial_i Q = 0\otimes 0. $$
Thus for every $d$-tuple of unitary operators $u$, we have $ P(u)=Q(u)$, as well as $\delta_i P(u) =\delta_i Q(u)$ but $\partial_i P(u) \neq \partial_i Q(u)$. More generally,

\begin{lemma}\label{skgvjbnslmv}
	Let $Q\in\C^*\langle U_1,\dots,U_d\rangle$ be a monomial and $M$ be the reduced version of $Q$, then for any tuples of unitary operators $u$,
	$$ \delta_i Q(u)=\delta_i M(u). $$
\end{lemma}

\begin{proof}
	Let us assume that one can write $Q=A U_iU_i^* B$. Thanks to the first part of Definition \ref{skdjvnsln}, we have
	\begin{align*}
		\delta_i Q &= \delta_i (A U_iU_i^* B) \\
		&= \delta_i A \times 1\otimes U_iU_i^* B + A\otimes 1\times \delta_i (U_iU_i^*)\times 1\otimes B + A U_iU_i^*\otimes 1\times \delta_i B.
	\end{align*}
	And $\delta_i (U_iU_i^*) = U_i\otimes U_i^* - U_i\otimes U_i^* = 0\otimes 0$. Therefore
	\begin{align*}
		\delta_i Q(u) &= \delta_i A(u) \times 1\otimes B(u) + A(u) \otimes 1\times \delta_i B(u) \\
		&= \delta_i(AB)(u).
	\end{align*}
	Similarly, if $Q=AU_i^*U_iB$, then since $\delta_i (U_i^*U_i) = -1 \otimes U_i^*U_i + U_i^*U_i\otimes 1$, we also get that 
	$$ \delta_i Q(u) = \delta_i(AB)(u).$$
	Consequently, by induction, we get Lemma \ref{skgvjbnslmv}.
	
\end{proof}

Note that we will sometimes need to use derivatives of higher orders. We fix the following convention.

\begin{defi}
	Given $i_1,\dots,i_l\in [1,2d]$, we define by induction
	$$ \delta_{i_1,\dots,i_l} \deq \left(\delta_{i_1,\dots,i_{l-1}}\otimes\id\right) \circ \delta_{i_l}. $$
	If $I=(i_1,\dots,i_l)$, we will simply denote $\delta_I \deq \delta_{i_1,\dots,i_l}$.
\end{defi}

\subsection{Elementary notions of free probability}

We start by recalling some definitions from free probability.

\begin{defi} ~
	\label{3freeprob}
	\begin{enumerate}
		\item A $\mathrm{W}^*$-probability space $(\A,\tau) $ is a unital von Neumann algebra $\A$ (with operator norm $\norm{\cdot}$) endowed with a faithful, normal, tracial state $\tau \colon \A \to \C$, i.e., a $\sigma$-WOT--continuous linear map $\tau \colon \A \to \C$ satisfying $\tau(1_{\A})=1$, $\tau(ab) = \tau(ba)$ for all $a,b \in \A$, and $\tau(a^*a)\geq 0$ for all $a\in \A$, with equality if and only if $a=0$.
		An element of $\A$ is called a (noncommutative) random variable.
		\item Unital $\ast$-subalgebras $\A_1,\dots,\A_n$ of $\A$ are said to be freely independent, or free for short, if for all $k \in \N$ and all $a_1\in\A_{j_1},\ldots,a_k \in \A_{j_k}$ such that $j_1\neq j_2, j_2\neq j_3,\ldots,j_{k-1}\neq j_k$,
		\begin{equation}
			\label{osijs}
			\tau\Big( (a_1-\tau(a_1))(a_2-\tau(a_2))\dots (a_k-\tau(a_k)) \Big) = 0.
		\end{equation}
		Families of noncommutative random variables are said to be free if the $\ast$-subalgebras they generate are free.
		
		\item Two families $u=(u_i)_{1\leq i\leq d} \in \A^{n}$ and $v=(v_i)_{1\leq i\leq d} \in \A^{n}$ of noncommutative random variables are said to have the same noncommutative law or distribution if for all $P \in \C^*\langle U_1,\dots,U_d \rangle$,
		$$ \tau(P(u)) = \tau(P(v)).$$
	\end{enumerate}
\end{defi}

Note that while the definitions above are pretty general, in this paper the only example of noncommutative random variables that we will work with are matrices and free Haar unitaries which we define below. We also give a concrete construction in Subsection \ref{graphop}.

\begin{defi}\label{freehaar}
	A family $u = (u_i)_{1\leq i \leq d}$ of noncommutative random variables is a $d$-tuple of free Haar unitaries if the noncommutative random variables are free, and for all $i \in [1,d]$, $u_i$ is a unitary operator such that
	\begin{equation} \label{svdonsldkvn}
		\tau( u_i^k) = \begin{cases}
			0 & \mbox{if } k\in\Z\setminus\{0\}, \\
			1 & \text{if } k=0.
		\end{cases}
	\end{equation}
\end{defi}

We also introduce some general notation.

\begin{defi}~
	\label{3tra}
	\begin{enumerate}
		\item $e_1,\ldots,e_N$ is the standard basis of $\C^N$.
		\item $\tr_N \colon A \mapsto \sum_{u=1}^N e_u^* A e_u $ is the non-normalized trace on $\M_N(\C)$, and $\ts_N \colon A \mapsto \frac1N \tr_N(A)$ is the normalized trace on $\M_N(\C)$.
		\item $E_{r,s}=e_r^*e_s$ is the matrix with $(i,j)$ entry zero if $(i,j) \neq (r,s)$ and one if $(i,j) = (r,s)$.
	\end{enumerate}
\end{defi}

\subsection{The random matrix model}

Our goal is to study random permutations distributed according to the Haar measure, which is simply the uniform measure on the set of permutations on $[1,N]$. Thus we fix the following notation.

\begin{defi}
	A random permutation matrix is a random matrix whose law is the Haar measure on the permutation group. We fix $U^N=(U^N_1,\dots,U^N_d)$ a $d$-tuple of independent random permutation matrices of dimension $N$.
\end{defi}

Interestingly, the Weingarten calculus associated to the permutation group is rather elementary and can be summarized in the following proposition. See also \cite{mana} for a more complete study.

\begin{prop}\label{kjvnsl}
	Given $U$ a random permutation matrix of dimension $N$, we have that 
	\begin{enumerate}
		\item for all $i,j$, $U_{i,j}^2 = U_{i,j}$,
		\item for all $i,j,k$ with $j\neq k$, $U_{i,j}U_{i,k} = 0$,
		\item for all $i_1,\dots,i_n,j_1,\dots,j_n\in [1,N]$ such that for all $r,s$, $i_r\neq i_s$ and $j_r\neq j_s$,
		\begin{equation}
			\E\left[ U_{i_1,j_1} \dots U_{i_s,j_s} \right] = \frac{(N-s)!}{N!}.
		\end{equation}
	\end{enumerate}
\end{prop}

\begin{proof}
	The first rule is simply a consequence that every entry of a permutation matrix is equal to either $0$ or $1$. The second one is due to the fact that there is only one non-zero entry per line. Finally, thanks to the invariance of the Haar measure by multiplication by a permutation matrix, let $S,T$ be a permutation such that $S e_{i_l} = e_l$ and $T e_{j_l} = e_l$, then 
	$$ \E\left[ U_{i_1,j_1} \dots U_{i_s,j_s} \right] = \E\left[ (S^*UT)_{i_1,j_1} \dots (S^*UT)_{i_s,j_s} \right] = \E\left[ U_{1,1} \dots U_{s,s} \right]. $$
	Thus by using the second rule,
	\begin{align*}
		\E\left[ U_{i_1,j_1} \dots U_{i_s,j_s} \right] &= \frac{1}{N-(s-1)} \sum_{j\neq j_1,\dots,j_{s-1}} \E\left[ U_{i_1,j_1} \dots U_{i_s,j_s} \right] \\
		&= \frac{1}{N-(s-1)} \sum_{1\leq j\leq N} \E\left[ U_{i_1,j_1} \dots U_{i_s,j_s} \right] \\
		&= \frac{1}{N-(s-1)} \E\left[ U_{i_1,j_1} \dots U_{i_{s-1},j_{s-1}} \right],
	\end{align*}
	where we used the fact that the sum of every coefficient of a line of a permutation matrix is equal to $1$. Thus, we get the third rule by induction.
	
\end{proof}

\subsection{Colored graphs}

At first, our goal will be to compute linear statistics associated to random permutations with the help of graph enumeration. Hence we introduce the following definition

\begin{defi}
	A colored graph $\G=(V,E)$ will consist of
	\begin{itemize}
		\item A set of vertex $V$.
		\item A set of colored and oriented edges $E\subset V\times [1,2d]\times V$ quotiented by the equivalence relation
		\begin{equation} \label{skjvnskvkvb}
			[v,i,w] \sim [w,i^*,v],
		\end{equation}
		where $i^* = i+d$ if $i\in [1,d]$ and $i^* = i-d$ else.
	\end{itemize}
	Finally, our graph will be rooted if we fix a specific vertex $v_1\in V$ that we designate as the root. 
\end{defi}

Note that, although our approach differs, the definition above was already used to study random permutation matrices, see for example Definition 6 of \cite{colg}.

\begin{defi}
	A colored graph $\G=(V,E)$ will be said to be well colored if
	\begin{enumerate}
		\item $[u,i,v],[u,j,w]\in E$ implies either $i\neq j$ or $w=v$,
		\item $[v,i,u],[w,j,u]\in E$ implies either $i\neq j$ or $w=v$.
	\end{enumerate}
\end{defi}

\begin{defi}
	Let $\G=(V,E)$ be a colored graph, given $v,w\in V$, a non-backtracking path from $v$ to $w$ is a sequence of edges $[v,i_1,v_1],[v_1,i_2,v_2]\dots, [v_{n-1},i_n,w] \in E$, where $v_1,\dots,v_{n-1}\in V$ and $i_1,\dots,i_n\in [1,2d]$, such that for all $l\in [1,n]$, $ [v_l,i_l,v_{l+1}] \neq [v_l,i_{l-1}^*,v_{l-1}] $ with convention $v_0=v$ and $v_n=w$.
\end{defi}

\begin{defi}
	A colored graph $\G=(V,E)$ will be said to be connected if for any vertices $v,w\in V$ one can find a (non-backtracking) path from $v$ to $w$.
\end{defi}

In practice, although we defined those notions independently, all of the graph that will be considered in this paper will be rooted, connected, well-colored graphs. More precisely, we will be interested in the following colored graphs.

\begin{defi}\label{ldnvklsksl}
	Let $M=U_{i_1}\dots U_{i_p} \in \C^*\langle U_1,\dots,U_d\rangle$ be a monomial of degree $p$, $\PP$ a partition of $[1,p]$. If we denote by $\overline{n}^{\PP}$ the element of $\PP$ that contains $n$, then we set $\G_{\PP,M}=(v_1,V,E)$ the rooted graph such that 
	\begin{itemize}
		\item $V=\PP$,
		\item $v_1 = \overline{1}^{\PP}$,
		\item $E = \left\{ \left[\overline{n}^{\PP},i_n,\overline{n+1}^{\PP}\right]\ \middle|\ \text{ for } n\in [1,p] \right\}$.
	\end{itemize}
\end{defi}

We will also need to ``classify'' graph up to isomorphism, hence we introduce the following definition.

\begin{defi} \label{isormo}
	$\G=(v_1,V,E)$ and $\G'=(v_1',V',E')$ are said to be equal, which we denote by $\G=\G'$, if there exists an isomorphism $\phi:V\to V'$ such that $[u,i,v]\in E$ if and only if $[\phi(u),i,\phi(v)]\in E'$, and $\phi(v_1)=v_1'$.
\end{defi}

\subsection{The skeleton of a graph}

The goal of this subsection is to define an invariant for our graph that we will then use to classify them. To do so we begin with the following definition.

\begin{defi}
	Let $\G=(v_1,V,E)$ be a colored rooted graph, we define its trimmed version $\G^o=(v_1,V^o,E^o)$ where ${V}^o$ (respectively ${E}^o$) is the collection of all possible vertices (respectively edges) which can be used to build a non-backtracking path from $v_1$ to $v_1$.
\end{defi}

Concretely, the trimmed version of a graph is a graph in which we have only kept the cycles and the path linking the root to one of those cycle. In particular, note that if there exists an edge leaving and arriving from the same vertex, then it is a cycle by itself and therefore belongs to the trimmed graph. Note also that in a trimmed graph, every vertex must have degree at least $2$ (with the possible exception of the root) since every vertex belongs to a non-backtracking path. As we will see later, vertices of degree at least $3$ plays a particular role, which is why we introduce the notion of skeleton below.

\begin{defi}\label{slkdvnsnssdb}
	Let $\G$ be a colored graph and $v\in V$, we define the degree of $v$ in $\G$ by 
	$$ \deg_{\G}(v) = \#\{ [v,i,w]\in E\ |\ i\in [1,2d], w\in V\setminus\{v\} \} + 2\#\{ [v,i,v]\in E\ |\ i\in [1,d] \}. $$ 
\end{defi}

Note that our notion of degree amounts to counting the number of half-edges leaving a vertex $v$.

\begin{defi}\label{kdjvnslkdvn}
	Let $\G=(v_1,V,E)$ be a colored rooted graph, ${\G}^o$ its trimmed version, we define its skeleton as the rooted graph $\S_{\G}=(v_1,V_{\G},E_{\G})$ such that
	$$ V_{\G} \deq \{v\in {V}^o\ |\ \deg_{\widetilde{\G}}(v) \geq 3 \}\cup\{v_1\}. $$
	Besides, given $u,v\in V_{\G}$, $i,j\in [1,2d]$, we have $(u,i,j,v)\in E_{\G}$ if and only if there exits $n\geq 0$, $a_1,\dots,a_n\in V^o\setminus V_{\G}$, $i_1,\dots,i_{n-1}\in [1,2d]$ such that 
	$$ [u,i,a_1], [a_1,i_1,a_2], \dots, [a_{n-1},i_{n-1},a_n], [a_n,j,v] \in \widetilde{E}. $$
	Finally, we quotient $E_{\G}$ by the equivalence relation:
	\begin{equation}
		\label{kjcvnkvsvsd}
		(u,i,j,v) \sim (v,j^*,i^*,u).
	\end{equation}
\end{defi}

Concretely, there exists an edge between two vertices of $\S_{\G}$ if and only if there exists a non-backtracking path in $\G$ between those two edges that does not go through other vertices of $V_{\G}$. Note that the case $n=0$ corresponds to the case where $i=j$ and $[u,i,v]\in {E}^o$. The definition above calls for the following remark.

\begin{rem}\label{wellske}
	
	Even if the notations used are slightly different, one can still view skeletons as colored graph with $(2d)^2$ possible coloring of the edges instead of $2d$. In particular, the notion of graph isomorphism is still well-defined. Besides, thanks to Equation \eqref{skjvnskvkvb}, if $(u,i,j,v)$ is an edge of the skeleton, then so is $(v,j^*,i^*,u)$. Hence quotienting $E_{\G}$ by the equivalence relation $$(u,i,j,v) \sim (v,j^*,i^*,u)$$ is well-defined. Finally, if $\G$ is well-colored and $(u,i,j,v)$, $(u,i,j',v')$ are both edges of our skeleton, then necessarily $j=j'$ and $v=v'$.
\end{rem}

Importantly, the notion of isomorphism is conserved when taking the skeleton.

\begin{lemma}\label{labiso}
	If $\G_1$ and $\G_2$ are isomorphic, then so are their skeletons.
\end{lemma}

\begin{proof}
	Let  $\G_1=(v_1,V_1,E_1)$ and $\G_2=(v_2,V_2,E_2)$ be two graphs and $\phi$ be an isomorphism between them. The degree of a vertex is conserved by graph isomorphism and so is the root, thus the restriction of $\phi$ to $V_{\G_1}$ defines a bijection with $V_{\G_2}$. Besides, given $u,v\in V_{\G_1}$, there exits $n\geq 0$, $a_1,\dots,a_n\in V_1\setminus V_{\G_1}$, $i_1,\dots,i_{n-1}\in [1,2d]$ such that 
	$$ [u,i,a_1], [a_1,i_1,a_2], \dots, [a_{n-1},i_{n-1},a_n], [a_n,j,v] \in E_1, $$
	if and only if there exits $n\geq 0$, $b_1,\dots,b_n\in V_2\setminus V_{\G_2}$, $i_1,\dots,i_{n-1}\in [1,2d]$ such that 
	$$ [\phi(u),i,b_1], [b_1,i_1,b_2], \dots, [b_{n-1},i_{n-1},b_n], [a_n,j,\phi(v)] \in E_2. $$
	Indeed to obtain $b_l$ out of $a_l$, you simply take $b_l=\phi(a_l)$, and to obtain $a_l$ out of $b_l$, you simply take $a_l=\phi^{-1}(b_l)$. Thus we have that $(u,i,j,v)\in E_{\G_1}$ if and only if $(\phi(u),i,j,\phi(v))\in E_{\G_2}$. Thus the restriction of $\phi$ to $V_{\G_1}$ defines a graph isomorphism between the skeletons of $\G_1$ and $\G_2$.
	
\end{proof}

This leads us to define the following set.

\begin{defi}\label{skdjvnslk}
	We set $\SS$ the set of all possible skeletons (up to isomorphism) with a finite number of edges and vertices generated by a rooted, connected, well-colored graph. We also define 
	$$\SS_m = \left\{ \S=(v_1,V,E)\in\SS\ \middle|\ \#E-\#V+1 =m \right\}.$$
	Finally we set $\GG_m$ the set of rooted, connected, well-colored graph such that $\S_{\G}\in \SS_m$.
\end{defi}

\begin{rem}
	Note that the number $\#E-\#V+1$ is a well-known quantity in graph theory. It is usually referred to as the cyclomatic number of the graph.
\end{rem}

We immediately have the following proposition that implies that 
$$\SS = \cup_{m\geq 0} \SS_m. $$

\begin{prop}\label{prop0}
	For all $m$ negative, $\SS_m$ is empty. Besides, the only element of $\SS_0$ is the graph $(v_1,\{v_1\},\emptyset)$.
\end{prop}

\begin{proof}
	By construction, skeletons are connected graph. Let us show by induction that the number of edges minus the number of vertices of a connected graph is always greater than $-1$. This is true if our graph has a single vertex and no edge, and whenever we add a vertex, we need to add at least one edge to connect it to the connected component. Hence the cyclomatic number must be non-negative.
	
	Besides, if $\S\in\SS_0$, let us assume that it has a second vertex. By construction of a trimmed graph, there must exists a cycle in $\S$, thus the graph stays connected if we remove one edge of the cycle. Since thanks to the first part of the proof, the cyclomatic number of $\S$ with one edge removed is non-negative, the one of $\S$ must be positive, hence the contradiction.
\end{proof}

\subsection{Graph operators}\label{graphop}

The goal of this subsection is to define a family of operators that we can use to describe the behavior of the largest eigenvalue of a polynomial in random permutations. To do so we begin with the following definitions.

\begin{defi}
	Let $\G=(v_1,V,E)$ be a rooted, connected, well-colored graph, we define its complete version by induction:
	\begin{itemize}
		\item We set $V_0=V$, $E_0=E$.
		\item We define $V_{n+1}$ and $E_{n+1}$ with the following process: for all $v\in E_n$, $i\in [1,2d]$, if there does not exists $w\in V_n$ such that $[v,i,w]\notin E_n$, we add a vertex $a^{v,i}$ to $V_n$ and the edge $[v,i,a^{v,i}]$ to $E_n$.
	\end{itemize} 
	Finally we set $\V=\cup_{n\geq 0}V_n$, $\EE=\cup_{n\geq 0}E_n$ and we define the complete version of $\G$ as the graph $\overline{\G}=(v_1,\V,\EE)$. A graph will be said to be complete if $\overline{\G}=\G$.
\end{defi}

Heuristically, the complete version of a graph $\G$ is the biggest rooted, connected, well-colored graph  that contains $\G$. Besides, if $\overline{\G}=(v_1,\V,\EE)$ then by construction, for all $v\in V$, $i\in [1,2d]$, there exists a unique (since our graph are well-colored) $w\in V$ such that $[v,i,w]\in E$. Thus the degree of every vertex is $2d$, and one can always find exactly one edge of every color leaving $v$. This allows us to define the following operators.

\begin{defi}\label{ldvnksldkjgn}
	Let $\G$ be a rooted, connected, well-colored graph, we write $\overline{\G}=(v_1,\V,\EE)$. Then for $i\in [1,2d]$ we define $u_i^{\G}: L^2(\V) \to L^2(\V)$ as the linear map such that if $[v,i,w]\in E$, then $u_i^{\G}(e_v)=e_w$ where $(e_v)_{v\in V}$ is the canonical basis of $L^2(\V)$.
\end{defi}

This definition calls for the following result to justify its existence.

\begin{prop}
	The linear map $u_i^{\G}$ of Definition \ref{ldvnksldkjgn} exists and is unique. Besides it is an isometry and $(u_i^{\G})^* = u_{i^*}^{\G}$.
\end{prop}

\begin{proof}
	
	First, note that for each $v\in\V$, there exists a unique $w\in \V$ such that $[v,i,w]\in \EE$. Indeed, given $n$ such that $v\in V_n$, then by construction for all $i\in [1,2d]$ there must exists a vertex $w\in V_{n+1}$ such that $[v,i,w]\in E_{n+1}\subset\EE$. The unicity is a consequence of $\overline{\G}$ being a well-colored graph. Thus the map $\phi_i:\V\to\V$ which to a vertex $v\in\V$ associates the unique $w\in \V$ such that $[v,i,w]\in \EE$ is well-defined and a bijection. Hence if we define $u_i^{\G}$ on $\H\subset L^2(\V)$ the span of the canonical basis $(e_v)_{v\in V}$ by $u_i^{\G}(e_v) = e_{\phi_i(v)}$ and then extend by linearity, we have for all $x=\sum_{v\in\V} x_v e_v \in\H$,
	$$ \norm{u_i^{\G}(x)}_2^2 = \norm{\sum_{v\in\V} x_v e_{\phi_i{(v)}}}_2^2 =  \sum_{v\in\V} |x_v|^2 = \norm{x}_2^2. $$
	Hence $u_i^{\G}$ is an isometry defined on a dense subspace of $L^2(\V)$ and can therefore be extended to the entire space. Finally, for all $v,w\in\V$,
	$$ \langle u_i^{\G} e_v, e_w \rangle = \1_{\phi_i(v)=w} = \1_{v=\phi_{i^*}(w)} = \langle e_v, (u_i^{\G})^*e_w \rangle, $$
	where we used that Equation \eqref{skjvnskvkvb} to deduce that $\phi_i(v)=w$ if and only if $v=\phi_{i^*}(w)$. Hence we have that $(u_i^{\G})^* = u_{i^*}^{\G}$.
	
\end{proof}

\begin{rem}
	We will not use this in this paper, hence we do not prove it, but one can show the following equalities, for any rooted well-colored graph $\G$,
	$$ \overline{\G} = \overline{\G^o}\quad \text{and}\quad \overline{\G}^o = \G^o. $$
	In particular those operations do not change the skeleton of $\G$.
\end{rem}

As mentioned before Definition \ref{freehaar}, one can actually give a concrete construction of free Haar unitaries with the following proposition.

\begin{prop}\label{dkljvnsldkmv}
	If $\G\in\GG_0$, then $(u_i^{\G})_{1\leq i\leq d}$ is a $d$-tuple of free Haar unitaries.
\end{prop}

\begin{proof}
	
As pointed out in Proposition \ref{prop0}, the set $\SS_0$ defined in \ref{skdjvnslk} consist of a single element $(v_1,\{v_1\},\emptyset)$. Hence one cannot find any non-backtracking path in $\G$ starting from the root and ending at the root, since this would imply that one can find an edge starting from the root in $\S_{\G}$. In particular, this implies that $\G$ cannot have a cycle, therefore it is a tree. Hence if we denote $\G=(v_{\emptyset},V,E)$, for every $v\in V$ there exists a unique non-backtracking path from the root to $v$:
$$ [v_{\emptyset},i_1,w_1], [w_1,i_2,w_3],\dots, [w_{n-1},i_n,v]. $$
Thus, if we denote such a $v$ by $v_{i_1,\dots,i_n}$, the completion of $\G$ is the graph
$$ \overline{\G} = \left(v_{\emptyset}, \big(v_{i_1,\dots,i_n}\big)_{n\in\N, i\in A_n }, \big([v_{i_1,\dots,i_n},i_{n+1},v_{i_1,\dots,i_{n+1}}]\big)_{n\in\N, i\in A_n} \right), $$
where $A_n = \{ (i_1,\dots,i_n)\in [1,2d]^n\ |\ i_l\neq i_{l+1}^* \text{ for } l\in [1,n-1] \}$. Thus we set $\H=L^2\left(\big(v_{i_1,\dots,i_n}\big)_{n\in\N, i_j\in [1,2d] }\right)$, $\A$ the von Neumann Algebra generated by $(u_i^{\G})_{1\leq i\leq d}$ in $B(\H)$ and $\tau: x\in\A\mapsto \langle x(e_{v_{\emptyset}}),e_{v_{\emptyset}}\rangle$. One can easily check that 
\begin{equation}\label{sdlvnsl}
	\tau( u_{i_1}^{\G}\dots u_{i_n}^{\G} ) = \begin{cases}
		1 & \mbox{if } u_{i_1}^{\G}\dots u_{i_n}^{\G} = \id_{\A}, \\
		0 & \text{else.}
	\end{cases}
\end{equation}
In particular, $\tau( u_{i_1}^{\G}\dots u_{i_n}^{\G} ) = \tau( u_{i_2}^{\G}\dots u_{i_n}^{\G}u_{i_2}^{\G} )$ since $u_{i_1}^{\G}\dots u_{i_n}^{\G} = \id_{\A}$ if and only if $u_{i_2}^{\G}\dots u_{i_n}^{\G}u_{i_2}^{\G} = \id_{\A}$. Therefore, for any $x,y$ in the $*$-algebra generated by $(u_i^{\G})_{1\leq i\leq d}$, $\tau(xy) = \tau(yx)$. Since the map $\tau$ is continuous for the weak operator topology and so is the map $x\in\A\mapsto xy\in\A$, this equality is true for any $x,y\in\A$. Hence $\tau$ is a trace. Finally it is faithful since if $\tau(x^*x) = 0$, then $\langle x e_{v_{\emptyset}},x e_{v_{\emptyset}}\rangle = 0$, thus $x e_{v_{\emptyset}} = 0$, which implies that for all $i_1,\dots,i_n,j_1,\dots,j_m\in [1,2d]$,
\begin{align*}
	\langle x e_{v_{i_1,\dots,i_n}}, e_{v_{j_1,\dots,j_m}}\rangle &= \left\langle \left(u_{j_m}^{\G}\dots u_{j_1}^{\G}\right)^* x u_{i_n}^{\G}\dots u_{i_1}^{\G} e_{v_{\emptyset}}, e_{\emptyset} \right\rangle \\
	&= \tau\left( \left(u_{j_m}^{\G}\dots u_{j_1}^{\G}\right)^* x u_{i_n}^{\G}\dots u_{i_1}^{\G} \right) \\
	&= \tau\left( u_{i_n}^{\G}\dots u_{i_1}^{\G} \left(u_{j_m}^{\G}\dots u_{j_1}^{\G}\right)^* x \right) \\
	&= \left\langle u_{i_n}^{\G}\dots u_{i_1}^{\G} \left(u_{j_m}^{\G}\dots u_{j_1}^{\G}\right)^* x e_{v_{\emptyset}}, e_{\emptyset} \right\rangle \\
	&=0.
\end{align*}
Hence $x=0$ and $\tau$ is faithful. Finally, Equation \eqref{osijs} and \eqref{svdonsldkvn} are direct consequences of Equation \eqref{sdlvnsl}.

\end{proof}

More surprisingly, if the skeleton of $\G$ has cyclomatic number $1$, the operators $(u_i^{\G})_{1\leq i\leq d}$ also behaves like free Haar unitaries. 

\begin{prop}\label{lcnslnclsd}
	If $\G\in\GG_1$, then for any polynomial $P$, with $u^{\G}=(u_i^{\G})_{1\leq i\leq d}$ and $u$ a $d$-tuple of free Haar unitaries,
	$$ \norm{P(u^{\G})} \leq \norm{P(u)}. $$
\end{prop}

\begin{proof}
	First, let us remark that if $\S=(v_1,V,E)\in\SS_1$, we have
	$$ \#E-\#V+1=1. $$
	Hence $\#E=\#V$. But every vertex of $\S$ must be of degree $3$ at least unless it is the root. Since in any given graph the number of edge is equal to half of the total sum of the degree of each vertex, we have 
	$$\#E\geq \frac{1+3(\#V-1)}{2}.$$
	This implies that $\# V\geq 2$. Thus we have the following two possibilities:
	\begin{itemize}
		\item If $\#V=1$, then $V=\{v_1\}$ and $\#E=\#V=1$. Thus $\S$ consists of the root as well as one edge leaving and arriving at the root.
		\item If $\#V=2$, then $V=\{v_1,w_1\}$ and $\#E=2$. Since our graph must be connected and $v_2$ must have degree $3$, the two edges of $E$ must be respectively: one linking $v_1$ and $w_1$, and one leaving and arriving at $w_1$.
	\end{itemize}
	Thus one can view $\G^o$ as the graph
	$$ \left(v_1, \big(v_1,\dots,v_n,w_1,\dots,w_m\big), \big( [v_1,i_1,v_2],\dots,[v_{n-1},i_{n-1},v_n],[v_n,i_n,w_1],[w_1,j_1,w_2],\dots,[w_m,j_m,w_1] \big) \right), $$
	where we picked $i_l,j_l$ such that our graph is well-colored. Note that the case $n=0$ and $v_1=w_1$ corresponds to the case $\#V=1$. Therefore, independently of whether $\#V=1$ or $2$, up to a renaming of the vertices, we have that with $j_1,\dots,j_m$ as above:
	\begin{itemize}
		\item $\V$ the vertex set will consist of $w^1_{\emptyset},\dots,w^m_{\emptyset}$ as well as $w^k_{i_1,\dots,i_n}$ for $n\geq 1$, $k\in [1,m]$, $i_l\neq i_{l-1}^*$ if $l\geq 2$, and $i_1\neq j_k,j_{k-1}^*$ (with convention $j_0 = j_m$ and $j_{m+1}=j_1$),
		\item $\EE$ the set of edges will consist of $[w^1_{\emptyset},j_1,w^2_{\emptyset}],\dots, [w^m_{\emptyset},j_m,w^1_{\emptyset}]$ as well as $[w^k_{i_1,\dots,i_{n-1}},i_n,w^k_{i_1,\dots,i_n}]$ for $i_n\neq i_{n-1}^*$ if $n>1$ and $i_1\neq j_k,j_{k-1}^*$ else.
	\end{itemize}
	Concretely, $\overline{\G}$ is a cycle formed by the vertices $w^1_{\emptyset},\dots,w^m_{\emptyset}$ and each of those vertices spawns a $2d-1$ regular tree (baring the first level that only has $2d-2$ edges leaving the circle). In particular, if $v\in\V$, $[v,i_1,a_1],[a_1,i_2,a_2],\dots, [a_p,i_p,v]$ is a non-backtracking path from $v_1$ to $v_1$ that visits every vertex $w_{\emptyset}^k$, we set $H=U_{i_1}\dots U_{i_p}$. Thus,	for any reduced monomial $M$,
	\begin{align*}
		\langle M(u^{\G}) e_v, e_v \rangle &= \1_{M=1} + \sum_{g\geq 1} \1_{M \text{ is the reduced version of } H^g} \\
		&= \tau(M(u)) + \sum_{g\geq 1} \tau(M(u) (H^g(u))^*).
	\end{align*}
	The equality above remains true when $M$ is not reduced since for any family of unitary operators $v$, $M(v)=\widetilde{M}(v)$ if $\widetilde{M}$ is the reduced version of $M$. Hence by linearity, for any polynomial $P$,
	$$ \langle P(u^{\G}) e_v, e_v \rangle = \tau(M(u)) + \sum_{g\geq 1} \tau(P(u) (H^g(u))^*). $$
	Since the reduced version of $H^g$ has degree at least $g$, we get that
	\begin{equation}
		\label{skjvdnslnk}
		\left|\langle P(u^{\G}) e_v, e_v \rangle\right| \leq \deg P \times \norm{P(u)}.
	\end{equation}
	Let us now consider $x\in L^2(\V)$ of norm $1$, with finite support (i.e. $x=\sum_{v\in S}x_ve_v$ where $S\subset \V$ is finite), such that
	$$ \norm{P(u^{\G})} \leq \langle P(u^{\G}) x, P(u^{\G}) x\rangle^{1/2} +\varepsilon. $$
	By Cauchy-Schwarz
	$$ \langle P(u^{\G}) x, P(u^{\G}) x\rangle = \langle (P^*P)(u^{\G}) x, x\rangle \leq \langle (P^*P)(u^{\G}) x, (P^*P)(u^{\G})x\rangle^{1/2}. $$
	Thus for any $k\geq 1$,
	\begin{align*}
		\norm{P(u^{\G})} &\leq \left\langle (P^*P)^{2^{k-1}}(u^{\G}) x, x \right\rangle^{2^{-k}} +\varepsilon \\
		&= \left(\sum_{v,w\in S} x_vx_w \langle (P^*P)^{2^{k-1}}(u^{\G}) e_v, e_w\rangle \right)^{2^{-k}} +\varepsilon \\
		&\leq \left( (\#S)^2 \sup_{v,w\in S} \langle (P^*P)^{2^{k-1}}(u^{\G}) e_v, e_w\rangle \right)^{2^{-k}} +\varepsilon \\
		&\leq (\#S)^{2^{1-k}} \sup_{v\in S} \langle (P^*P)^{2^k}(u^{\G}) e_v, e_v\rangle^{2^{-k-1}} +\varepsilon \\
		&\leq (\#S)^{2^{1-k}} (2^{k+1}\deg P)^{2^{-k-1}} \norm{P(u)} +\varepsilon,
	\end{align*}
	where we used Equation \eqref{skjvdnslnk} in the last line. Hence by letting $k$ go to infinity, we get that $\norm{P(u^{\G})} \leq \norm{P(u)} +\varepsilon$. Hence the conclusion.
	
\end{proof}

\begin{rem}
	Note that the inequality of the previous lemma can be strict. For example, if $d=1$, and $\G=\overline{\G}=(v_1,\{v_1\},\{v_1,1,v_1\})$, then $u_1^{\G}:\C\to\C$ is simply the identity. Thus $\norm{P(u^{\G})} = |P(1)|$, but 
	$$ \norm{P(u)} = \sup_{z\in\C, |z|=1} |P(z)|. $$
\end{rem}

The reason that we introduce those operators is due to the following quantity that appears in our asymptotic expansion.

\begin{defi} \label{jdvnsdjj}
	Let $\G=(v_1,V,E)$ be a well-colored rooted graph, $u$ free Haar unitaries, $a,b\in V$, we set 
	$$ G_{\G,a,b} \deq \left\{ h=u_{i_1}\dots u_{i_n} \in \FF_d\ \middle|\ \exists x_1,\dots,x_{n-1}\in V \text{ such that } [a, i_1, x_1], [x_1, i_2, x_2],\dots, [x_{n-1}, i_n,b] \in E  \right\}. $$
	For $P\in \C\langle U,U^*\rangle$, we set 
	$$ \tau_{\G,a,b}(P) \deq \sum_{h\in G_{\G,a,b}} \tau(h^* P(u)).$$
\end{defi}

One of the difficulty that we needed to overcome was to find a way to extend $\tau_{\G,a,b}$ to more general functions, not simply polynomials. With the help of the following lemma, this is merely a consequence of functional calculus.

\begin{lemma} \label{jdvnsdjj2}
	Let $\G=(v_1,V,E)$ be a well-colored rooted graph, then for all $P\in \C^*\langle U_1,\dots,U_d\rangle$, with $e_a,e_b$ as in Definition \ref{ldvnksldkjgn},
	\begin{equation}
		\label{ksjbvnlasnc}
		\tau_{\G,a,b}(P) = \langle P\left((u^{\G})^*\right) e_b, e_a \rangle.
	\end{equation}
	where $(u^{\G})^* = (u^{\G}_{1^*},\dots,u^{\G}_{d^*})$.
\end{lemma}

\begin{proof}
	Since $(u^{\G}_{i})^{-1} = u^{\G}_{i^*}$, we have that $u^{\G}_{i_1^*}\dots u^{\G}_{i_n^*} e_b = e_a$ if and only if $e_b = u^{\G}_{i_n}\dots u^{\G}_{i_1}e_a$. But by definition of the operators $u^{\G}$, this is equivalent to the word $u_{i_1}\dots u_{i_n}$ belonging to $G_{\G,a,b}$. Hence Equation \eqref{ksjbvnlasnc} is true for any monomial, and by linearity for any polynomial.
	
\end{proof}

\section{Reformulation of linear statistics with graph enumeration methods}

\subsection{A first approach}

In order to state the main proposition of the section, we will need the following definition.

\begin{defi}
	Given a colored graph $\G=(V,E)$, for $i\in [1,d]$ we define 
	$$ l_i(\G) = \#\left(\{ [v,i,w]\ |\ v,w\in V \}\cap E\right). $$
	Note that since $[v,i^*,w] = [w,i,v]$, $l_i(\G)$ is counting every edge of color $i$ or $i^*$.
\end{defi}

Remember that the object $\G_{\PP,M})$ was defined in \ref{ldnvklsksl}.

\begin{prop}
	Let $M=U_{i_1}\dots U_{i_p} \in \C^*\langle U_1,\dots,U_d\rangle$ be a monomial of degree $p$, then 
	$$ \E\left[\tr_N\left(M(U^N)\right)\right] = \sum_{\substack{\PP \text{ a partition of } [1,p] \\ \text{such that } \G_{\PP,M} \text{ is well-colored}}} \frac{(N-l_1(\G_{\PP,M}))!\dots (N-l_d(\G_{\PP,M}))!}{(N-\#\PP)! (N!)^{d-1}} $$
\end{prop}

\begin{proof}
	
	First, with the notation $n\sim_{\PP} m$ meaning that $n$ and $m$ are in the same block of the partition $\PP$, we have
	\begin{align*}
		\E\left[\tr_N\left(M(U^N)\right)\right] &= \sum_{v_1,\dots,v_p\in [1,N]} \E\left[ (U_{i_1})_{v_1,v_2}\dots (U_{i_p})_{v_p,v_1} \right] \\
		&= \sum_{\PP \text{ a partition of } [1,p]}\ \sum_{\substack{v_1,\dots,v_p\in [1,N] \\ v_n= v_m \text{ if and only if } n\sim_{\PP} m}} \E\left[ (U_{i_1})_{v_1,v_2}\dots (U_{i_p})_{v_p,v_1} \right].
	\end{align*}
	If $\G_{\PP,M}$ is not well colored, then one can find $P,Q_1,Q_2\in\PP$ with $Q_1\neq Q_2$ as well as $i\in [1,2d]$ such that $[P,i,Q_1],[P,i,Q_2]\in E$. But thanks to Proposition \ref{kjvnsl}, we know that if $p\in P, q_1\in Q_1, q_2\in Q_2$, then $(U_i)_{v_p,v_{q_1}}(U_i)_{v_p,v_{q_2}} =0$ since $v_{q_1} \neq v_{q_2}$. This implies
	$$\E\left[ (U_{i_1})_{v_1,v_2}\dots (U_{i_p})_{v_p,v_1}\right]=0.$$ 
	Thus one can assume that $\G_{\PP,M}$ is well colored. In this case, thanks again to Proposition \ref{kjvnsl}, we have
	$$ \E\left[ (U_{i_1})_{v_1,v_2}\dots (U_{i_p})_{v_p,v_1}\right] =\frac{(N-n_1)!\dots (N-n_d)!}{(N!)^d}, $$
	where $n_i$ is the cardinality of the following set:
	$$ \{(v_l,i_l,v_{l+1})\ |\ \text{for } l\in [1,N], \text{ such that } i_l=i  \} \cup \{(v_{l+1},i_l^*,v_l)\ |\ \text{for } l\in [1,N], \text{ such that } i_l=i^*  \}. $$
	In particular, we do have $n_i = l_i(\G_{\PP,M})$. 
	Hence
	\begin{align*}
		\E\left[\tr_N\left(M(U^N)\right)\right] &= \sum_{\substack{\PP \text{ a partition of } [1,p] \\ \text{such that } \G_{\PP,M} \text{ is well-colored}}}\ \sum_{\substack{v_1,\dots,v_p\in [1,N] \\ v_n= v_m \text{ if and only if } n\sim_{\PP} m}} \E\left[ (U_{i_1})_{v_1,v_2}\dots (U_{i_p})_{v_p,v_1} \right] \\
		&= \sum_{\substack{\PP \text{ a partition of } [1,p] \\ \text{such that } \G_{\PP,M} \text{ is well-colored}}}\ \sum_{\substack{v_1,\dots,v_p\in [1,N] \\ v_n= v_m \text{ if and only if } n\sim_{\PP} m}} \frac{(N-l_1(\G_{\PP,M}))!\dots (N-l_d(\G_{\PP,M}))!}{(N!)^d} \\
		&= \sum_{\substack{\PP \text{ a partition of } [1,p] \\ \text{such that } \G_{\PP,M} \text{ is well-colored}}}\ \frac{(N-l_1(\G_{\PP,M}))!\dots (N-l_d(\G_{\PP,M}))!}{(N-\#\PP)! (N!)^{d-1}},
	\end{align*}
	
\end{proof}

The previous proposition raises the following question: For a given $M$, can you generate the same graph according to Definition \ref{isormo} for different partitions. The answer given by the following lemma is that it is impossible as long as we are working with well-colored graphs.

\begin{lemma}\label{skjcnlsnc}
	If $\G_{\PP,M}$ and $\G_{\PP',M}$ are well-colored, $\G_{\PP,M}= \G_{\PP',M}$ if and only if $\PP = \PP'$
\end{lemma}

\begin{proof}
	Indeed:
	\begin{itemize}
		\item Let $\phi:\PP\to\PP'$ be a graph isomorphism between $\G_{\PP,M}$ and $\G_{\PP',M}$. By definition, $\phi\left(\overline{1}^{\PP}\right)=\overline{1}^{\PP'}$.
		\item Let us assume that for all $m\in [1,n]$, $\phi\left(\overline{m}^{\PP}\right)=\overline{m}^{\PP'}$. We know that by construction $\left[\overline{n}^{\PP},i_n, \overline{n+1}^{\PP}\right]$ and $\left[\overline{n}^{\PP'},i_n,\overline{n+1}^{\PP'}\right]$ are edges of $\G_{\PP,M}$ and $\G_{\PP',M}$ respectively. Thus, $\left[\phi\left(\overline{n}^{\PP}\right),i_n,\phi\left(\overline{n+1}^{\PP}\right)\right] = \left[\overline{n}^{\PP'},i_n,\phi\left(\overline{n+1}^{\PP}\right)\right]$ is also an edge of $\G_{\PP',M}$. Therefore, since our graphs are well-colored, this implies that $\phi\left(\overline{n+1}^{\PP}\right) = \overline{n+1}^{\PP'}$.
		\item By induction, this implies that for all $n\in [1,p]$, $\phi\left(\overline{n}^{\PP}\right)=\overline{n}^{\PP'}$. Thus if $n$ and $m$ are in the same block of $\PP$, i.e. $\overline{m}^{\PP} = \overline{n}^{\PP}$, we have $\overline{m}^{\PP'}=\phi\left(\overline{m}^{\PP}\right) =\phi\left(\overline{n}^{\PP}\right)=\overline{n}^{\PP'}$: $n$ and $m$ are in the same block of $\PP'$. Hence two integers are in the same block in the partition $\PP$ if and only if they are in the same block in the partition $\PP'$. This means that $\PP=\PP'$.
		
	\end{itemize}
\end{proof}

\noindent As a direct corollary, we get the following result:

\begin{prop}\label{1st}
		Let $M=U_{i_1}\dots U_{i_p} \in \C^*\langle U_1,\dots,U_d\rangle$ be a monomial, then 
\begin{align*}
	\E\left[\tr_N\left(M(U^N)\right)\right] &= \sum_{\G \text{ rooted well colored graph}} \1_{\exists \PP \text{ such that } \G_{\PP,M}=\G} \frac{(N-l_1(\G))!\dots (N-l_d(\G))!}{(N-\#\PP)! (N!)^{d-1}}.
\end{align*}

\end{prop}

\subsection{Identifying which graphs can be generated by $\G_{\PP,M}$}

In Proposition \ref{1st}, we expressed moments of random permutation matrices as a sum of simple term indexed by rooted well colored graphs. Thus our next step is to understand when exactly one can find a partition $\PP$ such that $\G_{\PP,M}=\G$. To do so we need to introduce the notion of $\S$-monomial. As we shall see later, given $M$ an $\S$-monomial, we can classify the graphs generated by $\G_{\PP,M}$.

%
%

\begin{defi}
	Given $\S=(v_1,V,E)$ a skeleton, $u$ a $d$-tuple of free Haar unitaries, we say that $h\in \mathbf{F}_d^{E}$ is an $\S$-tuple if:
	\begin{itemize}
		\item for all $(a,i,j,b)\in E$, $h_{(b,j^*,i^*,a)} = \left(h_{(a,i,j,b)}\right)^*$,
		\item for all $(a,i,j,b)\in E$, the first letter of $h_{(a,i,j,b)}$ as a reduced word is $u_i$ and the last is $u_j$.
	\end{itemize}
	An $\S$-monomial associated to $h$, starting in $a_1$ and ending in $a_{m+1}$ is a monomial $H$ such that
	$$ H(u)\deq h_{a_1,i_1,j_1,a_2} h_{a_2,i_2,j_2,a_3}\dots h_{a_{m-1},i_{m-1},j_{m-1},a_m} h_{a_m,i_m,j_m,a_{m+1}}. $$
	We say that $H$ is
	\begin{itemize}
		\item \textbf{(non-backtracking)} if for all $n\in [1,m-1]$, $(a_{n+1},i_{n+1},j_{n+1},a_{n+2})\neq (a_{n+1},j_n^*,i_n^*,a_n)$.
		\item \textbf{(surjective)} if every edge of $\S$ is visited, i.e.
		$$ \{ (a_n,i_n,j_n,a_{n+1})\ |\ 1\leq n\leq m  \} = E. $$
		\item \textbf{(rooted)} if $a_1=a_{m+1}=v_1$.
	\end{itemize}
\end{defi}

Note that if $\deg(v_1)=1$, then given $(v_1,i,j,b)$ the unique edge leaving the root, the non-backtracking condition implies that for all $n\in [2,m-1]$,
$$ (a_n,i_n,j_n,a_{n+1}) \neq (v_1,i,j,b) \text{ or } (b,j^*,i^*,v_1). $$
Indeed one cannot arrive to $v_1$ and then leave through a different edge.

In the next proposition, we establish a link between $\S$-tuples and well colored rooted graph with skeleton $\S$.

\begin{lemma}\label{lsdvnsnkwn}
	Let $\S=(v_1,V,E)$ be a skeleton, $h$ an $\S$-tuple, then we define the well colored rooted graph $\G_{\S,h}=(v_1,V_{\S,h},E_{\S,h})$ by the following process:
	\begin{itemize}
		\item First we set $ V_{\S,h} = V$, and $E_{\S,h}=\emptyset$.
		\item For each $h_{(v,i,j,w)} = u_{i_1}\dots u_{i_n}$, add new vertices $a_1^{v,i,j,w,h},\dots,a_{n-1}^{v,i,j,w,h}$ to $V_{\S,h}$ and the edges $$[a_0^{v,i,j,w},i_1,a_1^{v,i,j,w}],\dots,[a_{n-1}^{v,i,j,w.h},i_n,a_n^{v,i,j,w.h}]$$ to $E_{\S,h}$ (with convention $a_0^{v,i,j,w.h}=v$ and $a_n^{v,i,j,w.h}=w$).
	\end{itemize}
	Then the map $h\mapsto \G_{\S,h}$ defines a bijection between the set of $\S$-tuples and the one of well colored rooted graph with skeleton $\S$.
\end{lemma}

\begin{proof}
	The fact that this map is well-defined and surjective is clear from the definitions. Let us check the injectivity. Let $h$ and $h'$ be such that $\G_{\S,h}$ and $\G_{\S,h'}$ are isomorphic, and let $\phi: V_{\S,h}\to V_{\S,h'}$ be the isomorphism. We proceed by induction:
	\begin{itemize}
		\item By definition of a graph isomorphism, $\phi(v_1)=v_1$.
		\item If for some edge $(v,i,j,w)$ in the skeleton, $\phi(a_0^{v,i,j,w,h}) = a_0^{v,i,j,w,h'}$, then $v= a_0^{v,i,j,w,h}$ is a vertex of the skeleton, in which case we know by construction that $[a_0^{v,i,j,w,h},i,a_1^{v,i,j,w,h}]$ is an edge in $\G_{\S,h}$, thus $[a_0^{v,i,j,w,h'},i,\phi(a_1^{v,i,j,w,h})]$ must be an edge in $\G_{\S,h'}$. Besides, by construction, $[a_0^{v,i,j,w,h'},i,a_1^{v,i,j,w,h'}]$ must also be an edge in $\G_{\S,h'}$. Since our graph are well colored, this implies $\phi(a_1^{v,i,j,w,h}) = a_1^{v,i,j,w,h'}$. Besides, this also implies that $h_{(v,i,j,w)} = u_i k$ and $h_{(v,i,j,w)}' = u_i k'$ for some reduced words $k$ and $k'$ which do not start by $u_i^*$.
		\item We assume that for some edge $(v,i,j,w)$ in the skeleton, and $m>0$, $h_{(v,i,j,w)} = u_{i_1}\dots u_{i_m} k$ as well as $h_{(v,i,j,w)}' = u_{i_1}\dots u_{i_m} k'$ for some reduced words $k$ and $k'$ which do not start by $u_{i_m}^*$. Besides, for every $l\in [0,m]$, we also assume $\phi(a_l^{v,i,j,w,h}) = a_l^{v,i,j,w,h'}$, and that $a_m^{v,i,j,w,h}$ is not a vertex of the skeleton. Since $a_m^{v,i,j,w,h}$ is not a vertex of the skeleton, one can write $k=u_{i_{m+1}} g$ for some reduced word $g$ which do not start by $u_{i_{m+1}}^*$. The number of neighbor of a vertex is conserved by graph isomorphism, thus $a_m^{v,i,j,w,h'}$ is not a vertex of the skeleton either, hence one can also write $k'=u_{i_{m+1}'} g'$ for some reduced word $g'$ which do not start by $u_{i_{m+1}'}^*$. Consequently, $[a_m^{v,i,j,w,h},i_{m+1},a_{m+1}^{v,i,j,w,h}]$ must be an edge of $\G_{\S,h}$, hence $[a_m^{v,i,j,w,h'},i_{m+1},\phi(a_{m+1}^{v,i,j,w,h})]$ must be an edge of $\G_{\S,h'}$. However, there are only two edges going to or leaving $a_m^{v,i,j,w,h'}$:
		$$ [a_{m-1}^{v,i,j,w,h'},i_{m},a_{m}^{v,i,j,w,h'}] \text{  and  } [a_m^{v,i,j,w,h'},i_{m+1}',a_{m+1}^{v,i,j,w,h'}]. $$
		Thus, either
		$$ [a_m^{v,i,j,w,h'},i_{m+1},\phi(a_{m+1}^{v,i,j,w,h})] = [a_{m}^{v,i,j,w,h'}, i_{m}^* ,a_{m-1}^{v,i,j,w,h'}], $$
		$$ \text{or } [a_m^{v,i,j,w,h'},i_{m+1},\phi(a_{m+1}^{v,i,j,w,h})] = [a_m^{v,i,j,w,h'},i_{m+1}',a_{m+1}^{v,i,j,w,h'}]. $$
		But one cannot have $\phi(a_{m+1}^{v,i,j,w,h}) = a_{m}^{v,i,j,w,h'}$ since $\phi(a_{m}^{v,i,j,w,h}) = a_m^{v,i,j,w,h'}$ and $\phi$ is a bijection, thus for the first equation to hold you must have $i_{m+1}= i_{m}^*$ which is in contradiction with our assumptions. Thus $i_{m+1}=i_{m+1}'$ and $\phi(a_{m+1}^{v,i,j,w,h}) = a_{m+1}^{v,i,j,w,h'}$.
	\end{itemize}
	Thus by induction, we get that for every edge $(v,i,j,w)$ in the skeleton, $h_{(v,i,j,w)} = h_{(v,i,j,w)}'$, hence the injectivity.
\end{proof}

We can now state the final proposition of this subsection that identify monomials such that there exists some partition $\PP$ such that $\G_{\PP,M}=\G_{\S,h}$.
\begin{lemma}\label{wefkjnso}
	Given $\S$ a skeleton and $h$ an $\S$-tuple, $M$ a reduced monomial, there exists a partition $\PP$ such that $\G_{\PP,M}=\G_{\S,h}$ if and only if $M$ is a non-backtracking surjective rooted $\S$-monomial associated to $h$.
\end{lemma}

\begin{proof}
	
	Let us fix $M=U_{i_1}\dots U_{i_p}$, $\G_{\S,h} = (v_1,V,E)$. There exists an isomorphism $\phi$ between $\G_{\PP,M}$ and $\G_{\S,h}$ if and only if there exists $v_2,\dots,v_p\in V$ such that with convention $v_{p+1}=v_1$, for all $n\in [1,p]$, $ [v_n,i_l,v_{n+1}] \in E$, and
	$$ E = \{ [v_n,i_n,v_{n+1}]\ |\ 1\leq n\leq p \}. $$
	
	Indeed, by definition of a graph isomorphism, if $\phi$ exists, then $\phi(\overline{1}^{\PP})$ must be the root, and if $v_n=\phi(\overline{n}^{\PP})$, we must have $[v_n,i_n,v_{n+1}]\in E$. Besides, since the set of edges of $\G_{\PP,M}$ is
	$$ \left\{ \left[\overline{n}^{\PP},i_n,\overline{n+1}^{\PP}\right]\ \middle|\ \text{ for } n\in [1,p] \right\}, $$
	we have that $E$ is equal to the image of the set above by $\phi$ which is precisely $\{ [v_l,i_l,v_{l+1}]\ |\ 1\leq l\leq p \}$.
	
	On the contrary, if there exists $v_2,\dots,v_{n-1}\in V$ such that for all $l\in [1,p]$, $ [v_l,i_l,v_{l+1}] \in E$ and $E = \{ [v_l,i_l,v_{l+1}]\ |\ 1\leq l\leq p \}$, then we can simply define the partition $\PP$ by
	$$ n\sim_{\PP} m \text{ if and only if } v_n=v_m, $$
	and fix $\phi(\overline{n}^{\PP}) = v_n$. Then $\phi$ will be a graph isomorphism between $\G_{\PP,M}$ and $\G_{\S,h}$. 
	
	Besides, ``there exists $v_2,\dots,v_p\in V$ such that with convention $v_{p+1}=v_1$, for all $n\in [1,p]$, $ [v_n,i_l,v_{n+1}] \in E$, and $ E = \{ [v_n,i_n,v_{n+1}]\ |\ 1\leq n\leq p \}$'' is simply a reformulation of $M$ being a non-backtracking surjective rooted $\S$-monomial associated to $h$. In particular, the non-backtracking part will always be satisfied since we assumed that $M$ was reduced.
	
\end{proof}

\subsection{A second approach}

The aim of this subsection is to combine the results of the previous tow subsections. First note that we have the following lemma.

\begin{lemma}\label{tricsv}
	If $g\in\F_d$, we set $l_i(g)$ the number of times $u_i$ or $u_i^*$ appears when $g$ is written as a reduced word. Given $\S=(v_1,V,E)$ a skeleton and $h$ an $\S$-tuple, we have 
	\begin{itemize}
		\item $l_i(\G_{\S,h}) = \sum_{e\in E} l_i(h_e) $,
		\item $\# V_{\S,h} = \# V + \sum_{e\in E, 1\leq i\leq d} l_i(h_e) - \# E$.
	\end{itemize}
	Moving forward, we denote $l_i(h) \deq l_i(\G_{\S,h})$.
\end{lemma}

Thus we get the following intermediary result.

\begin{prop}\label{2nd}
	
	Given $P$ a polynomial, $u$ a tuple of free Haar unitaries, we have	
	\begin{align} \label{ksjdvb}
		&\E\left[\tr_N\left(P(U^N)\right)\right] \\
		&= \sum_{\substack{\S=(v_1,V,E) \text{ skeleton}, \\ h\in \mathbf{F}_d^E \text{ an } \S-\text{tuple}}}\ \sum_{\substack{H \text{ non-backtracking surjective } \\ \text{rooted } \S-\text{monomial} \\ \text{associated to } h}} \tau( H(u)^* P(u)) \frac{(N-l_1(h))!\dots (N-l_d(h))!}{(N- \# V -\sum_{i=1}^d l_i(h) + \# E)! (N!)^{d-1}}. \nonumber
	\end{align}
	
\end{prop}

\begin{proof}
	
	First, thanks to Lemma \ref{labiso} and \ref{lsdvnsnkwn}, combined with Proposition \ref{1st}, we have that for any reduced monomial $M$,
	\begin{align*}
		\E\left[\tr_N\left(M(U^N)\right)\right] &= \sum_{\substack{\S=(v_1,V,E) \text{ skeleton}, \\ h\in \mathbf{F}_d^E \text{ an } \S-\text{tuple}}}\ \1_{\exists \PP \text{ such that } \G_{\PP,M}=\G_{\S,h}} \frac{(N-l_1(\G_{\S,h}))!\dots (N-l_d(\G_{\S,h}))!}{(N-\#V_{\S,h})! (N!)^{d-1}}.
	\end{align*}
	Thanks to Lemma \ref{tricsv}, we immediately get that
	\begin{align*}
		\E\left[\tr_N\left(M(U^N)\right)\right] &= \sum_{\substack{\S=(v_1,V,E) \text{ skeleton}, \\ h\in \mathbf{F}_d^E \text{ an } \S-\text{tuple}}}\ \1_{\exists \PP \text{ such that } \G_{\PP,M}=\G_{\S,h}} \frac{(N-l_1(h))!\dots (N-l_d(h))!}{(N- \# V -\sum_{i=1}^d l_i(h) + \# E)! (N!)^{d-1}}.
	\end{align*}
	Thanks to Lemma \ref{wefkjnso}, we know that there exists a partition $\PP$ such that $\G_{\PP,M}=\G_{\S,h}$ if and only if $M$ is a non-backtracking surjective rooted $\S$-monomial associated to $h$. Since our graphs are well colored, two non-backtracking rooted $\S$-monomials associated to an $\S$-tuple $h$ can only be equal as reduced words if the sequence of edges of the skeleton used to build them is the same. Since we assumed that $M$ was reduced, we have
	$$ \1_{\exists \PP \text{ such that } \G_{\PP,M}=\G_{\S,h}} = \sum_{\substack{H \text{ a non-backtracking surjective } \\ \text{rooted } \S-\text{monomial} \\ \text{associated to } $h$}} \1_{M=H}. $$
	Besides, we have $\tau(H(u)^*M(u)) = \1_{M=H}$, thus Equation \eqref{ksjdvb} holds for $P$ a reduced monomial. However, if $M$ is the reduced version of a monomial $P$, then 
	$$ \E\left[\tr_N\left(P(U^N)\right)\right] = \E\left[\tr_N\left(M(U^N)\right)\right],$$
	and for any monomial $H$,
	$$ \tau( H(u)^* P(u)) = \tau( H(u)^* M(u)). $$
	Thus Equation \eqref{ksjdvb} holds for any monomials, and by linearity for any polynomial.
	
\end{proof}

\subsection{Reformulation of the coefficients}

The next step is to understand how to control the following linear map. More precisely, we want to extend it to smooth functions.
\begin{defi}\label{skjvnslkdkgn}
	Given $\S$ a skeleton and $h$ an $\S$-tuple, we set
	$$ \nu_{\S,h}: P\mapsto \sum_{\substack{H \text{ non-backtracking surjective } \\ \text{rooted } \S-\text{monomial} \\ \text{associated to } h}} \tau( H(u)^* P(u)).$$
\end{defi}
To do so we first need the following lemma.

\begin{lemma} \label{sljvnlsndhg}
	Given $h_1,\dots,h_{m} \in \FF_d$ reduced words such that:
	\begin{itemize}
		\item $h_1$ is not the empty word,
		\item the word $h_1\dots h_{m}$ is reduced,
		\item if $h_k\neq e$, its last variable is $u_{i_k}$, else we set $i_k=i_{k-1}$.
	\end{itemize}
	Then for any polynomial $P$,
	\begin{equation}
		\label{skjdvns}
		\tau((h_1\dots h_{m})^*M(u)) = \tau^{\otimes m}\left( h_1^*\otimes \dots\otimes h_{m}^*\times \delta_{i_1,\dots,i_{m-1}}M(u) \right),
	\end{equation}
	where
	$$ \delta_{a_1,\dots,a_l} \deq \left(\delta_{a_1,\dots,a_{l-1}}\otimes\id\right) \circ \delta_{a_l} $$
	is defined by induction.
	
\end{lemma}

\begin{proof}
	
	Let us first assume that $M=U_{l_1}\dots U_{l_p}$ is a reduced monomial. We proceed by induction on $m$. For $m=2$, we have
	\begin{align*}
		\tau^{\otimes 2}\left( h_1^*\otimes h_{2}^*\times \delta_{i_1}M \right) = &\ \sum_{n=1}^p \1_{l_n=i_1} \tau(h_1^* u_{l_1} \dots u_{l_n})\ \tau(h_2^* u_{l_{n+1}} \dots u_{l_p}) \\
		& - \sum_{n=1}^p \1_{l_n=i_1^*} \tau(h_1^* u_{l_1} \dots u_{l_{n-1}})\ \tau(h_2^* u_{l_n} \dots u_{l_p}).
	\end{align*} 
	But we assumed that $h_1 h_2$ was a reduced word and therefore that the first variable of $h_2$ is not the adjoint of the last variable of $h_1$, thus it is not $u_{i_1}^*$. Thus $ h_2^* u_{l_n} \dots u_{l_p}$ cannot reduce to the identity if $l_n=i_1^*$, hence 
	\begin{align*}
		\tau^{\otimes 2}\left( h_1^*\otimes h_{2}^*\times \delta_{i_1}M \right) = &\ \sum_{n=1}^p \1_{l_n=i_1} \tau(h_1^* u_{l_1} \dots u_{l_n})\ \tau(h_2^* u_{l_{n+1}} \dots u_{l_p}).
	\end{align*} 
	For the right hand side of the equation above to be non-zero, we must be able to find $n$ such that $l_n=i_1$, $u_{l_1} \dots u_{l_n} = h_1$, and $u_{l_{n+1}} \dots u_{l_p} = h_2$. In particular, we must have $M(u)=h_1h_2$. Besides, if such an $n$ exist, then it must be unique since otherwise we can find $m<n$ such that
	$$ h_1 = u_{l_1} \dots u_{l_n} \text{  and  } h_1 = u_{l_1} \dots u_{l_m}, $$
	which implies that $u_{l_{m+1}}\dots u_{l_m} = e$ and contradicts our assumption that $M$ is reduced. Thus we get that $\tau^{\otimes 2}\left( h_1^*\otimes h_{2}^*\times \delta_{j_1}M \right)$ equal $0$ if $M(u)\neq h_1h_2$ and $1$ otherwise. This is precisely Equation \eqref{skjdvns} for $m=2$.
	
	Let us now assume that Equation \eqref{skjdvns} holds for an arbitrary $m\geq 2$ and any reduced monomial $M$. If we write 
	$$ \delta_{i_{m}}M = \sum_s A_s\otimes B_s $$
	for some monomials $A_s, B_s$, then thanks to our induction assumption,
	\begin{align*}
		&\tau^{\otimes m+1}\left( h_1^*\otimes \dots\otimes h_{m+1}^*\times \delta_{i_1,\dots,i_{m}}M(u) \right) \\
		&= \tau^{\otimes m+1}\left( h_1^*\otimes \dots\otimes h_{m+1}^*\times \left(\delta_{i_1,\dots,i_{m-1}} \otimes \id\right) \circ \delta_{i_{m}}M(u) \right) \\
		&= \sum_s\ \tau^{\otimes m} \left(h_1^*\otimes \dots\otimes h_{m}^*\times \delta_{i_1,\dots,i_{m-1}}A_s(u)\right) \tau( h_{m+1}^* B_s(u)) \\
		&= \sum_s\ \tau( (h_1\dots h_{m})^* A_s(u)) \tau( h_{m+1}^* B_s(u)) \\
		&= \tau\left( (h_1\dots h_{m})^*\otimes h_{m+1}^* \times \delta_{i_{m}}M(u)\right).
	\end{align*}
	By using the case $m=2$ again, we get that
	$$ \tau^{\otimes m+1}\left( h_1^*\otimes \dots\otimes h_{m+1}^*\times \delta_{i_1,\dots,i_{m}}M(u) \right) = \tau((h_1\dots h_{m+1})^*M(u)).$$
	Hence the conclusion by induction, using Lemma \ref{skgvjbnslmv} to remove the assumption of $M$ being reduced, and finally linearity.
	
\end{proof}

Thus we can now combine Lemma \ref{sljvnlsndhg} and \ref{jdvnsdjj2} to reformulate $\nu_{\S,h}$. 

\begin{lemma}\label{kdjnvkss}
	
	If $\S=(v_1,\V,\EE)\in \SS_m$, the map $\nu_{\S,h}$ is the sum of at most $(2(d-1))^{\#\EE}(2\#\EE)^{2\#\EE+1}$ maps of the form
	\begin{equation}
		\label{skdjvbskdvn}
		P\mapsto \epsilon \times \left(\bigotimes_{i=1}^k\  \langle h_{e_i} | \otimes \kappa_i \right)\circ \delta_I P, 
	\end{equation}
	where 
	\begin{itemize}
		\item $\epsilon= 1$ or $-1$,
		\item $k\in [\#\EE,2\#\EE]$, and $I\in [1,2d]^{2k-1}$ does not depend on $h$,
		\item $e_1,\dots,e_L\in \EE $ are such that each element of $\EE$ appears at least once and at most twice,
		\item $ \langle h | : Q \mapsto \tau(h^* Q(u))$ where $u$ is a $d$-tuple of free Haar unitaries,
		\item $\kappa_i$ is a map $\tau_{\G,a,b}$ from Definition \ref{jdvnsdjj} and Lemma \ref{jdvnsdjj2} for some graph $\G\in\GG_p$ with $p\leq m$.

	\end{itemize}

	
\end{lemma}

\begin{proof}

	To begin with, let us describe what an $\S$-monomial looks like. If $H$ is a non-backtracking rooted surjective $\S$-monomial such that $H(u)=h_{e_1}\dots h_{e_k}$ where $e_1,\dots,e_k\in \EE$, we define $\L(H) \deq \L_k(H)$ by induction:
	\begin{itemize}
		\item Set $\L_1(H) = (e_1)$.
		\item If $e_{i+1}$ already appears twice in $\L_i(H)$, then set $\L_{i+1}(H) = \L_i(H)$, otherwise set $\L_{i+1}(H) = (\L_i(H), e_{i+1})$.
	\end{itemize}
	If $L$ is a list of elements of $\EE$ such that each edge appears at list once and at most twice, we define 	
	$$ \nu_{\S,h,L}: P\mapsto \sum_{\substack{H \text{ non-backtracking, surjective, } \\ \text{rooted } \S-\text{monomial associated} \\ \text{ to } h \text{ such that } \L(H)=L}} \tau( H(u)^* P(u)). $$
	Since if $\L(H)\neq \L(H')$, then necessarily $H\neq H'$, we have that $\nu_{\S,h}$ is the sum of $\nu_{\S,h,L}$ over every possible $L$. One can upper bound the number of possible $L$ by $(2\#\EE)^{2\#\EE+1}$. Thus, we must now show that for any given $L$, $\nu_{\S,h,L}$ is the sum of at most $(2(d-1))^{\#\EE}$ maps as in Equation \eqref{skdjvbskdvn}. To do so we begin with the following description. 
	
	\begin{lemma}\label{skjdvbskn}
		The set of rooted surjective non-backtracking $\S$-monomial $H$ such that $\L(H) = (e_1,\dots,e_k)$, is equal to the set of monomials $H$ such that
		$$ H(u) = h_{e_1} M_{\S_1} h_{e_2} M_{\S_2} \dots M_{\S_{k-1}} h_{e_k} M_{\S_k}, $$ 
		where 
		\begin{itemize}
			\item $\S_i$ is the graph obtained by removing every edge of $\S$ that was not listed twice yet in $(e_1,\dots,e_i)$, and every vertex that is not in the connected component,
			\item $M_{\S_i}$ can be any non-backtracking $\S_i$-monomial starting from the last arrival vertex of $e_i$ and ending at the departure vertex of $e_{i+1}$ (with convention $e_{k+1}=e_1$),
			\item the first edge of $M_{\S_i}$ is not $e_i^*$,
			\item if $e_{i+1}=e_i^*$, then $M_{\S_i}$ is not the identity.
		\end{itemize}
	\end{lemma}
	Note that necessarily $\S_i$ belongs to $\SS_p$ for $p\in [0,m]$. Indeed, whenever we remove an edge we only decrease the cyclomatic number. And when we remove a vertex, since we also remove edges linking this vertex to other vertices (and such an edge must exist since our graphs are connected), we still do not increase the cyclomatic number.
	
	Thus, we have that
	$$ \nu_{\S,h,L}(P) = \sum_{H_i\in \H_i,\ 1\leq i\leq k} \tau\left((h_{e_1} H_1(u) h_{e_2} H_2(u) \dots H_{k-1}(u) h_{e_k} H_k(u) )^* P(u)\right), $$	
	where $\H_i$ is the set of non-backtracking $\S_i$-monomials starting from the arrival vertex of $e_i$ and ending at the departure vertex of $e_{i+1}$, where we also have that the first edge of this $\S_i$-monomials is not $e_i^*$, and if $e_{i+1}=e_i^*$, then $1$ does not belong to $\H_i$. In particular, the word $h_{e_1} H_1(u) h_{e_2} H_2(u) \dots H_{k-1}(u) h_{e_k} H_k(u)$ is reduced, therefore one can use Lemma \ref{sljvnlsndhg}. As a consequence, we have
	\begin{equation}
		\label{skjdvnskn}
		\nu_{\S,h,L}(P) = \sum_{I\in \I} \sum_{H_i\in \H_i^I,\ 1\leq i\leq k} \tau^{\otimes 2k}\left( h_{e_1}^*\otimes H_1(u)^* \otimes \dots\otimes h_{e_k}^* \otimes H_k(u)^* \times \delta_{I}P(u) \right),
	\end{equation}
	where $\I\subset [1,2d]^{2k-1}$ contains every $2k-1$-tuple such that the $2j-1$-th element is the last variable of $h_{e_j}$, and the $2j$-th one can be any element of $[1,2d]$ which is not the adjoint of the first variable of $h_{e_{j+1}}$. Note that this choice of $I$ is independent of the $\S$-tuple $h$ since for all $e\in\EE$, the last variable of $h_e$ is determined by $e$. Finally, $\H_i^I$ is the set of element of $\H_i$ such that their last variable is $U_{I_j}$. 
	
	Let us assume that $P=U_{a_1}\dots U_{a_n}$ is a reduced monomial, then for some integers $l_s$, we have (up to a possible $-1$ sign) that
	$$\delta_I P = U_{a_1}\dots U_{a_{l_1}} \otimes U_{a_{l_1+1}}\dots U_{a_{l_2}}\otimes \dots \otimes U_{a_{l_{2k-1}}}\dots U_{a_n}. $$
	For all $g\in \FF_d$ such that as a reduced word the first variable of $g$ is the adjoint of the last one of $h_{e_1}$, then either 
	$$ \tau(h_{e_1}^* u_{a_1}\dots u_{a_{l_1}}) = 0 \quad \text{or}\quad \tau(g^* u_{a_{l_1+1}}\dots u_{a_{l_2}}) = 0. $$
	Indeed, if $h_{e_1}= u_{a_1}\dots u_{a_{l_1}}$, then the last variable of $h_{e_1}$ is $U_{a_{l_1}}$. Since $P$ is reduced, $U_{a_{l_1+1}}$ cannot be the adjoint of the last variable of $h_{e_1}$ (which is also the first of $g$), and therefore $\tau(g^* u_{a_{l_1+1}}\dots u_{a_{l_2}}) = 0$. 
	
	Similarly, for all $g\in \FF_d$ such that as a reduced word the last variable of $g$ is not $u_{I_2}$, then either 
	$$  \tau(g^* u_{a_{l_1+1}}\dots u_{a_{l_2}}) = 0 \quad \text{or}\quad \tau(h_{e_2}^* u_{a_{l_2+1}}\dots u_{a_{l_3}}) = 0. $$
	Indeed, if $h_{e_2}= u_{a_{l_2+1}}\dots u_{a_{l_3}}$, then the first variable of $h_{e_2}$ is $u_{a_{l_2+1}}$. Since we took the non-commutative differential with respect to $U_{I_2}$, either $a_{l_2}=I_2$ or $a_{l_2+1}^*=I_2$. But we assumed that $I_2$ was never the adjoint of the first variable of $h_{e_2}$, thus if $h_{e_2}= u_{a_{l_2+1}}\dots u_{a_{l_3}}$ we must have $a_{l_2}=I_2$ and therefore $\tau(g^* u_{a_{l_1+1}}\dots u_{a_{l_2}}) = 0$.

	Consequently, coupled with Lemma \ref{skgvjbnslmv}, Equation \eqref{skjdvnskn} can be simplified into 
	\begin{equation}
		\nu_{\S,h,L}(P) = \sum_{I\in \I} \sum_{H_i\in \H_i,\ 1\leq i\leq k} \tau^{\otimes 2k}\left( h_{e_1}^*\otimes H_1(u)^* \otimes \dots\otimes h_{e_k}^* \otimes H_k(u)^* \times \delta_{I}P(u) \right),
	\end{equation}
	where now $\H_i$ is the set of non-backtracking $\S_i$-monomials starting from the last arrival vertex of $e_i$ and ending at the departure vertex of $e_{i+1}$, and if $e_{i+1}=e_i^*$, then $1$ does not belong to $H_i$. If $e_{i+1}\neq e_i^*$, then as in Definition \ref{jdvnsdjj}, with $a_i$ the arrival vertex of $e_i$ and $b_i$ the departure vertex of $e_{i+1}$, we have for any polynomial $Q$,
	$$ \sum_{H_i\in \H_i} \tau\left( H_i(u) Q(u) \right) = \tau_{\G_{\S_i,h},a_i,b_i}(Q).$$
	And similarly if $e_{i+1}=e_i^*$, then 
	$$ \sum_{H_i\in \H_i} \tau\left( H_i(u) Q(u) \right) = \tau_{\G_{\S_i,h},a_i,b_i}(Q) - \tau(Q(u)).$$
	Since $\#\I = (d-1)^{\#\EE}$, one can write $\nu_{\S,h,L}$ as the sum of at most $(2(d-1))^{\#\EE}$ maps as in Equation \eqref{skdjvbskdvn}. Hence the conclusion.
\end{proof}

\subsection{Adding differentials}

The next step is to understand what happens when we add a polynomial in $l_1(h),\dots, l_d(h)$ (see Lemma \ref{tricsv}).
\begin{defi}
	Given $\S$ a skeleton and $h$ an $\S$-tuple, we set
	$$ \nu_{\S,h,n_1,\dots,n_d}: P\mapsto \sum_{\substack{H \text{ non-backtracking surjective } \\ \text{rooted } \S-\text{monomial} \\ \text{associated to } h}} \tau( H(u)^* P(u))\times l_1(h)^{n_1}\dots l_d(h)^{n_d}.$$
\end{defi}
To do so we first need the following lemma.

\begin{lemma}\label{skjvdcnslvnc}
	Let $l_i(M)$ be the degree of the reduced word $M$ with respect to the variables $U_i$ and $U_i^*$. Then if $Q=\sum_{M \text{ monomial}} c_M M$, we set
	$$ L_{i}(Q) \deq \sum_{M\in \FF_d} c_M \times l_{i}(M) \times M,$$
	$$ \Delta_i Q \deq m\circ (\delta_i\otimes \id + \id\otimes\delta_i ) \circ\delta_i, $$
	where $m(A\otimes B\otimes C) = AC \tau(B(u))$ with $u$ free Haar unitaries. Then
	$$ L_{i} = \Delta_{i}. $$
\end{lemma}

\begin{proof}
	
	By linearity of $L_{i}$ and $\Delta_i$, we can assume that $Q$ is a monomial. Let us first assume that it is reduced. Then
	$$ \delta_i M  = \sum_{Q=AU_iB} AU_i\otimes B - \sum_{Q=AU_i^*B} A\otimes U_i^*B, $$
	$$ (\delta_i\otimes \id + \id\otimes\delta_i)\circ \delta_i M  = \sum_{Q=AU_iB} AU_i\otimes1\otimes B + \sum_{Q=AU_i^*B} A\otimes 1\otimes U_i^*B + \sum_j A_j\otimes B_j\otimes C_j, $$
	where $A_j, B_j, C_j$ are reduced words such that $B_j\neq 1$. This is due to the fact that we assumed that $Q$ was reduced, therefore if $Q=AU_iB$ then one can write $B=U_jC$ where $j\neq i^*$, hence $\id\otimes\delta_i (B) = \sum_l S_l\otimes T_l$ where the reduced length of $S_l$ is always positive. Similarly if $Q=AU_i^*B$ then one can write $A=CU_j$ where $j\neq i$, hence $\delta_i\otimes\id (A) = \sum_l S_l\otimes T_l$ where the reduced length of $T_l$ is always positive.
	Since if $B_j$ is a reduced word such that $B_j\neq 1$, then $\tau(B_j(u))=0$, we get that 
	$$ \Delta_i Q = \sum_{Q=AU_iB} AU_i B + \sum_{Q=AU_i^*B} A U_i^*B = l_i(Q)\times Q. $$
	Finally, thanks to Lemma \ref{skgvjbnslmv}, we do not need to assume that $Q$ is reduced.
	
\end{proof}

Thus adding a polynomial in $l_1(h),\dots, l_d(h)$ amounts to adding non-commutative differentials. Before we state the main lemma of this subsection, we define the following norms that will be useful to define our estimates.

\begin{defi}\label{normdiff}
	
	Given $P\in \C^*\langle U_1,\dots,U_d\rangle$, we set
	\begin{equation}
			\norm{P}_{\GG,m} = \max\left( |P(1)|, \sup_{p\in[0,m],\ \G\in\GG_p} \norm{P(u^{\G})}\right),
		\end{equation}
	and for $Q\in \C^*\langle U_1,\dots,U_d\rangle^{\otimes n}$ where $n$ can be any positive integers, 
	\begin{equation}
			\norm{Q}_{\GG,m} = \inf_{Q=\sum_{ s=1}^k A^s_1\otimes\dots\otimes A^s_n} \norm{A^s_1}_{\GG,m}\dots \norm{A^s_m}_{\GG,m},
	\end{equation}
	where the infimum is over all possible ways of writing $Q$ as a finite sum of simple tensors. Finally, if $P\in \C^*\langle U_1,\dots,U_d\rangle$, we set
	\begin{equation}
		\norm{Q}_{\GG,m,k} = \sup_{D\in \D_k} \norm{D Q}_{\GG,m},
	\end{equation}
	where $\D_k$ is defined by induction by 
	$$ \D_1 = \{ \delta_i\ |\ i\in [1,2d] \}, $$
	$$ \D_{k} = \left\{ \left(\id^{\otimes l-1}\otimes \delta_i\otimes \id^{k-l}\right)\circ D\ |\ i\in [1,2d], l\in [1,k], D\in \D_{k-1} \right\}. $$
\end{defi}

We now have the right definition of the topology which makes our distributions continuous. continuous 

\begin{prop}\label{kjvnsklvh}
	
	There exists a constant $C_d$ that only depends on $d$ such that for all $\S=(v_1,\V,\EE)\in \SS_m$, and $Q\in\C^*\langle U_1,\dots,U_d\rangle$,
	$$ \left|\sum_{ h\in \mathbf{F}_d^E \text{ an } \S-\text{tuple} } \nu_{\S,h,n_1,\dots,n_d}(Q)\right| \leq C^{\#\EE+n} (\#\EE+n)^{3\#\EE+2n} \norm{Q}_{\GG,m, 4\#\EE + 2n-1}, $$
	where $n=n_1+\dots+n_d$.
\end{prop}

\begin{proof}
	
	\textbf{Step 1:} First, note that if $(\FF_d)_{i,j}$ is the collection of reduced word starting with $i$ and ending in $j$, then with $\tau(A)\deq \tau(A(u))$ where $u$ is a $d$-tuple of Haar unitary operators,
	\begin{equation}
		\label{sjdvns}
		-\left(\tau\otimes\id\otimes\tau\right)\circ\delta_{(i^*,j)}\circ\left(\sum_{M \text{ monomial}} c_M M\right) = \sum_{M \text{ such that} M(u)\in (\F_d)_{i,j} } c_M M.
	\end{equation}
	Indeed, thanks to Lemma \ref{skgvjbnslmv}, one only needs to prove this equality for $M=U_{k_1}\dots U_{k_p}$ a reduced monomial. Besides,
	$$ \delta_{(i^*,j)}M = -\1_{k_1=i,k_p=j} 1\otimes M\otimes 1 + \sum_s A_s\otimes B_s\otimes C_s,$$
	where for all $s$, either $A_s\neq 1$ or $B_s\neq 1$. Since the trace of a monomial in $u$ is always $0$ unless this monomial is equal to $1$, this proves Equation \eqref{sjdvns}. Combined with the fact that $\sum_{g\in \FF_d} \tau(g^*P(u)) = P(1)$, we get that
	$$\sum_{g\in (\FF_d)_{i,j}} \tau(g^*P(u)) = -\left(\tau\otimes\ev_1\otimes\tau\right)\circ\delta_{(i^*,j)} P, $$
	where $\ev_1(A)\deq A(1)$. Besides, note that for any monomial $M$,
	$$ \tau(g^*M(u)) l_i(g) = \1_{M(u)=g}\ l_i(g) = \tau(g^*L_i(M)(u)). $$
	Thus, thanks to Lemma \ref{skjvdcnslvnc}, we have
	\begin{align*}
		\sum_{g\in (\FF_d)_{i,j}} \tau(g^*P(u)) \times l_1(g)^{n_1}\dots l_d(g)^{n_d} &= \sum_{g\in (\FF_d)_{i,j}} \tau(g^*(L_1^{n_1}\dots L_d^{n_d}P)(u)) \\
		&= -\left(\tau\otimes\ev_1\otimes\tau\right)\circ\delta_{(i^*,j)}(\Delta_1^{n_1}\dots \Delta_d^{n_d}P).
	\end{align*}
	By induction, with $n=n_1+\dots+n_d$, one can find $q\leq (2n+2)!$ and
	\begin{itemize}
		\item operators $D_1,\dots,D_q\in \D_{2n+2}$,
		\item linear functionals $\Lambda_1,\dots,\Lambda_q : \C^*\langle U_1,\dots,U_d\rangle^{\otimes 2n+3}\to\C$ such that for all $l$, $\Lambda_l=\bigotimes_{j=1}^{2n+3}\lambda_{l,j}$ where $\lambda_{l,j}$ is either $\tau$ or $\ev_1$,
	\end{itemize}
	such that
	\begin{equation}
		\sum_{g\in (\FF_d)_{i,j}} \tau(g^*P(u)) \times l_1(g)^{n_1}\dots l_d(g)^{n_d} = -\sum_{l=1}^q \Lambda_l(D_l Q). 
	\end{equation}
	Note that for all $l$, $A_1,\dots,A_{2n+3}$ polynomials,
	$$ |\Lambda_l(A_1\otimes\dots\otimes A_{2n+3})| \leq \norm{A_1}_{\GG,0}\dots \norm{A_{2n+3}}_{\GG,0}. $$
	\\
	
	\textbf{Step 2:} Similarly, we have that
	\begin{align*}
		\sum_{g\in (\FF_d)_{i,j}} \tau(g^*P(u)) \tau(g^*Q(u)) l_1(g)^{n_1}\dots l_d(g)^{n_d} &=\sum_{g\in (\FF_d)_{i,j}} \tau(g^*(\Delta_1^{n_1}\dots \Delta_d^{n_d}P)(u)) \tau(g^*Q(u)).
	\end{align*}
	And one can find $q\leq (2n)!$ and
	\begin{itemize}
		\item operators $D_1,\dots,D_q\in \D_{2n}$,
		\item linear functionals $\Lambda_1,\dots,\Lambda_q : \C^*\langle U_1,\dots,U_d\rangle^{\otimes 2n+2}\to\C$ such that for all $l$, $$\Lambda_l(A_1\otimes\dots\otimes A_{2n+2})= \sum_{g\in (\FF_d)_{i,j}} \tau(g^*\lambda_{l,1}(A_1)\dots \lambda_{l,2n+1}(A_{2n+1})) \tau(g^*A_{2n+2}(u)).$$ 
		where $\lambda_{l,j}$ is now either $\tau$ or $P\mapsto P(u)$,
	\end{itemize}
	such that
	\begin{align*}
		\sum_{g\in (\FF_d)_{i,j}} \tau(g^*P(u)) \tau(g^*Q(u)) l_1(g)^{n_1}\dots l_d(g)^{n_d} &= \sum_{l=1}^q \Lambda_l(D_l Q).
	\end{align*}
	Note that 
	\begin{align*}
		\left|\sum_{g\in (\FF_d)_{i,j}} \tau(g^*P(u)) \tau(g^*Q(u))\right|^2 &\leq \sum_{g\in (\FF_d)_{i,j}} |\tau(g^*P(u))|^2 \sum_{g\in (\FF_d)_{i,j}} |\tau(g^*Q(u))|^2 \\
		&\leq \sum_{g\in \FF_d} |\tau(g^*P(u))|^2 \sum_{g\in \FF_d} |\tau(g^*Q(u))|^2 \\
		&= \tau(P(u)^*P(u))\ \tau(Q(u)^*Q(u)) \\
		&\leq \norm{P(u)}_{\GG,0}^2 \norm{Q(u)}_{\GG,0}^2.
	\end{align*} 
	Therefore we still have that for all $l$, $A_1,\dots,A_{2n+3}$ polynomials,
	$$ |\Lambda_l(A_1\otimes\dots\otimes A_{2n+3})| \leq \norm{A_1}_{\GG,0}\dots \norm{A_{2n+3}}_{\GG,0}. $$ \\
	
	\textbf{Step 3:} We can now combine the first two steps with Lemma \ref{ksjbvnlasnc}. Indeed, we know that the map $\nu_{\S,h}$ is the sum of at most $(2(d-1))^{\#\EE}(2\#\EE)^{2\#\EE+1}$ maps of the form
	\begin{equation}
		\label{skdjvbskdvn}
		P\mapsto \epsilon \times \left(\bigotimes_{i=1}^k\  \langle h_{e_i} | \otimes \kappa_i \right)\circ \delta_I P, 
	\end{equation}
	where 
	\begin{itemize}
		\item $\epsilon= 1$ or $-1$,
		\item $k\in [\#\EE,2\#\EE]$, and $I\in [1,2d]^{2k-1}$ does not depend on $h$,
		\item $e_1,\dots,e_L\in \EE $ are such that each element of $\EE$ appears at least once and at most twice,
		\item $ \langle h | : Q \mapsto \tau(h^* Q(u))$ where $u$ is a $d$-tuple of free Haar unitaries,
		\item $\kappa_i$ is a map $\tau_{\G,a,b}$ from Definition \ref{jdvnsdjj} and Lemma \ref{jdvnsdjj2} for some graph $\G\in\GG_p$ with $p\leq m$.
	\end{itemize}
	Since as mentioned in Lemma \ref{tricsv}, we have 
	$$l_i(h) = \sum_{e\in\EE} l_i(h_e),$$
	we can rewrite 
	\begin{equation}
		\label{kjdvnsk}
		\sum_{ h\in \mathbf{F}_d^E \text{ an } \S-\text{tuple} } \nu_{\S,h,n_1,\dots,n_d}(Q)
	\end{equation}
	as the sum of at most $\#\EE^n$ terms of the form
	$$ \sum_{ h\in \mathbf{F}_d^E \text{ an } \S-\text{tuple} } \nu_{\S,h}(Q) \prod_{e\in\EE} l_1(h_e)^{n_{1,e}}\dots l_d(h_e)^{n_{d,e}},$$
	where $\sum_{i\in [1,d], e\in\EE} n_{i,e} = n$. Combined with Lemma \ref{ksjbvnlasnc} one can therefore rewrite Equation \eqref{kjdvnsk} as a sum of at most $(2(d-1))^{\#\EE}(2\#\EE)^{2\#\EE+1} \#\EE^n $ terms of the form 	
	$$ \epsilon \times \sum_{ h\in \mathbf{F}_d^E \text{ an } \S-\text{tuple} } \left(\bigotimes_{i=1}^k\  \langle h_{e_i} | \otimes \kappa_i \right)\circ \delta_IQ\ \prod_{e\in\EE} l_1(h_e)^{n_{1,e}}\dots l_d(h_e)^{n_{d,e}}.$$
	If we denote by $\alpha$ the number of edges that appear once in the list $\{e_1,\dots,e_k\}$, and $\beta$ the number of those who appears twice. Then thanks to the first two steps, one can find $q\leq (2\alpha+2n)! $, $D_1,\dots,D_q\in \D_{4\#\EE + 2n-1}$, as well as linear maps $\Lambda_1,\dots,\Lambda_q:\C^*\langle U_1,\dots,U_d\rangle^{\otimes 4\#\EE + 2n}\to\C$ such that 
	$$ \left|\Lambda_l(A_1\otimes\dots\otimes A_{4\#\EE + 2n})\right| \leq \norm{A_1}_{\GG,m}\dots \norm{A_{4\#\EE + 2n}}_{\GG,m}, $$
	and
	$$ \epsilon \times \sum_{ h\in \mathbf{F}_d^E \text{ an } \S-\text{tuple} } \left(\bigotimes_{i=1}^k\  \langle h_{e_i} | \otimes \kappa_i \right)\circ \delta_IQ\ \prod_{e\in\EE} l_1(h_e)^{n_{1,e}}\dots l_d(h_e)^{n_{d,e}} = \sum_{l=1}^q \Lambda_l(D_l Q).$$
	As an immediate corollary, we get that \eqref{kjdvnsk} can be upper bounded by 
	$$ (2\alpha+2n)! (2(d-1))^{\#\EE}(2\#\EE)^{2\#\EE+1} \#\EE^n \norm{Q}_{\GG,m,\otimes 4\#\EE + 2n-1}. $$
	Hence the conclusion since $\alpha$ can be upper bounded by $\#\EE$.
\end{proof}

\begin{rem}
	Note that if we were interested in computing the exact linear functional that is the one of Equation \eqref{kjdvnsk}, we could use the following trick. Let us remember from the construction of Proposition \ref{dkljvnsldkmv} that free Harr unitaries $u_1,\dots,u_d$ are operators defined on the Hilbert space $\H=L^2\left(\big(v_{i_1,\dots,i_n}\big)_{n\in\N, i_j\in [1,2d] }\right)$, and $\tau(P(u))=\langle P(u) e_{v_{\emptyset}},e_{v_{\emptyset}}\rangle$. In particular if we set $P_{i,j}$ to be the orthogonal projection on the vector space spanned by $e_{v_{l_1,\dots,l_p}}$ with $l_1=j$ and $l_p=i$, then for all reduced monomial $U_{l_1}\dots U_{l_p}$,
	$$ P_{i,j} u_{l_1}\dots u_{l_p} e_{v_{\emptyset}} = P_{i,j} e_{v_{l_1,\dots,l_p}} = \begin{cases}
		u_{l_1}\dots u_{l_p} e_{v_{\emptyset}} & \mbox{if } l_1=i, l_p=j, \\
		0 & \text{else}.
	\end{cases} $$
	Therefore,
	$$ P_{i,j} \sum_{h\in\FF_d} c_h h e_{v_{\emptyset}}= \sum_{h\in(\FF_d)_{i,j}} c_h h e_{v_{\emptyset}}. $$
	Consequently, we have that
	\begin{align*}
		\sum_{g\in (\FF_d)_{i,j}} \tau(g^*R(u)) \tau(g^*Q(u)) &=\sum_{g\in \FF_d} \tau(g^*R(u)) \tau(g^* P_{i,j}Q(u))	\\
		&= \tau(\overline{R}(u) P_{i,j}Q(u)),
	\end{align*}
	where $\overline{\sum_{h\in\FF_d} c_h h} = \sum_{h\in\FF_d} \overline{c_h} h$.
\end{rem}

\subsection{Controlling the error term}

Our goal in this subsection will be to prove that for any $k\in\N$ and $P$ polynomial,
\begin{equation}
	\E\left[\tr_N\left(P(U^N)\right)\right] = N \nu_0(P) +\nu_1(P) + \dots + \frac{\nu_k(P)}{N^k} +\mathcal{O}(N^{-k-1}),
\end{equation}
with a good control on the error terms as well as on each of the quantities $\nu_j(P)$. This will then allows us to extend this expansion to smooth functions in the next section. First, we need the following lemma.

We also need the following corollary.

\begin{lemma} \label{taylorexplem}
	
	Given $m\in [0,l_1+\dots+l_d]$, assuming that $2^{d+2}(l_1+ \dots +l_d )\leq N$, then for any $K\geq 0$, we have
	\begin{equation}
		\Bigg|\frac{(N-l_1)!\dots (N-l_d)!}{(N +m -\sum_{i=1}^d l_i)! (N!)^{d-1}} - \frac{S_K^{l_1,\dots,l_d,m}}{N^m} \Bigg| \leq \frac{1}{N^m} \left(\frac{l_1+ \dots +l_d}{N}\right)^{K},
	\end{equation}
where
\begin{equation}
	S_K^{l_1,\dots,l_d,m} = \sum_{n= 0}^K \frac{1}{N^n} \sum_{n_0+\dots+n_d=n} \1_{n_0+m+1\leq l_1+ \dots +l_d} \left(-1\right)^{n_0} P_{n_0}( l_1+ \dots +l_d-m) P_{n_1}(l_1) \dots P_{n_d}(l_d),
\end{equation}
with $P_n=\sum_{0\leq s\leq 2n} a_s^n X^s$ such that $|P_n(l)|\leq (l-1)^n$ and for some universal constant $C$, $|a_s^n|\leq C^n \frac{(2n)!}{s!}$.
\end{lemma}

\begin{proof}
	
	To do so, note that
	\begin{align*}
		\frac{(N-l_1)!\dots (N-l_d)!}{(N-l_1- \dots -l_d +m)! (N!)^{d-1}} &= \frac{N\times\dots\times (N-l_1- \dots -l_d +m+1)}{\prod_{i=1}^d N\times\dots\times (N-l_i+1)}  \\
		&= \frac{1}{N^{m}} \times \frac{1\times\left(1-\frac{1}{N}\right)\times\dots\times (1-\frac{l_1+ \dots +l_d -m-1}{N})}{\prod_{i=1}^d 1\times\left(1-\frac{1}{N}\right)\dots\times \left(1-\frac{l_i-1}{N}\right)}.
	\end{align*}
	Besides,
	\begin{align*}
		&1\times\left(1-\frac{1}{N}\right)\times\dots\times \left(1-\frac{l_1+ \dots +l_d -m-1}{N}\right) \\
		&= 1+ \sum_{n=1}^{l_1+ \dots +l_d -m-1} \left(\frac{-1}{N}\right)^n \sum_{1\leq i_1\leq\dots \leq i_n \leq l_1+ \dots +l_d -m-1 } i_1\dots i_n \\
		&= 1+ \sum_{n\geq 1} \1_{n+m+1\leq l_1+ \dots +l_d} \left(\frac{-1}{N}\right)^n \sum_{1\leq i_1\leq\dots \leq i_n \leq l_1+ \dots +l_d -m-1 } i_1\dots i_n,
	\end{align*}
	and
	\begin{align*}
		\frac{1}{1\times\left(1-\frac{1}{N}\right)\dots\times \left(1-\frac{l_i-1}{N}\right)} &= \prod_{j=0}^{l_i-1} \sum_{n_j\geq 0} \left(\frac{j}{N}\right)^{n_j} \\
		&= \sum_{n_1,\dots,n_{l-1}\geq 0} \frac{\prod_{j=1}^{l_i-1} j^{n_j} }{N^{n_1+\dots+n_{l-1}}} \\
		&= \sum_{n\geq 0} \frac{\sum_{n_1+\dots+n_{l-1}=n}\prod_{j=1}^{l_i-1} j^{n_j} }{N^n} \\
		&= 1+ \sum_{n\geq 1} \frac{\sum_{1\leq i_1\leq\dots \leq i_n \leq l_i-1 } i_1\dots i_n }{N^n}.
	\end{align*}
	Besides, thanks to Lemma \ref{bernouilli}, we get that there exists a polynomial $P_n$, such that for all $l\geq 1$,
	$$ \sum_{1\leq i_1\leq\dots \leq i_n \leq l-1 } i_1\dots i_n = P_n(l)$$
	where $P_n=\sum_{0\leq s\leq 2n} a_s^n X^s$ and for some constant $C$, $|a_s^n|\leq C^n \frac{(2n)!}{s!}$. In particular, $|P_n(l)|\leq (l-1)^n$. Thus with $P_0=1$, we get that
	\begin{align*}
		&N^m\frac{(N-l_1)!\dots (N-l_d)!}{(N+m-l_1- \dots -l_d )! (N!)^{d-1}} \\
		&= \sum_{n_0,\dots,n_d\geq 0} \1_{n_0+m+1\leq l_1+ \dots +l_d} \left(\frac{-1}{N}\right)^{n_0} P_{n_0}( l_1+ \dots +l_d-m) \frac{P_{n_1}(l_1) \dots P_{n_d}(l_d)}{N^{n_1+\dots+n_d}} \\
		&= \sum_{n\geq 0} \frac{1}{N^n} \sum_{n_0+\dots+n_d=n} \1_{n_0+m+1\leq l_1+ \dots +l_d} \left(-1\right)^{n_0} P_{n_0}( l_1+ \dots +l_d-m) P_{n_1}(l_1) \dots P_{n_d}(l_d).
	\end{align*}
	Since $|P_n(l)|\leq (l-1)^n$, we get that for any $K\geq 0$,
	\begin{align*}
		&\sum_{n\geq K+1} \frac{1}{N^n} \sum_{n_0+\dots+n_d=n} \1_{n_0+m+1\leq l_1+ \dots +l_d} \left(-1\right)^{n_0} P_{n_0}( l_1+ \dots +l_d-m) P_{n_1}(l_1) \dots P_{n_d}(l_d) \\
		&\leq \sum_{n\geq K+1} \frac{1}{N^n} \sum_{n_0+\dots+n_d=n} (l_1+ \dots +l_d)^{n_0+\dots+n_d} \\
		&= \sum_{n\geq K+1} n^{d+1} \left(\frac{l_1+ \dots +l_d}{N}\right)^{n} \\
		&\leq \sum_{n\geq K+1} \left(2^{d+1}\frac{l_1+ \dots +l_d}{N}\right)^{n} \\
		&\leq 2 \left(2^{d+1}\frac{l_1+ \dots +l_d}{N}\right)^{K+1} \\
		&\leq \left(\frac{l_1+ \dots +l_d}{N}\right)^{K}
	\end{align*}

\end{proof}

\begin{lemma}\label{combset}
	Given $\S=(v_1,V,E)\in\SS_m$, then 
	$$\#V \leq 2m\quad \text{and}\quad \#E\leq 3m-1.$$ 
	Besides, $\#\SS_m \leq 2\times (8d^2m)^{2m}$.
	
\end{lemma}

\begin{proof}
	By definition of the cyclomatic number, we have
	$$\#E-\#V +1 = m.$$
	Besides, if $\deg_{\S}$ as in Definition \ref{slkdvnsnssdb}, we have 
	$$\sum_{v\in V} \deg_{\S}(v) = 2\#E. $$
	Besides, by definition of a skeleton (see Definition \ref{kdjvnslkdvn}), for all $v\in V\setminus\{v_1\}$, $\deg_{\S}(v)\geq 3$. Thus
	$$ m= \#E-\#V +1 = \frac{1}{2} \sum_{v\in V} (\deg_{\S}(v)-2) +1 \geq \frac{\#V}{2}. $$
	Thus $\#V \leq 2m$. Besides, 
	$$\#E = m+\#V-1 \leq 3m-1.$$
	Since our graphs are well-colored, there is at most $2d$ edges (one of each color) leaving each vertex, thus there is at most $(2d)^2\#V$ choice of edges leaving any given vertex $v\in V$. Thus, if we fix $V$ there is at most $((2d)^2\#V)^{\#V}$ choice for $E$. Therefore
	$$ \#\SS_m \leq \sum_{k=1}^{2m} (4d^2k)^{k}\leq 2\times (8d^2m)^{2m}. $$
\end{proof}

\begin{theorem}\label{mainineq}
	
	There exists linear functionals $\nu_m: \C^*\langle U_1,\dots,U_d\rangle\to\C$ such that for all polynomials $Q$ of degree $q$,
	\begin{equation}
		\label{sskdjvnslknv2}
		\forall m\geq 0,\quad |\nu_m(Q)| \leq K^m m^{13m} \sup_{k\in [0,12m-5]} \norm{Q}_{\GG,m, k},
	\end{equation}
	\begin{equation}
		\label{sskdjvnslknv3}
		\forall q,n\leq 2^{-d-2} N,\quad \left|\E\left[\ts\left(Q(U^N)\right)\right] - \nu_0(Q) - \frac{\nu_1(Q)}{N} - \dots - \frac{\nu_n(Q)}{N^{n}} \right| \leq c_P \left(C\frac{q}{N}\right)^n q^{17q},
	\end{equation}
	where if $Q=\sum_ic_iM_i$ with $M_i$ monomials, then $c_P= \max_i |c_i|$, and $C,K$ are constants that only depends on $d$. 
\end{theorem}

\begin{proof}
	
	Thanks to Proposition \ref{2nd} reformulated with the help of Definition \ref{skjvnslkdkgn}, we have that 
	$$ \E\left[\ts\left(Q(U^N)\right)\right] = \frac{1}{N}\sum_{\substack{\S=(v_1,V,E) \text{ skeleton}, \\ h\in \mathbf{F}_d^E \text{ an } \S-\text{tuple}}}\nu_{\S,h}(Q) \frac{(N-l_1(h))!\dots (N-l_d(h))!}{(N- \# V -\sum_{i=1}^d l_i(h) + \# E)! (N!)^{d-1}}. \nonumber$$
	
	\noindent If $h\in \mathbf{F}_d^E$ is an $\S$-tuple, then for any surjective $\S$-monomial $H$ associated to $h$, $\deg(H)\geq l_1(h)+\dots+l_d(h)$. Given the definition of $\nu_{\S,h}(Q)$, this implies that $\nu_{\S,h}(Q)=0$ as soon as $l_1(h)+\dots+l_d(h)> q$. Besides, given $\S=(v_1,V,E)\in \SS_m$, then $\#E=m+\#V-1\geq m$, since $h\in \mathbf{F}_d^E$, necessarily $l_1(h)+\dots+l_d(h)\geq m$. In particular, if $m>q$, $\nu_{\S,h}(Q)=0$. Therefore
	$$ \E\left[\ts\left(Q(U^N)\right)\right] = \tau(Q(u))+\frac{1}{N}\sum_{m=1}^q\ \sum_{\S\in\SS_m,\ h\in \mathbf{F}_d^E \text{ an } \S-\text{tuple}} \nu_{\S,h}(Q) \frac{(N-l_1(h))!\dots (N-l_d(h))!}{(N +m-1 -\sum_{i=1}^d l_i(h))! (N!)^{d-1}}. \nonumber$$
		
	\noindent Since as mentioned in the previous paragraph, if $h\in \mathbf{F}_d^E$ then $l_1(h)+\dots+l_d(h)\geq m$, we can use Lemma \ref{taylorexplem} with $K=(n-m)\wedge 0$. Besides, by Lemma \ref{combset}, $\#\SS_m \leq 2\times (8d^2m)^{2m}$. Thus
	\begin{align*}
		&\left|\frac{1}{N}\sum_{m=1}^{q}\ \sum_{\S\in\SS_m,\ h\in \mathbf{F}_d^E \text{ an } \S-\text{tuple}} \nu_{\S,h}(Q) \left(\frac{(N-l_1(h))!\dots (N-l_d(h))!}{(N +m-1 -\sum_{i=1}^d l_i(h))! (N!)^{d-1}} - \frac{S_{(n-m)\wedge 0}^{l_1(h),\dots,l_d(h) ,m-1}}{N^{m-1}}\right) \right| \\
		&\leq \sum_{m=1}^{q}\ \#\SS_m\times \sup_{\S\in\SS_m} \sum_{\ h\in \mathbf{F}_d^E \text{ an } \S-\text{tuple}} |\nu_{\S,h}(Q)| \frac{1}{N^m} \left(\frac{l_1(h)+ \dots +l_d(h)}{N}\right)^{(n-m)\wedge 0} \\
		&\leq 2\frac{q^n}{N^n} \sum_{m=1}^{q}\ (8d^2m)^{2m}\times \sup_{\S\in\SS_m} \sum_{\ h\in \mathbf{F}_d^E \text{ an } \S-\text{tuple}} |\nu_{\S,h}(Q)| \\
		&\leq 2\frac{q^n}{N^n} \sum_{m=1}^{q} (8d^2m)^{2m}\times \sup_{\S\in\SS_m} \sum_{\ h\in \mathbf{F}_d^E \text{ an } \S-\text{tuple}} \nu_{\S,h}(\widetilde{Q}),
	\end{align*}
	where $\widetilde{Q} = \sum_i |c_i| M_i$. Thanks to Proposition \ref{kjvnsklvh}, there exists a constant $C_d$ that only depends on $d$ such that for all $\S=(v_1,\V,\EE)\in \SS_m$,
	$$ \sum_{ h\in \mathbf{F}_d^E \text{ an } \S-\text{tuple} } \nu_{\S,h}(\widetilde{Q}) \leq C^{\#\EE} (\#\EE)^{3\#\EE} \norm{\widetilde{Q}}_{\GG,m, 4\#\EE-1} \leq C^{3m-1} (3m-1)^{3m-1} \norm{\widetilde{Q}}_{\GG,m, 12m-5} , $$
	where we used Lemma \ref{combset} again in the last inequality. Besides,
	$$ \norm{\widetilde{Q}}_{\GG,m, 12m-5} \leq \sum_i |c_i| \norm{M_i}_{\GG,m, 12m-5} \leq c_P (2d+1)^q \sup_{\deg M \leq q} \norm{M}_{\GG,m, 12m-5} \leq c_P (2d+1)^q q^{12m-5}. $$
	Hence, one can find a constant $C$ such that
	\begin{align*}
		&\left|\frac{1}{N}\sum_{m=1}^q\ \sum_{\S\in\SS_m,\ h\in \mathbf{F}_d^E \text{ an } \S-\text{tuple}} \nu_{\S,h}(Q) \left(\frac{(N-l_1(h))!\dots (N-l_d(h))!}{(N +m-1 -\sum_{i=1}^d l_i(h))! (N!)^{d-1}} - \frac{S_{n-m}^{l_1(h),\dots,l_d(h),m-1}}{N^{m-1}}\right) \right| \\
		&\leq c_P \left(C\frac{q}{N}\right)^n q^{17q}.
	\end{align*}
	With the same reasoning, one can show that 
	$$ \left|\frac{1}{N}\sum_{m=n\wedge q + 1}^q\ \sum_{\S\in\SS_m,\ h\in \mathbf{F}_d^E \text{ an } \S-\text{tuple}} \nu_{\S,h}(Q)  \frac{S_0^{l_1(h),\dots,l_d(h),m-1}}{N^{m-1}} \right| \leq c_P \left(C\frac{q}{N}\right)^n q^{17q}. $$
	This implies Equation \eqref{sskdjvnslknv3}. Indeed, we have that
	\begin{align*}
		&\sum_{m=1}^{q\wedge n}\ \sum_{\S\in\SS_m,\ h\in \mathbf{F}_d^E \text{ an } \S-\text{tuple}} \nu_{\S,h}(Q) \times \frac{S_{n-m}^{l_1,\dots,l_d,m-1}}{N^m} \\
		&= \sum_{m=1}^{q\wedge n}\sum_{r= 0}^{n-m}  \frac{1}{N^{r+m}} \sum_{\S\in\SS_m,\ h\in \mathbf{F}_d^E \text{ an } \S-\text{tuple}} \nu_{\S,h}(Q)\sum_{n_0+\dots+n_d=r} \1_{n_0+m+1\leq l_1(h)+ \dots +l_d(h)} \left(-1\right)^{n_0} \\
		&\quad\quad\quad\quad\quad\quad\quad\quad\quad\quad\quad\quad\quad\quad\quad\quad\quad\quad \times P_{n_0}( l_1(h)+ \dots +l_d(h)-m+1) P_{n_1}(l_1(h)) \dots P_{n_d}(l_d(h)) \\
		&= \sum_{r=1}^n \frac{1}{N^r} \nu_r(Q),
	\end{align*}
	where
	\begin{align}\label{eq11}
		\nu_r(Q) &\deq\sum_{m= 1}^{q\wedge r} \sum_{\S\in\SS_m,\ h\in \mathbf{F}_d^E \text{ an } \S-\text{tuple}} \nu_{\S,h}(Q)\sum_{n_0+\dots+n_d=r-m} \1_{n_0+m+1\leq l_1(h)+ \dots +l_d(h)} \left(-1\right)^{n_0} \\
		&\quad\quad\quad\quad\quad\quad\quad\quad\quad\quad\quad\quad\quad\quad\quad\quad \times P_{n_0}( l_1(h)+ \dots +l_d(h)-m+1) P_{n_1}(l_1(h)) \dots P_{n_d}(l_d(h)). \nonumber
	\end{align}
	Note that for any $\S\in\SS_m$, $\nu_{\S,h} = \tau_{\G_{\S,h},v_1,v_1}$ where $v_1$ is the root of $\G_{\S,h}$ (see Definition \ref{jdvnsdjj} and \ref{skjvnslkdkgn}). Thus thanks to Lemma \ref{jdvnsdjj},
	$$ \Bigg|\sum_{\substack{h\in \mathbf{F}_d^E \text{ an } \S-\text{tuple} \\ \text{such that } l_1(h)+ \dots +l_d(h)\leq D}} \nu_{\S,h}(Q)\Bigg| \leq D^{\#E} \sup_{h\in \mathbf{F}_d^E \text{ an } \S-\text{tuple}} |\nu_{\S,h}(Q)| \leq D^{\#E} \norm{Q}_{\GG,m}.$$
	Thus by using that $|P_n(l)|\leq (l-1)^n$ combined with Lemma \ref{combset}, we get that
	\begin{align}\label{eq22}
		&\Bigg|\nu_r(Q) -\sum_{m= 1}^{q\wedge r}\sum_{\S\in\SS_m,\ h\in \mathbf{F}_d^E \text{ an } \S-\text{tuple}} \nu_{\S,h}(Q) \times \sum_{n_0+\dots+n_d=r-m} \left(-1\right)^{n_0} \\ \nonumber
		&\quad\quad\quad\quad\quad P_{n_0}( l_1(h)+ \dots +l_d(h)-m+1) P_{n_1}(l_1(h)) \dots P_{n_d}(l_d(h))\Bigg| \\ \nonumber
		&\leq \sum_{m=1}^{q\wedge r} \sum_{n_0+\dots+n_d=r-m} (n_0+m)^{3m-1} \norm{Q}_{\GG,m} (n_0+m)^{n_0+\dots+n_d} \\ \nonumber
		&\leq \sum_{m=1}^{q\wedge r} \sum_{n_0+\dots+n_d=r-m} r^{r+2m-1} \norm{Q}_{\GG,m} \\
		&\leq r^{3r+d+1} \norm{Q}_{\GG,n,0}. \nonumber
	\end{align}
	We already know thanks to Lemma \ref{taylorexplem} that for all $n\in\N$, $P_n=\sum_{0\leq s\leq 2n} a_s^n X^s$ and for some constant $C$, $|a_s^n|\leq C^n \frac{(2n)!}{s!}$. Thus
	\begin{align}\label{eq33}
		&\sum_{n_0+\dots+n_d=r-m} \left(-1\right)^{n_0} P_{n_0}( l_1(h)+ \dots +l_d(h)-m+1) P_{n_1}(l_1(h)) \dots P_{n_d}(l_d(h)) \\ \nonumber
		&=\sum_{n_0+\dots+n_d=r-m} \left(-1\right)^{n_0} \sum_{\substack{0\leq s_i\leq 2n_i \\ \nonumber \text{for } i \in [0,d]}} a_{s_0}\dots a_{s_d} ( l_1(h)+ \dots +l_d(h)-m+1)^{s_0} l_1(h)^{s_1} \dots l_d(h)^{s_d} \\ \nonumber
		&=\sum_{n_0+\dots+n_d=r-m} \left(-1\right)^{n_0} \sum_{\substack{0\leq s_i\leq 2n_i \\ \nonumber \text{for } i \in [0,d]}} \sum_{k_0+\dots+k_d=s_0} \frac{s_0!}{k_0!\dots k_d!} (1-m)^{k_0} a_{s_0}\dots a_{s_d} l_1(h)^{s_1+k_1} \dots l_d(h)^{s_d+k_d} \\ \nonumber
		&=\sum_{0\leq p_1,\dots,p_d\leq r-m} b_{r,m,p_1,\dots,p_d}\ l_1(h)^{p_1} \dots l_d(h)^{p_d},
	\end{align}
	where
	\begin{align*}
		|b_{r,m,p_1,\dots,p_d}| &\leq C^{r-m} \sum_{n_0+\dots+n_d=r-m} \ \sum_{\substack{0\leq s_i\leq 2n_i \\ \text{for } i \in [0,d]}}  (m+d-1)^{s_0} \frac{(2n_0)!\dots (2n_d)!}{s_0!\dots s_d!} \\ 
		&\leq C^{r-m} (2r-2m)! \ e^{m+2d-1}  \sum_{n_0+\dots+n_d=r-m} 1  \\  
		&\leq C^{r-m} (r-m)^{d+1} (2r-2m)! \ e^{m+2d-1}   \\  
		&\leq K^r r^{2r},
	\end{align*}
	for some constant $K$. Thus by combining Equations \eqref{eq11}, \eqref{eq22} and \eqref{eq33} with Proposition \ref{kjvnsklvh} and Lemma \ref{combset}, we get that
	\begin{align*}
		|\nu_r(Q)| &\leq r^{3r+d+1} \norm{Q}_{\GG,n,0} + \sum_{m= 1}^{q\wedge r} \sum_{\S\in\SS_m} \sum_{0\leq p_1,\dots,p_d\leq r-m} |b_{r,m,p_1,\dots,p_d}| \left|\sum_{h\in \mathbf{F}_d^E \text{ an } \S-\text{tuple}} \nu_{\S,h,p_1,\dots,p_d}(Q) \right| \\
		&\leq r^{3r+d+1} \norm{Q}_{\GG,n,0} + \sum_{m= 1}^{q\wedge r} \sum_{\S\in\SS_m} K^r r^{2r+d} \times C^{\#\EE+r-m} (\#\EE+r-m)^{3\#\EE+2r-2m} \norm{Q}_{\GG,m, 4\#\EE + 2r-2m-1} \\
		&\leq r^{3r+d+1} \norm{Q}_{\GG,n,0} + \sum_{m= 1}^{q\wedge r} \#\SS_m\times K^r r^{2r+d} \times C^{3r-1} (3r)^{9r-3} \sup_{k\in [0,12r-5]} \norm{Q}_{\GG,m, k} \\
		&\leq D^r r^{13r} \sup_{k\in [0,12r-5]} \norm{Q}_{\GG,m, k},
	\end{align*}
	for some constant $D$. This yields Equation \eqref{sskdjvnslknv2}.
	
\end{proof}

\section{Extending our expansion to smooth functions}

\begin{lemma}\label{uppersmooth}
	
	Let $\nu: \C^*\langle U_1,\dots,U_d\rangle\to\C$ be a linear functional such that for some constant $K\in\R$ and for all $Q\in \C^*\langle U_1,\dots,U_d\rangle$, 
	\begin{equation}
		\label{sskdjvnslknv}
		|\nu(Q)| \leq K \norm{Q}_{\GG,m,k}.
	\end{equation}
	Then given $P\in \C^*\langle U_1,\dots,U_d\rangle$ a self-adjoint polynomial, if we set 
	\begin{equation}
		\label{sdvljnsln}
		\nu(e^{\i y P}) = \sum_{l\geq 0} \frac{(\i y)^l \nu(P^l)}{l!},
	\end{equation}
	it is well-defined and there exists a constant $C_P$ such that for all $y\in \R$, 
	$$ \left|\nu(e^{\i y P})\right| \leq K\times C_P^k  (1+|y|)^k. $$
\end{lemma}

\begin{proof}
	
	\textbf{Step 1:} Our goal in the first step is to compute a formula for the the non-commutative differential of $P^l$. First, note that for any $i\in [1,2d]$, thanks to Leibniz rules (the first part of Definition \ref{skdjvnsln}), we have
	$$ \frac{1}{l!}\delta_i P^l = \frac{1}{l!} \sum_{l_1+l_2=l-1} P^{l_1}\otimes 1 \times \delta_i P \times 1\otimes P^{l_2}.$$
	Besides, by repeated integration by part,
	$$ \int_0^1 \alpha^{l_1}(1-\alpha)^{l_2} = \frac{l_1!l_2!}{(l_1+l_2+1)!}. $$
	Thus
	\begin{equation}
		\label{sldvnsldmv}
		\frac{1}{l!}\delta_i P^l = \int_0^1 \sum_{l_1+l_2=l-1} \frac{(\alpha P)^{l_1}}{l_1!}\otimes 1 \times \delta_i P \times 1\otimes \frac{((1-\alpha)P)^{l_2}}{l_2!} d\alpha.
	\end{equation}
	
	Let us now show by induction that given $P=\sum_{i=1}^q c_i L_i$ (with $L_i$ monomials) and $D\in\D_k$, one can show that for all $l\geq 0$, $\frac{1}{l!}D P^l$ is the sum of at most $((L+2)\deg P)^k$ terms of the form 
	\begin{equation}
		\label{sldjvnsklnv}
		\int_{[0,1]^k} f(\alpha) \sum_{l_{n_1}+\dots+l_{n_{j+1}}=l-j} \left(\bigotimes_{r=1}^{k+1} M_{2r-1}\frac{(p_r(\alpha) P)^{l_r}}{l_r!} M_{2r}\right) d\alpha,
	\end{equation}
	where $l_s=0$ if $s\notin \{n_1,\dots,n_r\}$, and the following are independent of $l$:
	\begin{itemize}
		\item $M_1,\dots,M_{2k+2}$ are monomials of degree at most $\deg P$,
		\item $p_1,\dots,p_k$ polynomials such that for all $\alpha\in [0,1]^k$, $|p_l(\alpha)|\leq 1$,
		\item $f$ a polynomial such that for all $\alpha\in [0,1]^k$, $|f(\alpha)|\leq C_P^j$, where $C_P$ is the maximum between $1$ and $\sup_i |c_i|$.
		\item $j\in [1,k]$ and $n_1,\dots,n_{j+1} \in [1,k+1]$ are distinct integers.
	\end{itemize}
	Indeed, if $\widetilde{D}\in\D_{k+1}$, then given its definition \ref{normdiff}, one can find $D\in \D_k$, $i\in [1,2d]$, and $n\in [1,k+1]$ such that 
	$$ \widetilde{D} = \left(\id^{\otimes n-1}\otimes \delta_i\otimes \id^{k+1-n}\right)\circ D$$
	Thanks to our assumption hypothesis on $\frac{1}{l!}D P^l$, by using Equation \eqref{sldvnsldmv}, we compute that
	\begin{align*}
		&\delta_i\left(M_{2n-1}\frac{(p_n(\alpha) P)^{l_n}}{l_n!} M_{2n}\right) \\
		&= \delta_i M_{2n-1} \times \left(1\otimes \frac{(p_n(\alpha) P)^{l_n}}{l_n!} M_{2n}\right) + \left(M_{2n-1}\frac{(p_n(\alpha) P)^{l_n}}{l_n!} \right)\otimes 1 \times \delta_i M_{2n} \\ 
		&\quad + p_n(\alpha) \int_0^1 \sum_{m_1+m_2=l_n-1} \frac{M_{2n-1}(\beta p_n(\alpha) P)^{m_1}}{m_1!}\otimes 1 \times \delta_i P \times 1\otimes \frac{((1-\beta)p_n(\alpha)P)^{m_2}M_{2n}}{m_2!} \\
		&= \int_0^1 \delta_i M_{2n-1} \times \left(1\otimes \frac{(p_n(\alpha) P)^{l_n}}{l_n!} M_{2n}\right) + \left(M_{2n-1}\frac{(p_n(\alpha) P)^{l_n}}{l_n!} M_{2n}\right)\otimes 1 \times \delta_i M_{2n}\ d\beta\\ 
		&\quad + \int_0^1 \sum_{l_1+l_2=l-1} \frac{M_{2n-1}(\beta P)^{l_1}}{l_1!}\otimes 1 \times \delta_i P \times 1\otimes \frac{((1-\beta)P)^{l_2}M_{2n}}{l_2!}\ d\beta,
	\end{align*}
	where we used $\int_0^1d\beta = 1$. Since $M_{2n-1}$ and $M_{2n}$ have degree at most $\deg P$, $\delta_i M_{2n-1}$ and $\delta_i M_{2n}$ are the sum of at most $\deg P$ tensors of monomials each. Similarly, $\delta_i P$ is a linear combination off at most $L\times \deg P$ tensors of monomials, besides the coefficients of this linear combination are the coefficients $c_1,\dots,c_L$. In total, the number of terms was multiplied by $(L+2)\deg P$, and the functions $f(\alpha)$ was multiplied by either $p_n(\alpha)c_1, \dots, p_n(\alpha) c_k$ or $1$ (up to a minus sign). \\
	
	\textbf{Step 2:} Thanks to the previous step, we have that 
	$$ \norm{\frac{D P^l}{l!}}_{\GG,m,k} \leq \mathcal{O}_{k,P}\left( \sup_{j\in [1,k]} \sum_{l_{n_1}+\dots+l_{n_{j+1}}=l-j} \frac{1}{l_1! \dots l_k!}\right) = \mathcal{O}_{k,P}\left( \frac{l^{j+1}}{\lfloor l/k \rfloor !}\right)$$
	Thus 
	$$ \sum_{l\geq 0} \frac{|y|^l}{l!} \norm{D P^l}_{\GG,m,k} <\infty, $$
	and Equation \eqref{sdvljnsln} is well-defined. In particular, we have
	\begin{equation*}
		\nu(e^{\i y P}) = \lim_{n\to \infty} \nu\left(\sum_{l=0}^n \frac{(\i y P)^l}{l!}\right).
	\end{equation*}
	Besides, if we take Equation \eqref{sldjvnsklnv} and we replaced $P$ by $\i y P$, then
	\begin{align*}
		&\norm{\sum_{l=0}^n\int_{[0,1]^k} f(\alpha) \sum_{l_{n_1}+\dots+l_{n_{j+1}}=l-j} \left(\bigotimes_{r=1}^{k+1} M_{2r-1}\frac{(\i y p_r(\alpha) P)^{l_r}}{l_r!} M_{2r}\right) d\alpha}_{\GG,m} \\
		&\leq (1+|y|\sup_{i\in [1,L]}|c_i|)^k \times \sup_{\alpha\in [0,1]^k} \norm{\bigotimes_{r=1}^{k+1} M_{2r-1} \left( \sum_{l=0}^n \sum_{l_{n_1}+\dots+l_{n_{j+1}}=l-j} \bigotimes_{r=1}^{k+1} \frac{( \i y p_r(\alpha) P)^{l_r}}{l_r!} \right) \bigotimes_{r=1}^{k+1} M_{2r} }_{\GG,m} \\
		&\leq (1+|y|\sup_{i\in [1,L]}|c_i|)^k \times \sup_{\alpha\in [0,1]^k} \norm{ \sum_{l=0}^n \sum_{l_{n_1}+\dots+l_{n_{j+1}}=l-j} \bigotimes_{r=1}^{k+1} \frac{(\i y p_r(\alpha) P)^{l_r}}{l_r!} }_{\GG,m} \\
		&= (1+|y|\sup_{i\in [1,L]}|c_i|)^k \times \sup_{\alpha\in [0,1]^k} \norm{ \sum_{l=0}^n \sum_{l_1+\dots+l_{j+1}=l-j} \bigotimes_{r=1}^{j+1} \frac{(\i y p_r(\alpha) P)^{l_r}}{l_r!} }_{\GG,m}, \\
	\end{align*}
	where in the last line we simply renamed $l_{n_s}$ into $l_s$ and removed the tensors equal to $1$. Thus, we can find $\epsilon_n$ such that $\lim_{n\to\infty} \epsilon_n=0$ and the equation above is equal to 
	\begin{align*}
		&(1+|y|\sup_{i\in [1,L]}|c_i|)^k \times \sup_{\alpha\in [0,1]^k} \norm{ \sum_{l=j}^n \sum_{l_1+\dots+l_{j+1}=l-j} \bigotimes_{r=1}^{j+1} \frac{(\i y p_r(\alpha) P)^{l_r}}{l_r!} }_{\GG,m} \\
		&=(1+|y|\sup_{i\in [1,L]}|c_i|)^k \times \sup_{\alpha\in [0,1]^k} \norm{ \sum_{l=0}^{n-j} \sum_{l_1+\dots+l_{j+1}=l} \bigotimes_{r=1}^{j+1} \frac{(\i y p_r(\alpha) P)^{l_r}}{l_r!} }_{\GG,m} \\
		&=(1+|y|\sup_{i\in [1,L]}|c_i|)^k \times \sup_{\alpha\in [0,1]^k} \norm{ \sum_{1\leq l_1,\dots,l_{j+1}\leq \frac{n-j}{j+1}} \bigotimes_{r=1}^{j+1} \frac{(\i y p_r(\alpha) P)^{l_r}}{l_r!} }_{\GG,m} + \epsilon_n \\
		&=(1+|y|\sup_{i\in [1,L]}|c_i|)^k \times \sup_{\alpha\in [0,1]^k} \norm{ \bigotimes_{r=1}^{j+1} \sum_{l_r=0}^{(n-j)/(j+1)}\frac{(\i y p_r(\alpha) P)^{l_r}}{l_r!} }_{\GG,m} + \epsilon_n \\
		&=(1+|y|\sup_{i\in [1,L]}|c_i|)^k \times \sup_{\alpha\in [0,1]^k} \prod_{r=1}^{j+1}\norm{ \sum_{l_r=0}^{(n-j)/(j+1)}\frac{(\i y p_r(\alpha) P)^{l_r}}{l_r!} }_{\GG,m} + \epsilon_n.
	\end{align*}
	Besides, note that there exists a constant $C$ such that for any family of operators $v$, and $s\in\N$,
	$$ \norm{ \sum_{l_r=0}^s\frac{(\i y p_r(\alpha) P(v))^{l_r}}{l_r!} } \leq \norm{ e^{\i y p_r(\alpha) P(v)}} + \frac{C^s}{s!} = 1+\frac{C^s}{s!} .$$	
	Thus we have that
	$$ \limsup_{n\to\infty} \norm{\sum_{l=0}^n\int_{[0,1]^k} f(\alpha) \sum_{l_{n_1}+\dots+l_{n_{j+1}}=l-j} \left(\bigotimes_{r=1}^{k+1} M_{2r-1}\frac{(\i y p_r(\alpha) P)^{l_r}}{l_r!} M_{2r}\right) d\alpha}_{\GG,m} \leq (1+|y|\sup_{i\in [1,L]}|c_i|)^k. $$
	Since we showed that $\sum_{0\leq l\leq n} (\i y)^l \frac{D P^l}{l!}$ was the sum of at most $((L+2)\deg P)^k$ terms in the equation above, we get that
	$$ \limsup_{n\to\infty} \norm{\sum_{0\leq l\leq n} (\i y)^l \frac{D P^l}{l!}}_{\GG,m} \leq (1+|y|\sup_{i\in [1,L]}|c_i|)^k((L+2)\deg P)^k. $$
	By taking the supremum over all possible $D\in\D_k$, and in combination with Equation \eqref{sskdjvnslknv}, we get the conclusion.	
	
\end{proof}

\begin{theorem} \label{skjdvnsldn}
	Let us assume that there exists constants $\alpha,\beta,\gamma,\epsilon$, as well as $\nu_m: \C^*\langle U_1,\dots,U_d\rangle\to\C$ linear functionals such that for all polynomials $Q$ of degree $q$, 
	\begin{equation}
		\label{normnu}
		\forall m\geq 0,\quad |\nu_m(Q)| \leq K^m m^{\alpha m} \sup_{k\in [0,\beta m]} \norm{Q}_{\GG,m, k},
	\end{equation}
	\begin{equation}
		\label{esti}
		\forall q,n\leq N^{\epsilon},\quad \left|\E\left[\ts\left(Q(U^N)\right)\right] - \nu_0(Q) - \frac{\nu_1(Q)}{N} - \dots - \frac{\nu_n(Q)}{N^n} \right| \leq c_Q \left(C\frac{q^{\gamma}}{N}\right)^n,
	\end{equation}
	where $c_Q$ is the largest coefficient of $Q$ written as a linear combination of monomials.	Then for any compactly supported function $f\in\CC^{\lambda(n+1)}(\R)$, $P$ self-adjoint polynomial, there exists unique constants $c_i(f,P)$ as well as $R$ and $\lambda$ such that
	\begin{equation}\label{sjdncsknsi}
		\left|\E\left[\ts\left(f(P(U^N))\right)\right] - c_0(f,P)-\frac{c_1(f,P)}{N} - \dots- \frac{c_n(f,P)}{N^n} \right| \leq R \frac{\norm{f}_{\C^{\lambda(n+1)}(\R)}}{N^{n+1}}.
	\end{equation}
	where $\norm{f}_{\C^k(\R)}$ is the sum of the supremum over $\R$ of the first $k$ differentials.
\end{theorem}

\begin{proof}
	
	First, let us show that given $p\in\N$, for all $y\in\R$,
	\begin{equation}
		\label{kwjvnssdvlk}
		\left|\E\left[\ts\left(e^{\i y P(U^N)}\right)\right] - \nu_0(e^{\i y P})-\frac{\nu_1(e^{\i y P})}{N} - \dots- \frac{\nu_p(e^{\i y P})}{N^p} \right| \leq \frac{(qy)^q}{N^q},
	\end{equation}
	where $\nu(e^{\i y P})$ is the quantity defined in Equation \eqref{sdvljnsln}. If we set 
	$$ Q = \sum_{l=0}^L \frac{(\i y P)^l}{l!}, $$
	then $Q$ has degree at most $L\times \deg P$ and $c_Q\leq \left(C_1(1+|y|)\right)^L$ for some constant $C_1$. Besides there exists a constant $C_2$ such that,
	$$ \left|\E\left[\sum_{l>L} \frac{(\i y P(U^N))^l}{l!}\right]\right| \leq \left(\frac{C_2|y|}{L}\right)^L e^{C_2|y|}.$$
	And thanks to Equation \eqref{normnu}, one can find constants $C_3,C_4,C_5$ such that
	\begin{align*}
		\left| \sum_{l>L} \frac{(\i y )^l \nu_m(P^l)}{l!}\right| &\leq K^m m^{\alpha m} \sum_{l>L} \frac{ |y|^l \sup_{k\in [0,\beta m]} \norm{P^l}_{\GG,m, k}}{l!} \\
		&\leq K^m m^{\alpha m} \sum_{l>L} \frac{ |C_4 y|^l  (C_3 l )^{\beta m}}{l!} \\
		&\leq \frac{C_5^{m+L} |y|^{	L} m^{\alpha m}}{(L-\beta m)^{L-\beta m}} e^{C_5 |y|}.
	\end{align*}
	Therefore, Equation \eqref{esti} combined with Lemma \ref{uppersmooth} implies that for some constant $R$, for all $L>\beta n$ and $n\in [p,N^{\lambda}]$ with $\lambda \leq \epsilon$,
	\begin{align*}
		&\left|\E\left[\ts\left(e^{\i y P(U^N)}\right)\right] - \nu_0(e^{\i y P})-\frac{\nu_1(e^{\i y P})}{N} - \dots- \frac{\nu_p(e^{\i y P})}{N^p} \right| \\
		&\leq \sum_{m=p+1}^n m^{\alpha m} R^m \frac{(1+|y|)^{\beta m}}{N^m} + R^{n+L} (1+|y|)^L \left( \left(\frac{L^{\gamma}}{N}\right)^n + \frac{e^{R|y|} n^{\alpha n}}{(L-\beta n)^{L-\beta n}}\right) \\
		&\leq \left(R \frac{(1+|y|)^{\beta}}{N^{1-\lambda}}\right)^{p+1} + R^{n+L} (1+|y|)^L \left( \left(\frac{L^{\gamma}}{N}\right)^n + \frac{e^{R|y|} n^{\alpha n}}{(L-\beta n)^{L-\beta n}}\right).
	\end{align*}
	Thus if we fix $n$ to be the integer part of $N^{\lambda}$, and $L$ the integer part $(\beta +\alpha+\kappa)n$, then for some constant $R$,
	\begin{align*}
		&\left|\E\left[\ts\left(e^{\i y P(U^N)}\right)\right] - \nu_0(e^{\i y P})-\frac{\nu_1(e^{\i y P})}{N} - \dots- \frac{\nu_p(e^{\i y P})}{N^p} \right| \\
		&\leq \left(R \frac{(1+|y|)^{\beta}}{N^{1-\lambda}}\right)^{p+1} + R^{n+L} (1+|y|)^L \left( \left(\frac{N^{\lambda\gamma}}{N}\right)^{N^{\lambda}} + \frac{e^{R|y|} N^{\lambda \alpha N^{\lambda}}}{N^{\lambda (\alpha + \kappa) N^{\lambda}}}\right) \\
		&\leq \left(R \frac{(1+|y|)^{\beta}}{N^{1-\lambda}}\right)^{p+1} + R^{n+L} \left( \left(\frac{(1+|y|)^{\beta+\alpha+\kappa}}{N^{1-\lambda\gamma}}\right)^{N^{\lambda}} + e^{R|y|}\left(\frac{(1+|y|)^{\beta+\alpha+\kappa}}{N^{\lambda \kappa}}\right)^{N^{\lambda}}\right).
	\end{align*}
	Next we fix $\lambda = \frac{1}{2\gamma}$, $\kappa=\gamma$. Thus, there exist constants $c$ and $R$ such that for all $y\in [-c N^{\frac{1}{2(\alpha+\beta+\gamma)}},c N^{\frac{1}{2(\alpha+\beta+\gamma)}}]$,
	\begin{align*}
		\left|\E\left[\ts\left(e^{\i y P(U^N)}\right)\right] - \nu_0(e^{\i y P})-\frac{\nu_1(e^{\i y P})}{N} - \dots- \frac{\nu_p(e^{\i y P})}{N^p} \right| &\leq R \left(\left( \frac{(1+|y|)^{\beta}}{N^{1-\frac{1}{2\gamma}}}\right)^{p+1} + \frac{1}{N^{p+1}} \right) \\
		&\leq 2R \left( \frac{(1+|y|)^{\beta}}{N^{1-\frac{1}{2\gamma}}}\right)^{p+1}.
	\end{align*}
	Thus, given $n\in\N$, if we fix $p$ to be the integer part of $\frac{2\gamma}{2\gamma -1}(n+1)$ (note that we can always assume that $\gamma >1$ in Equation \eqref{esti}), we get that for some constants $R_1,R_2$,
	\begin{align*}
		&\left|\E\left[\ts\left(e^{\i y P(U^N)}\right)\right] - \nu_0(e^{\i y P})-\frac{\nu_1(e^{\i y P})}{N} - \dots- \frac{\nu_n(e^{\i y P})}{N^n} \right| \\
		&\leq R_1 \left( \sum_{m=n+1}^p \frac{(1+|y|)^{\beta m}}{N^m} + \frac{(1+|y|)^{\beta\left(\frac{2\gamma}{2\gamma -1}(n+1)+1\right)}}{N^{n+1}}\right) \\
		&\leq R_2 \left( (p-n) \frac{(1+|y|)^{\beta (n+1)}}{N^{n+1}} + \frac{(1+|y|)^{\beta\left(\frac{2\gamma}{2\gamma -1}(n+1)+1\right)}}{N^n}\right),
	\end{align*}
	where we used that if $y\in [-c N^{\frac{1}{2(\alpha+\beta+\gamma)}},c N^{\frac{1}{2(\alpha+\beta+\gamma)}}]$, then $(1+|y|)^{\beta}/N$ is bounded by a constant. Therefore we can find constants $\lambda,R$ such that for such $y$,
	\begin{align*}
		&\left|\E\left[\ts\left(e^{\i y P(U^N)}\right)\right] - \nu_0(e^{\i y P})-\frac{\nu_1(e^{\i y P})}{N} - \dots- \frac{\nu_n(e^{\i y P})}{N^n} \right| \leq R \frac{(1+|y|)^{\lambda (n+1)}}{N^{n+1}}.
	\end{align*}
	But thanks to Fourier theory, if we set $\widehat{f}(y) = \frac{1}{2\pi}\int_{\R} h(x) e^{-\i y x}dx$, then 
	$$ \forall x\in\R,\quad f(x) = \int_{\R} e^{\i xy} \widehat{f}(y) dy. $$
	Thus we set
	$$ c_i(f,P) = \int_{\R} \nu_i(e^{\i y P}) \widehat{f}(y) dy. $$
	Note that thanks to Equation \eqref{normnu}, we can find a constant $R_1,R_2$ such that for any given $i\in [0,n]$,
	\begin{align*}
		\frac{1}{N^i}\left| c_i(f,P) - \int_{\R} \nu_i(e^{\i y P}) \widehat{f}(y) dy \right| &\leq \frac{R_1}{N^i} \int_{|y|\geq c N^{\frac{1}{2(\alpha+\beta+\gamma)}}} (1+|y|)^{\beta i} |\widehat{f}(y)| dy \\
		&\leq \frac{R_2}{N^{n+1}} \int_{|y|\geq c N^{\frac{1}{2(\alpha+\beta+\gamma)}}} (1+|y|)^{\beta i + 2(\alpha+\beta+\gamma) (n+1-i) } |\widehat{f}(y)| dy \\
		&\leq \frac{R_2}{N^{n+1}} \int_{\R} (1+|y|)^{2(\alpha+\beta+\gamma) (n+1) } |\widehat{f}(y)| dy.
	\end{align*}
	Therefore, we get that for some constants $\lambda,R$,
	\begin{align*}
		\left|\E\left[\ts\left(f(P(U^N))\right)\right] - c_0(f, P)-\frac{c_1(f, P)}{N} - \dots- \frac{c_n(f, P)}{N^n} \right| \leq \frac{R}{N^{n+1}} \int_{\R} (1+|y|)^{\lambda (n+1)} |\widehat{f}(y)| dy.
	\end{align*}
	Finally, thanks to Parseval formula as well as the fact that $|y \widehat{f}(y)| = | \widehat{f'}(y)|$,
	\begin{align*}
		\int_{\R} |y|^k |\widehat{f}(y)| dy &= \int_{\R} \frac{|\widehat{f^{(k)}}|+ |\widehat{f^{(k+1)}}(y)|}{1+|y|} dy \\
		&\leq \left(\norm{\widehat{f^{(k)}}}_{L^2(\R)} + \norm{\widehat{f^{(k+1)}}}_{L^2(\R)}\right) \int_{\R} \frac{1}{(1+|y|)^2} \\
		&\leq \left(\norm{f^{(k)}}_{L^2(\R)} + \norm{f^{(k+1)}}_{L^2(\R)}\right) \int_{\R} \frac{1}{(1+|y|)^2}.
	\end{align*}
	And since we assumed that $f$ had compact support, we get that for some constant $R$,
	$$ \int_{\R} |y|^k |\widehat{f}(y)| dy \leq R \left(\norm{f^{(k)}}_{L^{\infty}(\R)} + \norm{f^{(k+1)}}_{L^{\infty}(\R)}\right). $$
	This proves Equation \eqref{sjdncsknsi}. Finally, there remains to prove that the coefficients $c_i(f,P)$ are unique. Let $d_i(f,P)$ be other coefficients such that Equation \eqref{sjdncsknsi} is true. Then with $l$ the smallest integer such that $c_l(f,P)\neq d_l(f,P)$, for some constant $C$,
	$$ \left|c_l(f,P)-d_l(f,P)\right| \leq \frac{C}{N}. $$
	By letting $N$ go to infinity, we get that $c_l(f,P)=d_l(f,P)$, hence the contradiction.
	
\end{proof}

\section{Proof of our main results}

\subsection{Proof of Theorem \ref{spectrum}}

\label{skjvnsvcs}

First, let us fix $g_{\varepsilon}$ a smooth function such that $0\leq f_{\varepsilon}\leq 1$,  $g_{\varepsilon} = 0$ on $K_m(P)+\varepsilon/2$ and $g_{\varepsilon} = 1$ on $\R\setminus(K_m(P)+\varepsilon)$. Let $K$ be such that for any $d$-tuple of unitary operators $v$, $\norm{P(v)}\leq K$, we set $f_{\varepsilon} = g_{\varepsilon} h$ where $h$ is a smooth function such that $0\leq h\leq 1$,  $h = 0$ on $\R\setminus[-K-1,K+1]$ and $h= 1$ on $[-K,K]$.

Consequently, $\tr\left(f_{\varepsilon}\left(P(U^N)\right)\right)$ is lower bounded by the number of eigenvalues of $P(U^N)$ which does not belong to $K_m(P)+\varepsilon$. Thus
\begin{align*}
	\P\left(\sigma\left(P(U^N)\right) \not\subset K_m(P) +\varepsilon \right) &\leq \P\left(\tr\left(f_{\varepsilon}\left(P(U^N)\right)\right)\geq 1\right) \\
	&\leq \E\left[\tr\left(f_{\varepsilon}\left(P(U^N)\right)\right)\right].
\end{align*}
By combining Theorem \ref{mainineq} and \ref{skjdvnsldn}, we can find constants $c_i(f_{\varepsilon},P)$ such that
$$ 	\left|\E\left[\tr\left(f_{\varepsilon}(P(U^N))\right)\right] - Nc_0(f_{\varepsilon},P)-c_1(f_{\varepsilon},P) - \dots- \frac{c_m(f_{\varepsilon},P)}{N^{m-1}} \right| \leq R \frac{\norm{f_{\varepsilon}}_{\C^{\lambda(m+1)}(\R)}}{N^m}. $$
Thus if we can show that for all $i\in [0,m]$, $c_i(f_{\varepsilon},P) = 0$, this will immediately yield Theorem \ref{spectrum}. Note that with the proof of Theorem \ref{skjdvnsldn}, we can show that there exist constants $C,\lambda$ such that for any compactly supported function $f\in\CC^{\lambda i}(\R)$,
$$ |c_i(f,P)| \leq C \norm{f}_{\CC^{\lambda i}(\R)}.$$
Thus $f\mapsto c_i(f,P)$ is a distribution on $\R$. Let us remind that if $F$ is the collection of open subsets $V$ of $\R$ such that for all $f\in\CC^{\infty}(V)$ with compact support in $V$, $c_i(f,P)=0$, then the support of the distribution $c_i(\cdot,P)$ corresponds to 
$$ \supp(c_i(\cdot,P)) \deq \R\setminus \bigcup_{V\in F} V. $$
Thus if we can show that $\supp(c_i(\cdot,P))$ is a subset of $K_i(P)$, we will have shown that for all $i\in [0,m]$, $c_i(f_{\varepsilon},P) = 0$. Thus we get the conclusion with the following lemma.

\begin{lemma}\label{skdjncskn}
	The support of $c_i(\cdot,P)$ is a subset of $K_i(P)$.
\end{lemma}

\begin{proof}
	
	If we define
	\begin{equation}
		\label{sdkjvncskvcn}
		L_i(z) \deq c_i\left(t\mapsto\frac{1}{z-t},P\right),
	\end{equation}
	then thanks to Lemma 5.4 of \cite{schultz}, $L_i$ is analytic on $\C\setminus\R$ and has an analytic continuation to $\C\setminus \supp(c_i(\cdot,P))$. Thus in order to conclude, we need to show that $L_i$ has an analytic continuation to $\C\setminus K_i(P)$. If $P= \sum_i c_i M_i$ with $M_i$ monomials, we set $K=\sum_i |c_i|$, then for $z$ such that $|z|>K$, 
	$$ \frac{1}{z-P(U^N)} = \sum_{n\geq 0} \frac{P^n(U^N)}{z^{n+1}}. $$
	Therefore, if $|z|>K$, by unicity of the coefficients $c_i$ defined in Theorem \ref{skjdvnsldn}, we have that
	$$ L_i(z) = \sum_{n\geq 0} \frac{\nu_i(P^n)}{z^{n+1}}, $$
	with the notations of Lemma \ref{uppersmooth}. But, thanks to Proposition \ref{2nd}, Lemma \ref{kdjnvkss} and \ref{taylorexplem}, we get that with the notations of Lemma \ref{kdjnvkss}, $L_i(z)$ is a linear combination (with coefficients independent of $z$) of terms of the form
	\begin{equation}
		\label{analytic}
		\sum_{h\in \mathbf{F}_d^E \text{ an } \S-\text{tuple}}\ \sum_{n\geq 0} \frac{\left(\bigotimes_{i=1}^k\  \langle h_{e_i} | \otimes \kappa_i \right)\circ \delta_I P^n}{z^{n+1}} l_1(h)^{k_1} \dots l_d(h)^{k_d},
	\end{equation}
	for some $\S\in\SS_p$ with $p\in[0,i]$ and $k_1,\dots,k_d\in\N$. Note in particular that this power series is well defined thanks to Lemma \ref{slvldjvnskldn}.
	
	Let us now define $\partial_i$ as in Definition \ref{skdjvnsln} but with the added rule that 
	$$\delta_i \frac{1}{z-P} = \frac{1}{z-P}\otimes 1 \times \delta_i P \times 1\otimes \frac{1}{z-P}.$$
	If we set $m(A_1\otimes\dots\otimes A_k) = A_1(u_1)\otimes\dots\otimes A_k(u_k)$, where $u_1,\dots,u_k$ are $d$-tuples of unitary operators, then for any $I\in [1,2d]^{k-1}$,
	\begin{equation}
		\label{svdljn}
		\sum_{n\geq 0} \frac{m\circ \delta_IP^n}{z^{n+1}} = m\circ\delta_I\left(\frac{1}{z-P}\right).
	\end{equation}
	Indeed for any $i\in [1,2d]$,
	\begin{align*}
		\sum_{n\geq 0} \frac{m\circ \delta_iP^n}{z^{n+1}} &= \sum_{n\geq 0} \sum_{l=1}^n \frac{P^{l-1}(u_1)}{z^l}\otimes 1 \times m(\partial_iP) \times 1\otimes \frac{P^{n-l}(u_2)}{z^{n-l+1}} \\
		&= \frac{1}{z-P(u_1)}\otimes 1 \times m(\partial_iP) \times 1\otimes \frac{1}{z-P(u_2)} \\
		&= m\left(\delta_i\frac{1}{z-P}\right).
	\end{align*}
	And we get Equation \eqref{svdljn} by induction. Thus, one can rewrite Equation \eqref{analytic} and we get that if $|z|>K$, then $L_i(z)$ is a linear combination with coefficients independent of $z$ of terms of the form
	\begin{equation}\label{ansldvkn}
		\sum_{h\in \mathbf{F}_d^E \text{ an } \S-\text{tuple}}\ \left(\bigotimes_{i=1}^k\  \langle h_{e_i} | \otimes \kappa_i \right)\circ \delta_I\left(\frac{1}{z-P}\right) \times l_1(h)^{k_1} \dots l_d(h)^{k_d},
	\end{equation}
	for some $\S\in\SS_p$ with $p\in[0,i]$ and $k_1,\dots,k_d\in\N$. Thanks once again to Lemma \ref{slvldjvnskldn} which ensures that those quantities are well-defined, one can then extend analytically the function in the equation above to $\C\setminus K_i(P)$. Indeed, the map 
	$$ z\mapsto \tau\left(\frac{1}{z-P(v)}\right), $$
	where $v$ is a $d$-tuple of unitary operators in a $W^*$-probability space $(\A,\tau)$, is analytic on $\C\setminus\sigma(P(v))$ where $\sigma(P(v))$ is the spectrum of $P(v)$. Hence the conclusion with the fact that every unitary operators that appears in equation \eqref{ansldvkn} are of the form $u^{\G}$ for some graph $\G\in\GG_p$ with $p\leq m$ or is simply $(1,\dots,1)$.
	
	
\end{proof}

\subsection{Proof of Theorem \ref{largedev}: the lower bound} \label{ksjdnvksldnflasn}

The goal of this section is to show that, under the assumption of Theorem \ref{largedev}, for all $\varepsilon \in (0, \rho_{m+1}(P) - \rho_m(P))$, there exists a constant $c_{\varepsilon}$ such that
$$ \P\left(\norm{P(V^N)}\geq \rho_m(P) + \varepsilon\right) \geq \frac{c_{\varepsilon}}{N^{m}}. $$
Let $\G=(v_1,V,E)\in \GG_{m+1}$ which we assume to be complete, as well as $x\in L^2(V)$ with finite support (i.e. $x=\sum_{v\in S}x_ve_v$ where $S\subset \V$ is finite) be such that 
$$ \norm{P(u^{\G})x}_2 \geq \rho_m(P) + \varepsilon.$$
We fix a graph $\G_S=(v_1,V_S,E_S)$ such that:
\begin{itemize}
	\item $\G_S$ is a finite connected graph.
	\item $V_S\subset V$ contains $S$ as well as every vertex for whom there exists a non-backtracking path of length at most $\deg P$ from this vertex to any element of $S$.
	\item $E_S\subset E$ contains every edge of $\G$ between two elements of $V_S$.
	\item We also assume that if $\G^o=(v_1,V^o,E^o)$ then $V^o\subset V_S$ and $E^o\subset E_S$.
\end{itemize}
We define the event 
$$ \EE_N = \left\{ \exists \phi:V_S\to [1,N] \text{ injective, such that } \forall [v,i,w]\in E_S,\ U_i^Ne_{\phi(v)} = e_{\phi(w)} \right\}. $$
Note that if $U^N\in\EE_N$, $v\in S$, and $[v,i_1,w_1],[w_1,i_2,w_2],\dots,[w_{p-1},i_p,w]$ then as long as $p\leq \deg P$, by definition $w_1,\dots,w_{p-1},w\in V_S$ and therefore
$$ U_{i_p}^N\dots U_{i_1}^Ne_{\phi(v)} = e_{\phi(w)}.  $$
Besides, we also have by Definition \ref{ldvnksldkjgn} that 
$$ u_{i_p}^{\G}\dots u_{i_1}^{\G} e_v = e_w.$$
Hence, with $y = \sum_{v\in S} x_v e_{\phi(v)}$,
\begin{align*}
	\norm{P(U^N)y}_2 = \norm{\sum_{v\in S} x_v P(U^N)e_{\phi(v)}}_2 = \norm{\sum_{v\in S} x_v P(u^{\G})e_v}_2 = \norm{P(u^{\G})y} \geq \rho_m(P) + \varepsilon,
\end{align*}
where we used the fact that $\phi$ is injective and therefore that
$$ \norm{\sum_{v\in V_S} x_v e_{\phi(v)}}_2^2 = \sum_{v\in V_S} |x_v|^2 = \norm{\sum_{v\in V_S} x_v e_{v}}_2^2. $$
Finally, note that $S$ is finite and independent of $N$, thus 
$$ \frac{\langle y,\1\rangle}{\norm{\1}_2} = \mathcal{O}\left(\frac{1}{\sqrt{N}}\right). $$
Therefore, for some constant $C$,
\begin{align*}
	\norm{P(V^N)} \geq \norm{P(V^N)y}_2 \geq \norm{P(U^N)y}_2 - \frac{C}{\sqrt{N}}\geq \rho_m(P) + \varepsilon - \frac{C}{\sqrt{N}}.
\end{align*}

Thus, all we need to do is to show that $\P(\EE_N) \geq \frac{C}{N^m}$ for some constant $C$. First, note that if we enumerate the element of $V_S$, i.e. by setting $V_S=\{v_1,\dots,v_g\}$, then
\begin{align*}
	\EE_N &= \left\{ \exists p_1,\dots,p_g\in [1,N] \text{ distinct integers, such that if } [v_a,i,v_b]\in E_S \text{ then } (U_i^N)_{p_b,p_a}=1 \right\} \\
	&\supset \bigcup_{(p_1,\dots,p_g)\in \Delta_N} \left\{ \forall\ [v_a,i,v_b]\in E_S, (U_i^N)_{p_b,p_a}=1 \right\},
\end{align*}
where $\Delta_N=I_1\times I_2\times\dots\times I_g$ is a product of intervals $I_a\subset [1,N]$ such that for all $a\neq b$, $I_a\cap I_b=\emptyset$, and there exists a constant $c_g$ such that $\# I_a\geq c_g N$. In particular, the set $\Delta_N$ has cardinality at least $c_g^{g} N^g$ where $g=\#V_S$, and at most $N^g$. Note that for all $p_1,\dots,p_g\in [1,N]$ such that if $a\neq b$, then $p_a\neq p_b$, thus we have thanks to Proposition \ref{kjvnsl},
\begin{align*}
	\P\left( \forall\ [v_a,i,v_b]\in E_S, (U_i^N)_{p_b,p_a}=1 \right) &= \E\left[\prod_{[v_a,i,v_b]\in E_S} (U_i^N)_{p_b,p_a} \right] = \frac{(N-\#E_S)!}{N!} \geq \frac{1}{N^{\#E_S}}.
\end{align*}
Indeed, if $[v_a,i,v_b]\neq [v_{a'},i',v_{b'}]$, then either $i\neq i'$, or $a\neq a'$ and $b\neq b'$. Indeed if $i=i'$ and $a=a'$, then $[v_a,i,v_b]\neq [v_a,i,v_{b'}]$ is in contradiction with our assumption that $\G$ and therefore $\G_S$ is well-colored.

Since for any events $A_1,\dots,A_n$, we have
$$ \P\left(\cup_{1\leq i\leq n} A_i\right) \geq \sum_{1\leq i,\leq n} \P(A_i) - \sum_{i\neq j} \P(A_i\cap A_j). $$
Hence with $n=\#\Delta_N$, we get that
$$ \P(\EE_N) \geq \frac{(c_g)^g}{N^{\#E_S-\#V_S}} -\sum_{p\neq q\in \Delta_N} \P\left( \forall\ [v_a,i,v_b]\in E_S, (U_i^N)_{p_b,p_a}=(U_i^N)_{q_b,q_a}=1 \right). $$
Besides, if $p,q\in\Delta_N$ and $p\neq q$, then either 
$$ \P\left( \forall\ [v_a,i,v_b]\in E_S, (U_i^N)_{p_b,p_a}=(U_i^N)_{q_b,q_a}=1 \right) = 0, $$
or for all $a,b$, $p_a\neq q_b$. Indeed, let us assume that $p_a= q_b$ for some $a,b\in [1,g]$. Since $p_a\in I_a$, $q_b\in I_b$, we must have $a=b$ since otherwise $I_a\cap I_b=\emptyset$. Thanks to Lemma \ref{kjvnsl}, we known that for all $[v_a,i,v_b]\in E_S$, $p_b=q_b$ since otherwise $(U_i)_{p_a,p_b}(U_i)_{q_a,q_b}=0$ and in particular one cannot have
$$ (U_i^N)_{p_b,p_a}=(U_i^N)_{q_b,q_a}=1.$$
Thus for every neighbor $v_b$ of $v_a$, we must have $p_b=q_b$. Since $\G_S$ is connected, by induction we get that $p=q$, hence the contradiction. Therefore, by using again Lemma \ref{kjvnsl}, we get that if $p\neq q$,
$$ \P\left( \forall\ [v_a,i,v_b]\in E_S, (U_i^N)_{p_b,p_a}=(U_i^N)_{q_b,q_a}=1 \right) \leq \left(\frac{(N-\#E_S)!}{N!}\right)^2. $$
Thus we can find a constant $c_{\G_S}$ such that 
$$ \P(\EE_N) \geq \frac{(c_g)^g}{N^{\#E_S-\#V_S}} - \left(\frac{(N-\#E_S)!}{(N-\#V_S)!}\right)^2 \geq \frac{c_{\G_S}}{N^{\#E_S-\#V_S}}. $$
Thus all that remains is to show that one can pick $\G_S$ such that $\#E_S-\#V_S\leq m$. Let us remember that we assumed that $\G^o$ was a subgraph of $\G_S$. Thus the skeleton of $\G_S$ is the same as the one of $\G$. Thus thanks to Lemma \ref{svdlknslsrg} below, we get that $\#E_S-\#V_S$ is equal to the cyclomatic number of the skeleton of $\G$ minus $1$. But we took $\G\in \GG_{m+1}$, hence the conclusion.

\begin{lemma}\label{svdlknslsrg}
	The cyclomatic number of a finite graph $\G$ is the same as the one of its skeleton.
\end{lemma}

\begin{proof}
	
	If a vertex of $\G$ has degree $1$, then removing this vertex and the unique edge connecting it to the rest of the graph does not change the cyclomatic number of the graph. If we iterate this process until there are no vertices of degree $1$ left (with the possible exception of the root), this yield $\G^o$. Indeed, if a vertex has degree $1$, we cannot find a non-backtracking path going through this vertex or the edge leading to this vertex, therefore the process describe above never removes a vertex or an edge of $\G^o$. Reciprocally, if the graph we got with the process described above is not $\G^o$, then given a path from the root to a vertex $v$ that does not belong to $\G^o$, since $v$ cannot be of degree $1$, one can extend this non-backtracking path to another vertex, which also cannot belong to $\G^o$ since otherwise one could extend this non-backtracking path back to the root and $v$ would be a vertex of $\G^o$. Iterating this process yield an infinite path and therefore a contradiction.
	
	Next, we show that the cyclomatic number of $\G^o=(v_1,V^o,E^o)$ is the same as the one of the skeleton $\S_{\G} = (v_1,V_{\G},E_{\G})$. In order to see this, let us remark that for any edge $[v,i,j,w]\in E_{\G}$, there exists a non-backtracking path in $\G^o$ between $v$ and $w$ that does not goes through another vertex of the skeleton. Not accounting for $v$ and $w$, the difference between the number of distinct edges and vertices used to build it is exactly $1$. In order to compute the total number of vertices of $\G^o$ we only need to add the cardinal of $V_{\G}$. Since every edge of $\G^o$ belongs to a unique non-backtracking path corresponding to an element of $E_{\G}$, we have
	$$ \#E^o - \#V^o +1 = \#E_{\G} - \#V_{\G} +1.$$
	Hence the conclusion.
	
\end{proof}

\subsection{ Proof of Corollary \ref{strongconv}: strong convergence of random permutations}

The goal of this subsection is to prove that given a $d$-tuple of free Haar unitaries $u$, if we set $V^N= \left((U^N_i)_{\1^{\perp}}\right)_{1\leq i\leq d}$ where $\1$ is the vector whom every coefficient are equal to $1/\sqrt{N}$, then for any $\varepsilon>0$,
\begin{equation}
	\P\left( \norm{P(V^N)} \geq \norm{P(u)} + \varepsilon \right) \leq \frac{C_{\varepsilon}}{N},
\end{equation}
for some constants $C_{\varepsilon}$. Note that since $\norm{P(U^N)}= \sqrt{\norm{P^*P(U^N)}}$ and $\norm{P(u)} = \sqrt{\norm{P^*P(u)}}$, we can always assume that $P$ is self-adjoint. Besides, with $v_1,\dots,v_{N-1}$ the orthogonal projection on $\1^{\perp}$, we have for all $i$ that
$$ U_i^N =\begin{pmatrix}
	 & & \\
	\1 & v_1 & \dots & v_{N-1} \\
	 & &
\end{pmatrix} 
\begin{pmatrix}
	1& 0 &\cdots & 0\\
	0 &  &  &  \\
	\vdots & & V_i^N & \\
	0 & & &
\end{pmatrix}
\begin{pmatrix}
	& & \\
	\1 & v_1 & \dots & v_{N-1} \\
	& &
\end{pmatrix}^*.
$$
Therefore for any function $f$ and self-adjoint polynomial $P$,
\begin{equation}
	\label{skjdvnsldknv}
	\E\left[\ts_N\left(f(P(U^N))\right)\right] = \frac{f(P(1))}{N} + \E\left[\frac{1}{N}\tr_{N-1}\left(f(P(V^N))\right)\right]. 
\end{equation}
Following the strategy of Subsection \ref{skjvnsvcs}, we only need to show that the support of 
$$ \lambda: f\mapsto c_1(f,P) - f(P(1))$$
is bounded by $\norm{P(u)}$. Let us begin by computing an exact formula for $\nu_1$ from Theorem \ref{mainineq}. Note that thanks to Proposition \ref{2nd}, Lemma \ref{kdjnvkss} and \ref{taylorexplem}, we have for any polynomial $Q$,
$$ \nu_1(Q)=\sum_{\substack{\S=(v_1,V,E) \text{ skeleton}, \\ h\in \mathbf{F}_d^E \text{ an } \S-\text{tuple}}}\ \sum_{\substack{H \text{ non-backtracking surjective } \\ \text{rooted } \S-\text{monomial} \\ \text{associated to } h}} \tau( H(u)^* P(u)). $$

\noindent Note that the degree of every vertex of a skeleton $\S=(v_1,V,E)$ must be of at least $3$ with the exception of the root. Besides, if the cyclomatic number of $\S$ is equal to $1$, this implies that $\#E=\#V$. Thus there are only two possibilities:
\begin{itemize}
	\item $\S=(v_1,\{v_1\},\{(v_1,i,j,v_1)\})$, i.e. $\S$ is a graph consisting of the root and one edge looping around the root. Keeping in mind that due to Equation \eqref{kjcvnkvsvsd}, $(v_1,i,j,v_1)=(v_1,j^*,i^*,v_1)$, the set of non-backtracking surjective rooted $\S$-monomial $H$ associated to a given $h\in\FF_d^{E}$ is exactly the set of monomials of the form $h^k$ or $(h^*)^k$ for $k\geq 1$.
	\item $\S=(v_1,\{v_1,v_2\},\{(v_1,a,b,v_2),(v_2,i,j,v_2)\})$, i.e. $\S$ is a graph consisting of the two vertices linked by one edge $e_1$ and with another edge $e_2$ looping around the second vertex. Thus the set of non-backtracking surjective rooted $\S$-monomial $H$ associated to a given $h\in\FF_d^{E}$ is exactly the set of monomials of the form $h_{e_1}h_{e_2}^k h_{e_1}^*$  or $h_{e_1}(h_{e_2}^*)^k h_{e_1}^*$ for $k\geq 1$.
\end{itemize}
Thus with $(\FF_d)_{i,j}$ the set of words of $F_d$ starting by $u_i$ and finishing by $u_j$,
\begin{align*}
	\nu_1(Q) &= \sum_{\substack{1\leq i,j,k,l\leq 2d \\ \text{such that } k\neq j^*, l\neq i^*, k\neq l^*}} \sum_{h\in (\FF_d)_{i,j}} \sum_{g\in(\FF_d)_{k,l}} \sum_{s\geq 1} \tau( (hg^sh^*)^* Q(u)) + \sum_{\substack{1\leq k,l\leq 2d \\ \text{such that } k\neq l^*}} \sum_{g\in(\FF_d)_{k,l}} \sum_{s\geq 1} \tau( (g^s)^* Q(u)) \\
	&= Q(1)-\tau(Q(u)) + \sum_{\substack{1\leq i,j,k,l\leq 2d \\ \text{such that } k\neq j^*, l\neq i^*, k\neq l^*}} \sum_{h\in (\FF_d)_{i,j}} \sum_{g\in(\FF_d)_{k,l}} \sum_{s\geq 2} \tau( (hg^sh^*)^* Q(u)) \\
	&\quad + \sum_{\substack{1\leq k,l\leq 2d \\ \text{such that } k\neq l^*}} \sum_{g\in(\FF_d)_{k,l}} \sum_{s\geq 2} \tau( (g^s)^* Q(u)) \\
	&= Q(1)-\tau(Q(u)) + \sum_{\substack{1\leq i,j,k,l\leq 2d \\ \text{such that } k\neq j^*, l\neq i^*, k\neq l^*}} \sum_{h\in (\FF_d)_{i,j}} \sum_{g\in(\FF_d)_{k,l}} \sum_{s\geq 2} \tau( h^*\otimes g\otimes g \otimes g^{s-2} \otimes h \times \delta_{j,l,l,l}Q(u)) \\
	&\quad + \sum_{\substack{1\leq k,l\leq 2d \\ \text{such that } k\neq l^*}} \sum_{g\in(\FF_d)_{k,l}} \sum_{s\geq 2} \tau( g^*\otimes g^* \otimes (g^{s-2})^* \times \delta_{l,l}Q(u)) \\
\end{align*}
 
\noindent Thanks to Lemma \ref{jdvnsdjj2}, given a reduced word $g=u_{i_1}\dots u_{i_k}$, if we set $\G_g$ to be the following graph:
$$ \G_g = (v_1,\{v_1,\dots,v_k\}, \{ (v_1,i_1,v_2), \dots, (v_{k-1},i_{k-1},v_k), (v_k,i_k,v_1) \}). $$
Then 
$$ \sum_{s\geq 0} \tau(g^s P(u)) = \langle P\left((u^{\G_g})^*\right) e_{v_1},e_{v_1}\rangle. $$
Thus, with the same reasoning as in the proof of Lemma \ref{skdjncskn}, we get that the support of $\lambda$ is bounded by 
$$ \sup_{p\in [0,1], \G \in \GG_p} \norm{P(u^{\G})}.$$
But thanks to Proposition \ref{lcnslnclsd}, the quantity above is bounded by $\norm{P(u)}$. Hence the conclusion.

\subsection{Proof of Theorem \ref{largedev}: the upper bound}

The goal of this section is to show that, under the assumption of Theorem \ref{largedev}, for all $\varepsilon >0$, there exists a constant $C_{\varepsilon}$ such that
$$ \P\left(\norm{P(V^N)}\geq \rho_m(P) + \varepsilon\right) \leq \frac{C_{\varepsilon}}{N^{m}}. $$
Note that since $\norm{P(U^N)}= \sqrt{\norm{P^*P(U^N)}}$ and $\rho_m(P) = \sqrt{\rho_m(P^*P)}$, we can always assume that $P$ is self-adjoint. First, we have that
\begin{align*}
	&\P\left(\norm{P(V^N)}\geq \rho_m(P) + \varepsilon\right) \\
	&\leq \P\left(\norm{P(V^N)+\frac{\varepsilon}{3}\sum_{1\leq i\leq d} V^N_i+ (V^N_i)^*}\geq \sup_{p\in [0,m], \G \in \GG_p} \norm{P(u^{\G})+\frac{\varepsilon}{3}\sum_{1\leq i\leq d} u^{\G}_i+ (u^{\G}_i)^*} + \frac{\varepsilon}{3}\right).
\end{align*}
But if we set 
$$ Q = P+\frac{\varepsilon}{3}\sum_{1\leq i\leq d} U_i+ U_i^*, $$
then by combining Section \ref{skjvnsvcs} with Equation \eqref{skjdvnsldknv}, we can show that for any $\eta>0$,
$$ \P\left(\sigma(Q(V^N))\not\subset \left(-\rho_m(P)-\eta,\rho_m(P)+\eta\right) \cup (Q(1)-\eta,Q(1)+\eta)\right) \leq \frac{C_{\eta}}{N^{m}}. $$
Consequently, for any $\eta\in (0,\varepsilon/3)$,
\begin{equation}\label{sldjvnskdn}
	\P\left(\norm{P(V^N)}\geq \rho_m(P) + \varepsilon\right) \leq \frac{C_{\eta}}{N^m} + \P\left(\sigma(Q(V^N)) \cap (Q(1)-\eta,Q(1)+\eta) \neq \emptyset\right).
\end{equation}

Let us assume that $\sigma(Q(V^N)) \cap (Q(1)-\eta,Q(1)+\eta)$ is non-empty, then there exists $\xi\in\C^N$ of norm $1$ such that $\langle Q(V^N)\xi, \xi \rangle\in (Q(1)-\eta,Q(1)+\eta)$. In particular,
$$ \langle Q(V^N)\xi, \xi \rangle \geq Q(1)-\eta.$$
Therefore, if we write $Q=\sum_{l=1}^D d_l R_l$ with $R_l$ monomials, then 
$$ \sum_{l=1}^D d_l \geq \sum_{l=1}^D d_l\ \Re\langle R_l(V^N)\xi, \xi \rangle \geq \sum_{l=1}^D d_l -\eta. $$
Since $|\Re\langle R_l(V^N)\xi, \xi \rangle| \leq 1$, this implies that
$$ \sum_{l=1}^D d_l\ |\Re\langle R_l(V^N)\xi, \xi \rangle -1| \leq \eta$$
and therefore for all $l\in[1,D]$,
$$ |\Re\langle R_l(V^N)\xi, \xi \rangle -1 | \leq \eta/d_l. $$
Hence,
\begin{align*}
	\norm{M_l(V^N)\xi - \xi }_2^2 &= \langle M_l(V^N)\xi, M_l(V^N)\xi \rangle+ \langle \xi, \xi \rangle -2\Re \langle M_l(U^N)\xi, \xi \rangle \\
	&= 2(1- \Re\langle M_l(V^N)\xi, \xi \rangle) \\
	&\leq 2\eta/d_l.
\end{align*}
In particular, this implies that for all $i\in [1,d]$, $|\langle V^N_i\xi, \xi \rangle -1 | \leq 6\eta/\varepsilon$. Hence,
$$\left|\left\langle \left(\sum_{1\leq i\leq d} V^N_i+ (V^N_i)^*\right)\xi, \xi \right\rangle -2d \right| \leq 12d\eta /\varepsilon.$$
Therefore,
\begin{align*}
	&\P\left(\sigma(Q(V^N)) \cap (Q(1)-\eta,Q(1)+\eta) \neq \emptyset\right) \leq \P\left(\norm{\sum_{1\leq i\leq d} U^N_i+ (U^N_i)^*} \geq 2d - 12d\eta /\varepsilon\right).
\end{align*}
But thanks to Theorem 3.6 of \cite{vargas}, as long as $\eta$ is sufficiently small, we have that
$$ \P\left(\norm{\sum_{1\leq i\leq d} U^N_i+ (U^N_i)^*} \geq 2d - 12d\eta /\varepsilon\right) = \mathcal{O}\left(N^{-d}\right). $$
Hence in combination with Equation \eqref{sldjvnskdn}, we get the conclusion.

\subsection{ Proof of Corollary \ref{cor1}}

Note that for all $P\in\M_D(\C)\otimes\C\langle U_1,\dots,U_d\rangle$, and $v$ unitary operators,
$$ \sup_{1\leq i,j\leq D} \norm{P_{i,j}(v)} \leq \norm{P(v)} \leq D^2 \sup_{1\leq i,j\leq D} \norm{P_{i,j}(v)}. $$
Therefore by substituting $P$ by $(P^*P)^k$, we have
$$ \left(\sup_{1\leq i,j\leq D} \norm{((P^*P)^k)_{i,j}(v)}\right)^{1/2k} \leq \norm{P(v)} \leq D^{1/k} \left(\sup_{1\leq i,j\leq D} \norm{((P^*P)^k)_{i,j}(v))}\right)^{1/2k}. $$
Keeping in mind that one can find a constant $K$ such that
$$ \sup_{k\geq 1} \left(\sup_{1\leq i,j\leq D} \norm{((P^*P)^k)_{i,j}(v))}\right)^{1/2k} \leq K,$$
we get that for all $\varepsilon>0$, there exists $k_{\varepsilon}$ such that
$$ \left|\left(\sup_{1\leq i,j\leq D} \norm{((P^*P)^{k_{\varepsilon}})_{i,j}(v)}\right)^{1/2k_{\varepsilon}} - \norm{P(v)}\right| \leq \varepsilon/3. $$
Consequently, for some constant $c_P$,
\begin{align*}
	&\P\left(\norm{P(V^N)}\geq \sup_{p\in [0,m], \G \in \GG_p} \norm{P(u^{\G})} + \varepsilon\right) \\
	&\leq \P\left(\left(\sup_{1\leq i,j\leq D} \norm{((P^*P)^{k_{\varepsilon}})_{i,j}(V^N)}\right)^{1/2k_{\varepsilon}}\geq \sup_{p\in [0,m], \G \in \GG_p} \left(\sup_{1\leq i,j\leq D} \norm{((P^*P)^{k_{\varepsilon}})_{i,j}(u^{\G})}\right)^{1/2k_{\varepsilon}} + \frac{\varepsilon}{3}\right) \\
	&\leq \P\left(\exists i,j\in [1,d],\  \norm{((P^*P)^{k_{\varepsilon}})_{i,j}(V^N)}\geq \sup_{p\in [0,m], \G \in \GG_p} \sup_{1\leq i,j\leq D} \norm{((P^*P)^{k_{\varepsilon}})_{i,j}(u^{\G})} + c_P \varepsilon\right) \\
	&\leq \sum_{1\leq i,j\leq d} \P\left( \norm{((P^*P)^{k_{\varepsilon}})_{i,j}(V^N)}\geq \sup_{p\in [0,m], \G \in \GG_p} \norm{((P^*P)^{k_{\varepsilon}})_{i,j}(u^{\G})} + c_P \varepsilon\right).
\end{align*}
Hence the conclusion thanks to the previous section.

\section{Annex}

\subsection{A technical lemma}

\begin{lemma} \label{bernouilli}
	We have for all $l,n\geq 1$,
	$$ \sum_{1\leq i_1\leq\dots \leq i_n \leq l-1 } i_1\dots i_n = P_n(l)$$
	where $P_n=\sum_{0\leq s\leq 2n} a_s X^s$ and 
	\begin{equation}\label{skjvnskn}
		|a_s|\leq C^n \frac{(2n)!}{s!}
	\end{equation}
	for some constant $C$.
\end{lemma}

\begin{proof}
	
	We proceed by induction on $n$. Indeed, for $n=1$,
	$$ \sum_{1\leq i_1 \leq l-1 } i_1 = \frac{l(l-1)}{2}, $$
	and Equation \eqref{skjvnskn} is true for any $C\geq 1$. For $n\geq 2$, by induction we have,
	\begin{align*}
		\sum_{1\leq i_1\leq\dots \leq i_n \leq l-1 } i_1\dots i_n &= \sum_{i_n=1}^{l-1} P_{n-1}(i_n+1) i_n \\
		&= \sum_{s=0}^{2n-2} a_s \sum_{i_n=1}^{l-1} (i_n+1)^s i_n \\
		&= \sum_{s=0}^{2n-2} a_s \left(\sum_{i=1}^{l} i^{s+1} - \sum_{i=1}^{l} i^s\right).
	\end{align*}
	Besides, by Faulhaber's formula, with $B_n$ the $n$-th Bernoulli polynomial, we have that
	$$ \sum_{i=1}^{l} i^s = \frac{B_{s+1}(l+1) - B_{s+1}(0)}{s+1} = \sum_{r=1}^{s+1} \frac{B_{s+1}^{(r)}(0) (l+1)^r}{r! (s+1)} = \sum_{r=1}^{s+1} \frac{B_{s+1-r}(0) (s+1)! (l+1)^r}{(s+1-r)! r! (s+1)} $$
	Besides, for $s+1-r\geq 2$, 
	$$ B_{s+1-r}(0) = -2 (s+1-r)! \sum_{k\geq 1} \frac{\cos((s+1-r)\pi/2)}{(2k\pi)^{s+1-r}} = (s+1-r)! C_{s+1-r}. $$
	Therefore, with $C_1=B_1(0)$ and $C_0=B_0(0)$,
	$$ \sum_{i=1}^{l} i^s = \sum_{r=1}^{s+1} \frac{C_{s+1-r} s! (l+1)^r}{r!} = \sum_{r=1}^{s+1} \sum_{k=0}^r \frac{C_{s+1-r} s! }{k!(r-k)!} l^k. $$
	
	\noindent Hence
	\begin{align*}
		&\sum_{1\leq i_1\leq\dots \leq i_n \leq l-1 } i_1\dots i_n \\
		&= \sum_{s=0}^{2n-2} a_s \left( \sum_{r=1}^{s+2} \sum_{k=0}^r \frac{C_{s+2-r} (s+1)! }{k!(r-k)!} l^k - \sum_{r=1}^{s+1} \sum_{k=0}^r \frac{C_{s+1-r} s! }{k!(r-k)!} l^k\right) \\
		&= \sum_{k=0}^{2n} \frac{l^k}{k!} \sum_{s=(k-2)\vee 0}^{2n-2} a_s \sum_{r=k\vee 1}^{s+2} \frac{C_{s+2-r} (s+1)! }{(r-k)!} - \sum_{k=0}^{2n-1} \frac{l^k}{k!} \sum_{s=(k-1)\vee 0}^{2n-2} a_s \sum_{r=k\vee 1}^{s+1} \frac{C_{s+1-r} s! }{(r-k)!} \\
	\end{align*}
	Let us assume that Equation \eqref{skjvnskn} holds for some constant $C$, thus with $K=\sup_{n\geq 0} |C_n|$,
	\begin{align*}
		& \left| \sum_{s=(k-2)\vee 0}^{2n-2} a_s \sum_{r=k\vee 1}^{s+2} \frac{C_{s+2-r} (s+1)! }{(r-k)!} - \sum_{s=(k-1)\vee 0}^{2n-2} a_s \sum_{r=k\vee 1}^{s+1} \frac{C_{s+1-r} s! }{(r-k)!} \right| \\
		&\leq K\times C^{n-1}\times (2n-2)! \sum_{s=0}^{2n-2} \left( \sum_{r=k\wedge 1}^{s+2} \frac{ s+1 }{(r-k)!} + \sum_{r=k\wedge 1}^{s+1} \frac{1 }{(r-k)!} \right) \\
		&\leq K e \times C^{n-1}\times (2n-2)! \sum_{s=0}^{2n-2} s+2 \\
		&\leq K e \times C^{n-1} (2n)!
	\end{align*}
	Hence the conclusion with $C=K e$.
\end{proof}

\subsection{An important remark}

The following is a classical result of Fourier Theory: Given $f\in L^2([0,1])$ such that 
$$ f(t) = \sum_{n\in\Z} c_n e^{2 \i\pi n t}, $$
then if $|m_n|\leq n^k$, we have that
$$ \norm{\sum_{n\in\Z} m_n c_n e^{2 \i\pi n t}}_2 \leq \norm{f^{(k)}}_2. $$
One can view the function $u:t\in[0,1]\mapsto e^{2 \i\pi t}$ as a Haar unitary and $f = \sum_{n\in\Z} c_n u^n$ as an element of the von Neumann algebra generated by $u$. As an immediate corollary of Proposition \ref{kjvnsklvh}, we get a generalization to the case of a $d$-tuple of free Haar unitaries.

\begin{lemma}\label{slvldjvnskldn}
	Let $Q = \sum_{h\in \FF_d} c_h h$ be such that 
	$$  \sum_{h\in \FF_d} |c_h|^2 l(h)^{2n} <\infty, $$
	where $l(h)$ is the length of the reduced word $h$, then given $m:\FF_d\to \C$ be such that for all $h\in \FF_d$, $|m(h)|\leq l(h)^n$, then
	$$ \norm{\sum_{h\in \FF_d} c_h m(h)\times h}_2 \leq \norm{ \left(\Delta_1+\dots+\Delta_d\right)^n Q}_2. $$	
\end{lemma}

\begin{proof}
	
	First, note that
	$$ \norm{\sum_{h\in \FF_d} c_h m(h)\times h}_2^2= \sum_{h\in \FF_d} |c_h m(h)|^2 \leq \sum_{h\in \FF_d} |c_h|^2 l(h)^{2n} = \norm{\sum_{h\in \FF_d} c_h l(h)^n\times h}_2^2. $$
	Hence the conclusion thanks to Lemma \ref{skjvdcnslvnc}.	
	
\end{proof}

\bibliographystyle{abbrv}

\end{document}